\documentclass[11pt,a4paper,oneside,reqno]{amsart}

\usepackage[T1]{fontenc}

\usepackage{comment}
\usepackage{lmodern}
\usepackage[utf8]{inputenc}
\usepackage[english]{babel}
\usepackage{csquotes}       
\usepackage{microtype}      
\usepackage{amssymb}        
\usepackage{mathtools}      
\usepackage{physics}
\usepackage{quiver}         
\usepackage{enumitem}

\usepackage{fullpage}       

\usepackage{slashed}        
\usepackage{braket}         

\usepackage{tikz}           
\usetikzlibrary{cd,decorations.pathmorphing,positioning,arrows,matrix,calc,backgrounds,decorations.markings}

\usepackage[colorlinks=true]{hyperref}

\usepackage{seqsplit}
\usepackage{xstring}

\numberwithin{equation}{section}

\newcommand{\N}{\mathbb N}
\newcommand{\Z}{\mathbb Z}

\newcommand{\R}{\mathbb R}

\newcommand{\bC}{\mathbb C}

\newcommand{\C}{\mathbb C}

\newcommand{\cB}{\mathcal B}
\newcommand{\cC}{\mathcal C}
\newcommand{\cE}{\mathcal E}

\newcommand{\cH}{\mathcal H}
\newcommand{\cJ}{\mathcal J}
\newcommand{\cK}{\mathcal K}
\newcommand{\cL}{\mathcal L}
\newcommand{\cM}{\mathcal M}
\newcommand{\cO}{\mathcal O}

\newcommand{\cS}{\mathcal S}
\newcommand{\cT}{\mathcal T}

\newcommand{\cX}{\mathcal X}
\newcommand{\cY}{\mathcal Y}
\newcommand{\cZ}{\mathcal Z}

\newcommand{\cV}{\mathcal V}
\newcommand{\cW}{\mathcal W}

\newcommand{\HN}{\bigwedge^N \mathcal{H}}

\newcommand{\normH}[1]{\norm{#1}_\mathcal{H}}

\newcommand{\innerprodH}[2]{\innerprod{#1}{#2}_{\cH}}

\newcommand{\normHN}[1]{\norm{#1}_{\cH, N}}

\newcommand{\Id}{\operatorname{Id}}

\usepackage[nobysame,alphabetic,initials]{amsrefs}

\DefineSimpleKey{bib}{how}
\DefineSimpleKey{bib}{mrclass}
\DefineSimpleKey{bib}{mrnumber}
\DefineSimpleKey{bib}{fjournal}
\DefineSimpleKey{bib}{mrreviewer}

\renewcommand{\PrintDOI}[1]{%
  \href{http://dx.doi.org/#1}{{\tt DOI:#1}}%
}
\renewcommand{\eprint}[1]{#1}

\BibSpec{book}{%
    +{}  {\PrintPrimary}                {transition}
    +{.} { \PrintDate}                  {date}
    +{.} { \textit}                     {title}
    +{.} { }                            {part}
    +{:} { \textit}                     {subtitle}
    +{,} { \PrintEdition}               {edition}
    +{}  { \PrintEditorsB}              {editor}
    +{,} { \PrintTranslatorsC}          {translator}
    +{,} { \PrintContributions}         {contribution}
    +{,} { }                            {series}
    +{,} { \voltext}                    {volume}
    +{,} { }                            {publisher}
    +{,} { }                            {organization}
    +{,} { }                            {address}
    +{,} { }                            {status}
    +{,} { \PrintDOI}                   {doi}
    +{,} { \url}                        {url}
    +{,} { \PrintISBNs}                 {isbn}
    +{}  { \parenthesize}               {language}
    +{}  { \PrintTranslation}           {translation}
    +{;} { \PrintReprint}               {reprint}
    +{.} {}                             {transition}
}
\BibSpec{article}{%
    +{}  {\PrintAuthors}                {author}
    +{,} { \textit}                     {title}
    +{.} { }                            {part}
    +{:} { \textit}                     {subtitle}
    +{,} { \PrintContributions}         {contribution}
    +{.} { \PrintPartials}              {partial}
    +{,} { }                            {journal}
    +{}  { \textbf}                     {volume}
    +{}  { \PrintDatePV}                {date}
    +{,} { \issuetext}                  {number}
    +{,} { \eprintpages}                {pages}
    +{,} { }                            {status}
    +{,} { \PrintDOI}                   {doi}
    +{,} { \eprint}        {eprint}
    +{}  { \PrintTranslation}           {translation}
    +{;} { \PrintReprint}               {reprint}
    +{.} { }                            {note}
    +{.} {}                             {transition}
}
\BibSpec{collection.article}{%
    +{}  {\PrintAuthors}                {author}
    +{,} { \textit}                     {title}
    +{.} { }                            {part}
    +{:} { \textit}                     {subtitle}
    +{,} { \PrintContributions}         {contribution}
    +{,} { \PrintConference}            {conference}
    +{}  {\PrintBook}                   {book}
    +{,} { }                            {booktitle}
    +{,} { }                            {series}
    +{,} { vol.~}                       {volume}
    +{,} { \PrintDateB}                 {date}
    +{,} { pp.~}                        {pages}
    +{,} { }                            {publisher}
    +{,} { }                            {organization}
    +{,} { }                            {address}
    +{,} { }                            {status}
    +{,} { \PrintDOI}                   {doi}
    +{,} { \eprint}        {eprint}
    +{}  { \parenthesize}               {language}
    +{}  { \PrintTranslation}           {translation}
    +{;} { \PrintReprint}               {reprint}
    +{.} { }                            {note}
    +{.} {}                             {transition}
}
\BibSpec{misc}{%
  +{}{\PrintAuthors}  {author}
  +{,}{ \textit}      {title}
  +{.}{ }             {how}
  +{}{ \parenthesize} {date}
  +{,} { available at \eprint}        {eprint}
  +{,}{ available at \url}{url}
  +{,}{ }             {note}
  +{.}{}              {transition}
}

\newcommand{\innerprod}[2]{\langle #1, #2 \rangle}
\usepackage{amsthm}
\theoremstyle{plain}
\newtheorem{theorem}{Theorem}[section]
\newtheorem{proposition}[theorem]{Proposition}
\newtheorem{lemma}[theorem]{Lemma}
\newtheorem{corollary}[theorem]{Corollary}
\newtheorem*{lemma*}{Lemma}

\theoremstyle{definition}
\newtheorem{definition}[theorem]{Definition}

\theoremstyle{remark}
\newtheorem{example}[theorem]{Example}
\newtheorem{remark}[theorem]{Remark}

\theoremstyle{definition}
\newtheorem{innercustomthm}{Convention}
\newenvironment{customthm}[1]
  {\renewcommand\theinnercustomthm{#1}\innercustomthm}
  {\endinnercustomthm}

\usepackage{tikz-cd}

\tikzset{%
  symbol/.style={
    draw=none,
    every to/.append style={
      edge node={node [sloped, allow upside down, auto=false]{$#1$}}
    },
  },
}

\date{17 October 2025; new version 19 December 2026}

\author{Snorre Bergan}
\address{Department of Mathematics, University of Oslo, P.O. box 1053, Blindern, 0316 Oslo, Norway}
\email{snorrber@math.uio.no}

\author{Håkon R. Fredheim}
\address{Hylleraas Centre for Quantum Molecular Sciences, Department of Chemistry, University of Oslo, P.O. box 1053, Blindern, 0316 Oslo, Norway}
\email{h.r.fredheim@kjemi.uio.no}

\author{Simen Kvaal}
\address{Hylleraas Centre for Quantum Molecular Sciences, Department of Chemistry, University of Oslo, P.O. box 1053, Blindern, 0316 Oslo, Norway}
\email{simen.kvaal@kjemi.uio.no}

\author{Nadia S. Larsen}
\address{Department of Mathematics, University of Oslo, P.O. box 1053, Blindern, 0316 Oslo, Norway}
\email{nadiasl@math.uio.no}

\author{Sergey Neshveyev}
\address{Department of Mathematics, University of Oslo, P.O. box 1053, Blindern, 0316 Oslo, Norway}
\email{sergeyn@math.uio.no}

\title{%
  \large Mathematical coupled cluster theory \\ \smallskip
  \small Abstract formulation of coupled cluster methods in a bivariational setting \\}
\DeclareRobustCommand{\SkipTocEntry}[5]{}

\begin{document}

\begin{abstract}
This work provides a comprehensive overview of the mathematical foundations of coupled cluster theory and establishes new results on nonlinear error estimation for bivariational eigenvalue approximation and on algebras of cluster operators in an abstract functional-analytic setting. We also develop a bivariational formulation of error estimation theorems for coupled cluster methods, complementing earlier results of Rohwedder--Schneider, Laestadius--Kvaal, Hassan--Maday--Wang, and Hassan--Maday. 
\end{abstract}

\makeatletter
\@namedef{subjclassname@2020}{\textup{2020} Mathematics Subject Classification}
\makeatother


\maketitle
\setcounter{tocdepth}{2}
\tableofcontents


\addtocontents{toc}{\SkipTocEntry}\subsection*{Acknowledgements}

This research was partly funded by the Research Council of Norway through the project "Mathematics for quantum computation and many-body theory (QOMBINE)" [project no. 324944], the "Hyleraas Centre for Quantum Molecular Sciences" [project no. 262695], and  "QSTAR - Centre for Quantum Computing and Applications" [project no. 361617]. N.S.L. acknowledges support of the Institut  Henri Poincar{\'e} ({{UAR} \({839}\) {CNRS-Sorbonne Universit{\'e}}}), during the final stages of writing of this manuscript.

\section{Introduction}
\label{sec:introduction}
The aim of this article is to provide a general abstract framework for the formulation and error analysis of \emph{Coupled-Cluster (CC) theory}, a powerful class of computational methods employed in quantum chemistry, nuclear physics, and materials science for solving the time-independent Schrödinger equation, i.e., estimation of eigenpairs $(E,\Psi)$ of self-adjoint operators bounded from below over many-fermion Hilbert spaces. The CC methods have in common the \emph{exponential ansatz} for the many-fermion wavefunction in terms of cluster operators: $\Psi = \exp(T)\Psi_0$, where~$T$ is a \emph{cluster operator} in an abelian algebra of bounded operators $\cC$,  acting on a \emph{reference state}~$\Psi_0$. (These concepts will be rigorously defined below.) In the CC method, the Schrödinger equation is formulated as a nonlinear root equation in terms of the operator $T$, which is solved approximately in a subspace of $\cC$ using the Galerkin method. There are currently several different computational methods falling under the umbrella term ``CC theory'', and in this work we focus on the widely used ``standard CC method''~\cite{Bartlett2007}, as well as the ``extended CC method'' (ECC) developed by J.S.~Arponen and coworkers in the 1980s~\cites{ARPONEN1983311,arponen_extended_1987}. While the latter method is largely considered to be impractical due to its computational cost, it is formulated using \emph{the bivariational principle}, an extension of the usual Rayleigh--Ritz variational characterization of eigenvalues of self-adjoint operators to the case where operators are not necessarily self-adjoint, and the left and right eigenvectors consequently are formally independent variables. This principle can also be used to formulate the standard CC method, yielding the so-called ``Lagrangian formulation'' of the CC method~\cites{adamowicz_analytical_1984,Helgaker1988}. Having a variational formulation eases error estimation, which motivates the study of the bivariational principle itself.

The exponential ansatz can be traced back to the proof of the so-called Linked-Cluster Theorem of many-body perturbation theory by J.~Hubbard in 1957~\cite{hubbard_description_1957}, the knowledge of which prompted F.~Coester and H.~Kümmel to treat the exponential ansatz as useful also in non-perturbative nuclear structure calculations~\cites{coester_bound_1958,coester_short-range_1960}. At the time, the working equations were perceived by the community as much too involved for practical computation~\cite{kummel_origins_1991}. However, the idea was picked up by quantum chemists in the 1960s, including J.~Čížek and J.~Paldus, who turned CC theory into a practical tool~\cites{sinanoglu_manyelectron_1962,cizek_correlation_1966,paldus_correlation_1972,bartlett_coupled-cluster_1989,Bartlett2007}. As an interesting turn of events, CC theory was reintroduced in nuclear physics in the 2000s~\cites{deanCoupledclusterApproachNuclear2004a,kowalski_coupled_2004}. There are also applications of CC theory to solid-state theory, see, e.g.~\cites{gruber_applying_2018,ye_periodic_2024}. Today, CC theory comprises a range of methods that are among the most important computational tools of quantum chemistry and nuclear physics.

On the mathematical side, the first \emph{a priori} error analysis was done by T.~Rohwedder and R.~Schneider~\cites{Schneider2009,Rohwedder2013,RohwedderSchneider2013ErrorEstimates}, using  Zarantonello's Theorem and local strong monotonicity of the standard CC equations. Based on this work, S.~Kvaal and A.~Laestadius developed an error analysis of the ECC method~\cite{KvaalLaestadius2018}. In calculations, local strong monotonicity is found to be a strong assumption that may fail. Based on this observation, M.~Hassan, Y.~Maday, and
Y.~Wang~\cite{Hassan2023} developed an inf-sup analysis
of the standard CC method. Hassan and
Maday~\cite{hassan2023b} subsequently extended this
approach to more general CC discretizations, deriving
both a priori and a posteriori error estimates. A.~Laestadius and M.A.~Csirik also studied Galerkin discretizations and the set of solutions of the Galerkin discretized CC equations by means of topological degree theory~\cites{csirikCoupledClusterTheoryRevisited2023,csirikCoupledClusterTheoryRevisited2023a}.

The contribution of the present work complements and extends the mathematical literature on CC theory in several ways: Firstly, we provide an abstract formulation of the weak form of the Schrödinger equation for many-fermion systems, thereby making our analysis valid for a broad range of settings, from quantum chemistry to nuclear physics. Secondly, we formulate the notion of cluster algebras independently of the physical problem, and study their properties. Next, the bivariational principle is introduced in a rigorous manner, covering a general class of CC methods under one umbrella. Moreover, \emph{a priori} and \emph{a posteriori} error analysis for Galerkin approximations of the bivariational principle are formulated generally using a refinement of a theorem by G.~Caloz and J.~Rappaz~\cite{CalozRappaz1997}. Finally, we place the existing error analyses by Rohwedder--Schneider and Kvaal--Laestadius in the bivariational setting, thereby uniting much of the existing literature in the present abstract setting.

We now give a brief overview of the paper. We begin in Section 2 with preliminaries and notation. After introducing the Schrödinger equation, we review Gelfand triples and sesquilinear forms, present its weak formulation, and define elliptic forms as the central analytical objects of our framework. We then discuss closed and semibounded Hermitian forms and their connection to self-adjoint operators through representation theorems and form domains, following mainly \cites{Reed-Simon2} and \cite{Grubb2009}. We develop bivariational methods for eigenvalue estimation, extending the Rayleigh–Ritz principle to a setting where quantum states and their duals are independent.

In Section 3,  we define Galerkin discretizations and, following Caloz--Rappaz \cite{CalozRappaz1997}, present an error estimation theorem providing both \emph{a priori} and \emph{a posteriori} bounds for approximate eigenpairs.

Section 4 constructs the cluster algebra in a second-quantization framework. Using the operator algebraic formulation of Bratteli--Robinson \cite{BratteliVol2} and de la Harpe--Jones \cite{Harpe_CAR}, we start from Fermi--Fock space and creation and annihilation operators to define excitation operators and endow the space of cluster operators with a Hilbert space structure. This formalism abstracts and extends the constructions of Rohwedder--Schneider \cites{RohwedderPhD,Schneider2009}.

In Section 5, we shift focus to a particular class of Hamiltonians, so-called one-body operators. We analyze these operators and their associated form domains using spectral perturbations of the associated single-particle Hamiltonians. These constructions generalize similar results in the CC literature in a more abstract setting, and also serve as a tool which might be applicable in other contexts.

Section 6 further refines the theory by discussing cluster algebras associated with Gelfand triples. We examine how cluster operators act on form domains, establishing norm estimates of cluster operators  by utilizing the results of Section 5. The work in Sections 5 and 6 builds on Rohwedder--Schneider \cites{RohwedderPhD,Schneider2009}, and represents a generalization of their main findings about boundedness of cluster operators. We draw on techniques of functional analysis and operator algebras, following  Bratteli--Robinson \cite{BratteliVol2}, Reed--Simon \cites{Reed-Simon2,Reed-Simon4} and Grubb \cite{Grubb2009}.

In Section 7, we focus on error analysis of coupled-cluster methods, formalizing Galerkin approximations and analyzing the accuracy of both the traditional and extended coupled-cluster methods. This includes a detailed treatment of Arponen’s extended coupled-cluster method \cite{ARPONEN1983311} in the bivariational context, for which we provide an error estimation theorem based on Laestadius--Kvaal \cite{KvaalLaestadius2018}. We conclude by providing error estimates for the traditional coupled-cluster method building on work by Rohwedder--Schneider \cite{RohwedderSchneider2013ErrorEstimates}.

\smallskip

\noindent{\bf AI declaration.} The first version of the paper was finished in the fall of 2025 and has been available as a preprint since then. In the fall of 2026 we used OpenAI's ChatGPT as a proofreading tool. It helped to weed out misprints and inaccuracies and suggested how to streamline and correct some of the arguments and improve the exposition. We take full responsibility for the final text.

\section{Preliminaries}
\label{sec:schroedinger}
\subsection{The Schrödinger equation}

Let $(\mathcal{X},\braket{\cdot,\cdot})$ be a complex separable Hilbert space, and let $\hat{H} : D(\hat{H}) \to \mathcal{X}$ be a self-adjoint operator in $\mathcal X$. 
The time-independent Schrödinger equation is the eigenvalue equation of $\hat{H}$: Find a nonzero $\psi \in D(\hat H)$ and a real $\lambda$ such that
\begin{equation}
    \hat{H}\psi =  \lambda \psi. \label{eq:se}
\end{equation}
We will be interested in the many-fermion Schrödinger equation from non-relativistic quantum theory, where the operator $\hat{H}$ is \emph{the Hamiltonian} of the system under study, and represents its total energy, and the Hilbert space $\mathcal{X}$ is the space containing the quantum states of the many-fermion system. We assume that $\hat{H}$ is \emph{lower semibounded}, i.e., that for some $\lambda_0 \in \R$, $\hat H + \lambda_0\Id$ is positive definite. Furthermore, we must assume that eigenvalues exist. There are classical results for the lower semiboundedness of $\hat H$ and existence of eigenvalues of $\hat H$ for many quantum systems.  For a Hamiltonian describing a system of electrons and nuclear cores, i.e., for molecular systems, the existence of a lowest eigenvalue of $\hat H$ corresponds to the existence of a bound state of the system. Furthermore, higher eigenvalues correspond to excited states of the system, and the continuous spectrum of $\hat H$ corresponds to \emph{unbound} states. There are classical existence results for bound states of the Born-Oppenheimer many-electron Hamiltonian. For instance, a theorem due to Zhislin~\cite{GustafsonSigal2011}*{Theorem 10.3} states that neutral or positively charged molecules have spectra composed of an infinite point spectrum with finite multiplicities below the essential spectrum $[\Sigma,+\infty)$, and the HVZ theorem (Hunziker--van Winter--Zhislin) relates spectra of $N$-body systems to those of $N'<N$-body systems~\cite{GustafsonSigal2011}*{Theorem 10.2}.

Most computational methods in use in physics and chemistry for the eigenvalue problem \eqref{eq:se} are in some way or another based on a \emph{variational Galerkin approach}. The strong form of the eigenvalue problem is then replaced with a weak formulation, which we describe shortly. In brief terms, in the weak formulation, the self-adjoint operator $\hat{H} : D(\hat{H})\to \cX$ is replaced by a unique \emph{elliptic sesquilinear form} $h : \cY \times \cY \to \C$, $\cY = Q(\hat{H}) \supseteq D(\hat{H})$ is called the \emph{form domain} of $\hat{H}$.

Essential references for this section include Refs.~\cites{Simon1971,ReedSimon1980,Schmuedgen2012,lions_mathematical_1988}.

\subsection
{Duality for Hilbert spaces and Gelfand triples}\label{subsection: scale of spaces}  In this paper,  all Hilbert spaces have complex scalars and are assumed to be separable. The inner products will always be conjugate linear in the first argument and linear in the second.

Given a Hilbert space $\cY$ with inner product $\braket{\cdot,\cdot}_\cY$, we let $\cY^*$ denote the dual space of bounded linear functionals on $\cY$.
We let $\cY^\times$ denote the space of bounded antilinear functionals on $\cY$.
For our purposes it will be relevant to consider the pairing between $\cY$ and $\cY^\times$ to be implemented by a Gelfand triple. This is  standard in the study of partial differential operators and there are many sources which cover it in some fashion. We refer primarily to \cite{Grubb2009}, though we warn the reader that the choice of antilinearity in the second variable of the inner product is opposite to ours.

Assume that $\cX$ is a Hilbert space  with inner product $\braket{\cdot,\cdot}_\cX$ such that  $\cY \subset \cX$ is a dense subspace and  there is a positive constant $M>0$ with the property that
\begin{equation}\label{eq:continuous-embedding-norm}
\|\psi\|_\cY \geq M \|\psi\|_\cX\text{ for all }\psi\in \cY.
\end{equation}
It follows that the inclusion $\cY\subset \cX$ is continuous. In the terminology of \cite{Grubb2009}, the embedding $\cY\subset \cX$ is an \emph{algebraic, topological and dense embedding}. There is an injective, continuous map with dense range $\ell:\mathcal X\hookrightarrow \mathcal Y^\times$ given by
\begin{equation}\label{eq X embeds in Y times}
\ell_\zeta:= \bigl(\varphi\mapsto \braket{\varphi,\zeta}_\cX\bigr)  \text{ for }\zeta \in \cX, \varphi\in \cY,
\end{equation}
 see  \cite{Grubb2009}*{Lemma 12.16}. We identify $\zeta \in \cX$ with its image in $\cY^\times$, thus in  particular we identify $\psi\in \cY$ with $\ell_\psi$. Therefore the duality pairing $\langle\cdot,\cdot\rangle_{\cY\times\cY^\times}:\cY\times\cY^\times \to \C$ satisfies
\begin{equation}\label{eq duality pairing Y Ycross}
\braket{\varphi,\zeta}_{\cY\times\cY^\times}=\ell_\zeta(\varphi)=\braket{\varphi,\zeta}_\cX  \text{ for all } \zeta\in\cX,\varphi\in \cY.
\end{equation}
This equality may be regarded  as saying that
the duality pairing of $\cY$ and $\cY^\times$  extends the scalar  product $\braket{\cdot,\cdot}_\cX$  on $\cX$,
see \cite{Grubb2009}*{comment after Lemma 12.16}.

Summarizing, an algebraic, topological and dense embedding $\cY\subset \cX$  yields embeddings
\begin{equation}\label{eq-Gelfand-triple}
\cY \subset \cX \subset \cY^\times.
\end{equation}
We refer to such a triple as a \emph{scale of spaces} or a \emph{Gelfand triple} and to $\cX$ as  \emph{the pivot space} of the triple.

\subsection{Sesquilinear forms and  ellipticity} Let $\mathcal{Y}$ be a  Hilbert space. A sesquilinear form on~$\cY$ is a map $h : \cY\times \cY \to \bC$ that is antilinear in the first argument and linear in the second argument. Such a map sometimes arises from a map $h_0(\varphi,\psi)$ defined for $\varphi, \psi$ in  a subspace  $D(h_0)$ of
$\cX$, referred to as the domain of $h_0$.

A form $h$ is \emph{bounded} (continuous) if there exists a constant $C \geq 0$ such that for all $\varphi,\psi\in \cY$,
\begin{equation}\label{eq:garding0.5}
    |h(\varphi,\psi)| \leq C \|\varphi\|_\cY \|\psi\|_\cY.
\end{equation}
For a bounded form $h$ we let $C_h$ denote the infimum of all such positive constants $C$. Note that
\begin{equation}\label{Eq: constant for bounded form}
    C_h = \sup_{\varphi,\psi\neq 0} \frac{|h(\varphi,\psi)|}{\|\varphi\|_\cY\|\psi\|_\cY}.
\end{equation}
A form $h$ is \emph{Hermitian} provided that  $h(\varphi,\psi) = \overline{h(\psi,\varphi)}$ for all $\varphi,\psi\in \cY$.

In the next definition we fix our terminology on \emph{ellipticity}, also known as \emph{coercivity} or \emph{Gårding's inequality}.

\begin{definition}[Elliptic forms on Gelfand triples] \label{def:forms} Assume that $\cY\subset \cX$ is an algebraic, topological and dense embedding as in subsection~\ref{subsection: scale of spaces} and $h$ is a bounded sesquilinear form on~$\mathcal{Y}$.
The form $h$ is said to be $(\cX,\cY)$-\emph{elliptic}, or simply \emph{elliptic}, if there exist constants $\lambda_0\in\R$ and $c>0$ such that
\begin{equation*}
   \operatorname{Re} h(\varphi,\varphi) + \lambda_0 \|\varphi\|^2_\cX \geq c \|\varphi\|_\cY^2 \text{ for all }\varphi\in\cY.
\end{equation*}
\end{definition}
Non-Hermitian elliptic forms are also called \emph{sectorial forms}, see Ref.~\cite{Schmuedgen2012} or Ref.~\cite{lions_mathematical_1988}.
If  $h$ is Hermitian, then $(\cX,\cY)$-ellipticity becomes
\begin{equation} \label{eq:garding}
   h(\varphi,\varphi) + \lambda_0 \|\varphi\|^2_\cX \geq c \|\varphi\|_\cY^2 \text{ for all }\varphi\in\cY.
\end{equation}
The inequality \eqref{eq:garding} is known as a \emph{Gårding estimate for $h$}. It is also known as $\cY$-\emph{coercivity} for $h$.

\begin{remark}\label{rmk-unique-ip-from-elliptic} We note the following important observation. Given a dense subspace $\cY\subset\cX$ and a bounded Hermitian form $h$ on $\cY$, up to equivalence there is at most one norm on $\cY$ such that $\cY\hookrightarrow \cX$ is an algebraic, topological and dense  embedding and the Hermitian form $h$ is $(\cX,\cY)$-elliptic as   in Definition~\ref{def:forms}. Indeed, suppose that \eqref{eq:continuous-embedding-norm}, \eqref{eq:garding0.5} and  \eqref{eq:garding} hold for an inner product $\braket{\cdot,\cdot}_\cY$ and  constants $M>0$, $C\ge0$, $\lambda_0\in\R$ and $c>0$.
If $\braket{\cdot,\cdot}'_\cY$ is another inner product on $\cY$ satisfying the same conditions with the corresponding constants $\lambda_0'$ and $c'$ in \eqref{eq:garding}, we have
$$
(\|\varphi\|'_\cY)^2\le\frac{1}{c'}(h(\varphi,\varphi)+\lambda_0'\|\varphi\|^2_\cX)\le \frac{1}{c'}(C+\frac{|\lambda_0'|}{M^2})\|\varphi\|^2_\cY
$$
for all $\varphi\in \cY$. Since a  similar inequality holds with the roles of $\|\cdot\|'_\cY$ and $\|\cdot\|_\cY$ swapped, we see that the norms on $\cY$ are equivalent.
\end{remark}

Next we present a useful characterization of ellipticity. For this we recall the following notions. 
Suppose that $\cX$ is a Hilbert space with inner product $\braket{\cdot,\cdot}_\cX$. A sesquilinear form $h$ on a subspace $\cY\subset\cX$ is \emph{semibounded from below }on  $\mathcal X$ if there exists $\eta\in\R$ such that for all $\varphi\in\cY$ we have
\begin{equation}\label{eq:garding1}
\operatorname{Re}h(\varphi,\varphi)+\eta\|\varphi\|^2_\cX\ge0.
\end{equation}
We shall henceforth simply write semibounded (and omit from below). 
If the form is Hermitian, then we can drop the real part of $h(\varphi,\varphi)$ in the defining inequalities for  lower semiboundedness.

We first record a simple observation, whose verification is left to the reader.

\begin{lemma}\label{eq-semibd-new-ip}
 Let $\cX$ be a complex Hilbert space and $h$ a semibounded Hermitian form on a subspace $\cY$ of $\cX$. For any constant $k>\eta$, the assignment
 \begin{equation}\label{eq-new-ip-from-semibd}
 \braket{\varphi,\psi}_{\cY}:=h(\varphi,\psi) + k\braket{\varphi,\psi}_\cX, \varphi,\psi\in \cY
 \end{equation}
 defines an inner product on $\cY.$

 \end{lemma}
Next we introduce a condition on $h$ which will ensure that $\cY$ is complete in the norm $\Vert \cdot\Vert_{\cY}$, so that it becomes a Hilbert space in its own right.

A Hermitian form $h$ on a subspace $\cY$ of $\cX$ is \emph{closed} on $\cX$ if whenever we have a sequence $\{\varphi_n\}_n$ in $\cY$ such that $\varphi_n \xrightarrow{\|\cdot\|_\cX}\varphi\in\cX$ and
\begin{equation}\label{eq:garding2}
\lim_{n,m\to\infty}h(\varphi_n-\varphi_m,\varphi_n-\varphi_m)=0,
\end{equation}
then  $\varphi\in\cY$ and $\lim_n h(\varphi-\varphi_n,\varphi-\varphi_n)=0$.

\begin{proposition}\label{prop:closed-forms}
Let $\cX$ be a Hilbert space, $\cY\subset\cX$ a dense subspace and  $h$ a Hermitian form on $\cY$. Then the following conditions are equivalent:
\begin{enumerate}
    \item There is a scalar product $\braket{\cdot,\cdot}_{\cY}$ on ${\cY}$ making it into a Hilbert space $\cY$ such that $\cY\subset \cX$ is an algebraic, topological and dense embedding
    and $h$  is $(\cX,\cY)$-elliptic.
    \item The form $h$ is closed and semibounded on $\cX$.
\end{enumerate}

\end{proposition}
\begin{proof}
Assume that condition (1) is satisfied. Then \eqref{eq:continuous-embedding-norm}, \eqref{eq:garding0.5} and  \eqref{eq:garding}  hold for some constants $M>0$, $C\ge0$, $\lambda_0\in\R$ and $c>0$.  Hence
\eqref{eq:continuous-embedding-norm} and \eqref{eq:garding} imply that
$$
0\le h(\varphi,\varphi)+\lambda_0\|\varphi\|^2_\cX-c\|\varphi\|^2_\cY\le h(\varphi,\varphi)+(\lambda_0-c\, M^2)\|\varphi\|^2_\cX,
$$
so $h$ is semibounded. Next, if $\cY\ni\varphi_n\to\varphi$ in $\cX$ and \eqref{eq:garding2} holds, then the Gårding estimate \eqref{eq:garding} shows that $\{\varphi_n\}_n$ is a Cauchy sequence in $\cY$, hence $\varphi_n\to\varphi$ in $\cY$. In other words, $\|\varphi-\varphi_n\|_{\cY}\to0$. Then \eqref{eq:garding0.5} implies that $\lim_n h(\varphi-\varphi_n,\varphi-\varphi_n)=0$. Therefore $h$ is closed.

Assume now that (2) is satisfied. By Lemma~\ref{eq-semibd-new-ip} with $k=\eta +1$, we obtain an inner product on $\cY$ given by
\begin{equation*}\label{eq:scalar-product}
\braket{\varphi,\psi}_\cY=h(\varphi,\psi)+(\eta+1)\braket{\varphi,\psi}_\cX.
\end{equation*}
It is immediate that inequalities \eqref{eq:continuous-embedding-norm}--\eqref{eq:garding} are satisfied, with constants $M=1$, $C=1+|\eta+1|$, $\lambda_0=\eta+1$ and $c=1$. We have to check that $\cY$ is complete. Assume  $\{\varphi_n\}_n$ is a Cauchy sequence in $\cY$. Then it is also a Cauchy sequence in $\cX$, hence $\varphi_n\to\varphi$ in $\cX$ and
$$
h(\varphi_n-\varphi_m,\varphi_n-\varphi_m)=\|\varphi_n-\varphi_m\|_{\cY}^2-(\eta+1)\|\varphi_n-\varphi_m\|_\cX^2\to0
$$
as $n,m\to\infty$. As $h$ is closed, we conclude that $\varphi\in\cY$ and $\lim_n h(\varphi-\varphi_n,\varphi-\varphi_n)=0$. But then by the definition of the scalar product on $\cY$ we have $\|\varphi-\varphi_n\|_{\cY}\to0$. This proves the claim on~$\cY$.
\end{proof}

\begin{remark}
    While the mathematical structure of closed Hermitian forms is somewhat simpler than that of elliptic forms, in practical settings it is often easier to verify the conditions of ellipticity. Moreover, the constants appearing in the Gårding estimate~\eqref{eq:garding} are often tied to physical properties of the system under study.
\end{remark}

\subsection{Sesquilinear elliptic forms and associated operators}
Having established that closed and semibounded Hermitian forms are equivalent to elliptic Hermitian forms on Gelfand triples, we can combine the  representation theorem for closed Hermitian forms \cite{ReedSimon1980}*{Theorem VIII.15} with Proposition~\ref{prop:closed-forms} to obtain a representation theorem for elliptic forms in the sense of our Definition~\ref{def:forms}.

In order to fix  necessary notation for the remainder of this paper, we recall some standard notions and constructions about operators and forms. We follow the presentation in \cite{Grubb2009}.

\begin{definition}\label{Definition: Self-adjoint operator associated to h}
    Let $\cY \subset \cX \subset \cY^\times$ be a Gelfand triple and $h$ be a sesquilinear form on
 $\cY$. We define an operator $\hat H$ in $\cX$ with domain
    \[
D(\hat{H}):=\{\psi\in \cY\mid \exists \eta\in \cX \text{ such that }h(\varphi,\psi)=\braket{\varphi,\eta}_\cX,\,\forall \varphi\in \cY\}
\]
by $\hat{H}\psi:=\eta$ for $\psi\in D(\hat{H})$, with $\eta$ being unique since $\cY$ is dense in $\cX.$ If $h$ is $\cY$-bounded, then we define the associated bounded operator $H\in \mathcal B(\cY,\cY^\times)$ by $H\psi:=h(\cdot,\psi)$.
\end{definition}

Note that since by definition we have $\braket{\varphi,\hat H\psi}_\cX=h(\varphi,\psi)$, the operator $H$ is an extension of~$\hat H$.

The following result can be found, for example, in \cite{Grubb2009}, see Theorem 12.18 and Corollary 12.19 for part (a), and Corollary 12.22 together with Theorem 12.26 for (b).
\begin{theorem}[Representation theorem for elliptic Hermitian forms]\label{theorem: representation theorem semibouned sesq forms revised}\mbox{\ }
\begin{enumerate}
\item[(a)] Let $\cY \subset \cX \subset \cY^\times$ be a Gel\-fand triple with constant $M$ as in \eqref{eq:continuous-embedding-norm} and suppose that $h$ is an
    $(\cX,\cY)$-elliptic Hermitian form with constants $\lambda_0,c$ as in \eqref{eq:garding}. Then the operator $\hat H$ introduced in Definition \ref{Definition: Self-adjoint operator associated to h} is self-adjoint and semibounded from below, with the lower bound $m(\hat{H})\geq cM^2-\lambda_0$.

   \item[(b)] Let $\hat H : D(\hat H)\rightarrow \cX$ be a semibounded self-adjoint operator on $\cX$. Then there exist a Gelfand triple $\cY \subset \cX \subset \cY^\times$ and  a unique
    $(\cX,\cY)$-elliptic Hermitian form $h$ such that $\hat H$ is the self-adjoint operator associated to $h$ in Definition \ref{Definition: Self-adjoint operator associated to h}. Furthermore, $\cY$ is unique up to equivalent inner product.
    \end{enumerate}
\end{theorem}

Since the form $h$ associated with $\hat{H} : D(\hat{H}) \to  \cX$ in part (b) of the representation theorem is uniquely determined, the domain $\cY$ is often called \emph{the form domain of $\hat{H}$}, and we shall follow this practice. We  employ the notation $Q(\hat{H}):=\cY$, and think of this as a Hilbert space with inner product $\langle \cdot,\cdot\rangle_\cY.$

\begin{remark}\label{remark:operator-extension}
(i) The operator $\hat{H}$ from Definition \ref{Definition: Self-adjoint operator associated to h} is known as the \emph{variational operator}, or the Lax--Milgram operator, associated with $(\cX,\cY,h)$.

(ii) Given a semibounded self-adjoint operator $\hat H$, the form domain $Q(\hat H)=\cY$ can be explicitly defined as the completion of $D(\hat{H})$ under the norm
\[
\Vert \varphi\Vert_{\cY}:= \braket{\varphi, (\hat{H} +k)\varphi}_\cX^{1/2},
\]
for a suitably large constant $k$. The form $h$ is defined on $\cY$  by first letting $h_0(\varphi,\psi):=\braket{\varphi,\hat{H}\psi}_\cX$ when $\varphi,\psi \in D(\hat{H})$ and extending by continuity. The $(\cX,\cY)$-ellipticity of $h$ then takes the form:
 \[\forall \varphi \in D(\hat H): \langle \varphi,\hat H\varphi\rangle_\cX + \lambda_0\|\varphi\|_\cX^2\geq c\|\varphi\|^2_\cY,\]
for suitable constants $\lambda_0,c$ given by the data on $\hat{H}$. (We do not give the details here but refer the interested reader to \cite{Grubb2009}*{Theorem 12.26}). Viewed as a subspace of $\cX$, the form domain coincides with the domain of the square root of $\hat{H} +k$:
\begin{equation}\label{eq:form domain as domain of square root}
 \cY=D\bigl((\hat{H} +k)^{1/2}\bigr).
\end{equation}
\end{remark}

\begin{customthm}{A}\label{convention-A}
In the sequel, given the input  of a semibounded self-adjoint operator $\hat{H}$ with domain $D(\hat{H})\subset \cX$, we will work, whenever convenient, with the bounded operator $H$ defined on the form domain $\cY$ associated with $\hat{H}$.

More precisely, we shall take $\mathcal Y, \mathcal X$, $h$ and $H$ to represent:
    \begin{itemize}
        \item A subspace  $\mathcal Y \subset \mathcal X$ which is algebraically, topologically and densely embedded in $\cX$, with constant $M>0$ satisfying \eqref{eq:continuous-embedding-norm}.
        \item An $(\mathcal X,\mathcal Y)$-elliptic Hermitian form $h$ such that the corresponding self-adjoint operator given by Theorem~\ref{theorem: representation theorem semibouned sesq forms revised} coincides with $\hat H$, and with the associated bounded operator $H\in \mathcal B(\cY,\cY^\times)$ satisfying \begin{equation}\label{pairing Y with Y bar}
    h(\varphi,\psi)=\langle \varphi,H\psi\rangle_{\cY\times\cY^\times}
    \end{equation}
for all $\varphi,\psi\in \cY$.
    \end{itemize}
\end{customthm}
For simplicity of notation, we shall often denote \[\langle \varphi,\psi \rangle := \langle \varphi,\psi\rangle_\cX\] for all $\varphi,\psi\in \cX$ and \[\langle \varphi,\psi\rangle := \langle \varphi,\psi\rangle_{\cY\times\cY^\times}\]
whenever $\varphi\in \cY$ and $\psi\in \cY^\times$. The embedding \eqref{eq X embeds in Y times} ensures that there is no conflict between the notations above. We shall also often take the unadorned norm to denote the $\cX$-norm,
\[\|\psi\|:=\|\psi\|_\cX.\]

\begin{example}\label{example: standard Hamiltonian}
For $\cX = L^2(\R^3)$, the Schrödinger operator $\hat{H} = -\tfrac{1}{2}\Delta - \frac 1r$ is self-adjoint with domain $D(\hat H) = H^2(\R^3)$, a Sobolev space. It is well-known that the infimum of the spectrum of~$\hat{H}$ is~$-1/2$. Hence $\hat{H}$ is lower semibounded. The associated elliptic form is
\[ h(\varphi,\psi) = \frac{1}{2}\left\langle\nabla\varphi,\nabla\psi\right\rangle - \left\langle\varphi,\frac 1r\psi\right\rangle, \]
with domain the Sobolev space $H^1(\R^3)$. In physical terms $H^1(\R^3)$ consists of the states that have finite kinetic energy. The extension $H : H^1(\R^3)\to (H^1(\R^3))^\times$ is given by $H\psi := h(\cdot,\psi).$ Equivalently, $H = -\frac{1}{2}\Delta - \frac 1r$, where $\Delta = \sum_{i=1}^3 \partial_{x_i}^2$ differentiates weakly twice.
\end{example}

In applications, the operator $\hat{H}$ is the  \emph{Hamiltonian} of the physical system. Often, $\hat{H}$ is given in partitioned form $\hat{H} = \hat{T} + \hat{V}$, where $\hat{T} : D(\hat{T}) \to \cX$ is semibounded and self-adjoint, but where $\hat{V}$ may have properties that make the self-adjointness of the operator sum less clear. For example, the Coulomb potential $-1/r$ from the example above is singular.  A  very useful theorem in this context is the KLMN theorem~\cite{Schmuedgen2012}*{Theorem 10.21} (Kato--Lions--Lax--Milgram--Nelson \cite{SimonQuantum1971}), here formulated for elliptic forms. In the case of the Coulomb potential, this theorem can be used to show that $Q(-\Delta/2 - 1/r) = H^1(\R^3)$, as was already claimed in Example~\ref{example: standard Hamiltonian}.

\begin{theorem}[KLMN]
Let $\cY \subset \cX \subset \cY^\times$ be a Gelfand triple with constant $M$ as in \eqref{eq:continuous-embedding-norm}, and suppose that
$t : \cY\times \cY \to \bC$ is a Hermitian elliptic form. Let $v : \cY \times \cY \to \bC$ be a Hermitian sesquilinear form (not necessarily closed or bounded). Assume $v$ to be \emph{relatively bounded} with respect to $t$, in the sense that there are  constants $0< b < 1$ and  $B \geq 0$ such that for all $\varphi\in \cY$,
\[ |v(\varphi,\varphi)| \leq b t(\varphi,\varphi) + B\|\varphi\|_\cX^2. \]
Then the form sum  $t + v : \cY\times \cY \to \bC$,  defined pointwise, is Hermitian and $(\cX,\cY)$-elliptic. \label{theorem: KLMN}
\end{theorem}

\begin{proof}
    Let $h = t + v$, and let $\lambda_0\in\R$, $c >0$ be the Gårding estimate constants for $t$, see~\eqref{eq:garding}. Let $C\geq 0$ be the boundedness constant of $t$, see~\eqref{eq:garding0.5}. Let $\lambda_0' = B + (1-b)\lambda_0$, and $c' = (1-b) c > 0$. For every $\varphi \in \cY$,
    \begin{equation*}
        \begin{split}
            h(\varphi,\varphi) + \lambda_0'\|\varphi\|^2_\cX &\geq t(\varphi,\varphi) - |v(\varphi,\varphi)| + \lambda_0'\|\varphi\|^2_\cX \geq (1-b)t(\varphi,\varphi) + (\lambda_0' - B)\|\varphi\|^2_\cX \\
            & = (1-b)t(\varphi,\varphi) + (1-b)\lambda_0\|\varphi\|^2_\cX \geq (1-b) c \|\varphi\|_\cY^2 = c' \|\varphi\|_\cY^2,
        \end{split}
    \end{equation*}
    and hence $h$ satisfies a Gårding estimate. Furthermore, we obtain
    \begin{equation*}
        h(\psi,\psi) + \lambda_0'\|\psi\|^2_\cX \leq (1 + b)t(\psi,\psi) + (\lambda_0'+B)\|\psi\|^2_\cX \leq C' \|\psi\|_\cY^2,
    \end{equation*}
    with $C'=( (1 + b) C  + |\lambda_0'+B|M^{-2} )$,
    where we used $\|\psi\|_\cX \leq M^{-1} \|\psi\|_\cY$. Since $h + \lambda_0'\braket{\cdot,\cdot}$ is positive,  by the  Cauchy--Schwarz inequality we get that
    \begin{equation*}
        |h(\varphi,\psi) + \lambda_0'\braket{\varphi,\psi}| \leq [h(\varphi,\varphi) + \lambda_0'\|\varphi\|^2_\cX]^{1/2} [h(\psi,\psi) + \lambda_0'\|\psi\|^2_\cX]^{1/2} \leq C'\|\varphi\|_\cY \|\psi\|_\cY.
    \end{equation*}
    Hence $h + \lambda_0'\braket{\cdot,\cdot}$ is bounded, thus so is $h$.
\end{proof}

\begin{remark}
The form $t$ is associated with a unique self-adjoint operator $\hat{T} : D(\hat{T})\to \cX$, see Theorem~\ref{theorem: representation theorem semibouned sesq forms revised}, while $v$ may or may not be associated with a Hermitian (not necessarily self-adjoint) operator $V$. When $v$ is relatively bounded with respect to $t$, Theorems~\ref{theorem: KLMN} and \ref{theorem: representation theorem semibouned sesq forms revised} give that the form $h = t + v$ will be associated with a unique self-adjoint operator $\hat{H} : D(\hat{H}) \to \cX$. This is  called the \emph{form sum} $\hat{H} = \hat{T} \dot{+} v$, see \cite{Schmuedgen2012}*{Theorem 10.21}, and if $v$ is defined in terms of an operator $V$, we may write $\hat{H} = \hat{T} \dot{+} V$. The latter is in general \emph{not} the operator sum, and in particular the domains of the self-adjoint operators $\hat{H}$ and $\hat{T}$ might be different, even if their form domains are the same by the KLMN theorem. Typically, this happens with $V$ coming from singular potentials.
\end{remark}

\subsection{Weak formulation of the Schrödinger equation}

In this section, we outline the variational and bivariational principles and their basic error estimates upon Galerkin approximation. We remind the reader of the connection between self-adjoint operators and their associated elliptic forms, as elaborated in Theorem \ref{theorem: representation theorem semibouned sesq forms revised}.

\begin{lemma}\label{Lemma: Weak is strong} Assume we are given a lower semibounded self-adjoint operator $\hat{H} : D(\hat{H})\to\cX$, and let $h$ be its associated elliptic form with domain $\cY$. Then the following assertions hold:

 (1) (From strong to weak solution.) Suppose that there exist $ \lambda\in\C$ and $\psi\in D(\hat H)\setminus \{0\}$ such that
    \begin{equation}\label{eq strong sol}
    \hat H\psi = \lambda \psi.
    \end{equation}
    Then $\psi$ solves the weak eigenvalue problem, that is,
    \begin{equation}\label{eq weak sol}
    \forall \varphi \in \mathcal Y : \quad h(\varphi,\psi) = \lambda \langle \varphi,\psi\rangle_\cX.
    \end{equation}

(2) (From weak to strong solution.)    Conversely, suppose that there exist $ \lambda\in\C$ and $\psi\in\mathcal{Y}$ such that equation \eqref{eq weak sol} holds. 
    Then, we have that $\psi\in D(\hat H),$ and equation \eqref{eq strong sol} holds.
\end{lemma}

\begin{proof}
This result is well known, see, e.g., \cite{ZeidlerApplied1995}*{page 283}. The implication $(1)\Rightarrow (2)$ is immediate. We show the implication $(2)\Rightarrow (1)$. Let $\psi \in \cY$ be a solution of the weak eigenvalue problem, i.e. equation \eqref{eq weak sol}. It follows by Riesz representation theorem and the density of $\cY$ in $\cX$ that $H\psi\in \cX$. Thus, by the definition of $D(\hat H)$ in Theorem ~\ref{theorem: representation theorem semibouned sesq forms revised}, we have $\psi\in D(\hat H)$ such that \eqref{eq strong sol} holds.
\end{proof}

In the remainder of this article, we will primarily work with the weak eigenvalue problem. We will alternate between using  the self-adjoint unbounded Hamiltonian,  its elliptic form $h$ and the bounded operator $H \in B(\cY, \cY^\times)$, as specified in our Convention~\ref{convention-A}.

\subsection{The bivariational principle}

The bivariational principle is a variational formulation of the Schrödinger equation that treats the wavefunction and its complex conjugate as formally independent variables~\cite{ARPONEN1983311}. In this section, we place the principle on a rigorous mathematical footing.

\begin{definition}[Bivariate Rayleigh quotient] \label{Definition: Bivariate Rayleigh quotient} Suppose that
 $h  : \cY\times\cY\to\C$ is  a $(\cX,\cY)$-elliptic Hermitian form with $h = \braket{\cdot, H\cdot}$ as in Convention~\ref{convention-A}. The  \emph{bivariate Rayleigh quotient induced by~$h$} is the map
\begin{equation*}
    \mathcal{E}_h:D(\mathcal E_h)\rightarrow\C,\,\,\,\mathcal{E}_h(\omega,\psi):=\frac{h(\omega,\psi)}{\braket{\omega,\psi}_\cX}
    =\frac{\braket{\omega,H\psi}_{\cY\times\cY^\times}}{\braket{\omega,\psi}_\cX}
\end{equation*} defined on the domain
\[
D(\mathcal E_h):= \left\{({\omega},\psi)\in\cY\times\cY :  \langle\omega,\psi\rangle_\cX\neq 0 \right\}.\]
\end{definition}

The reason why we define $\mathcal{E}_h$ is that its stationary points solve the (time-independent) Schrödinger equation and its dual in weak form. This procedure is often termed ``the bivariational principle''. To describe it, we need to discuss differentiation on Banach spaces.

\subsection{Differentiation on normed  spaces}
We introduce the notion of differentiation on normed spaces, which we refer to as Fréchet differentiation. We follow the presentation in \cite{marsden_manifolds_2001}, see also \cite{lang_real_1993}.

\begin{definition}[See Definition 2.3.1 in \cite{marsden_manifolds_2001}.]
Let $E$ and $F$ be real Banach spaces.
Given a map  $f:U\rightarrow F$, where  $U\subset E $ is an open subset, we say that $f$ is \emph{Fréchet differentiable} if for every point $x\in U$ there exists a bounded real linear map $df_x \in\mathcal B(E,F)$, called the \emph{Fréchet derivative of} $f$ at~$x$, such that
\begin{equation*}
    \lim_{\varepsilon\rightarrow 0^+} \frac{1}{\varepsilon} \sup_{\|y\|_{E}=1} \|f(x+\varepsilon y)-f(x)-\varepsilon df_x (y)\|_{F} = 0.
\end{equation*}
If $df_x$ exists, it is unique, so we get a well-defined map $df: U\rightarrow \mathcal{B}(E,F)$. If $df$ is continuous, we say that $f$ is \emph{continuously Fréchet differentiable} and we write $f\in C^1(U,F)$.

Since $\mathcal B(E,F)$ is also a normed space when equipped with the operator norm, we can define higher order derivatives and define $C^k(U,F)$  as the space of continuously $k$-times differentiable maps. We say that $f$ is \emph{smooth} and write $f\in C^\infty(U,F)$ if $f\in C^k(U,F)$ for all $k\in \N$.
\end{definition}

We are, in fact, mostly interested in complex Banach spaces. Given such a space $E$, we denote by $E_\R$ the same space viewed as a real Banach space. Given two complex Banach spaces~$E$ and~$F$, we will also write $\mathcal{B}_\R(E, F)$ for $\mathcal{B}(E_\R, F_\R)$.

\begin{definition}
Let $E$ and $F$ be complex Banach spaces. Given a map  $f:U\rightarrow F$, where  $U\subset E $ is an open subset, we say that $f$ is \emph{holomorphic} if it is Fr\'echet differentiable as a map $E_\R\supset U\to F_\R$ and $df_x\colon E\to F$ is complex-linear for all $x\in U$. We denote by $\operatorname{Hol}(U,F)$ the space of holomorphic maps $U\to F$. When $F=\C$, we write $\mathcal O(U)$ for $\operatorname{Hol}(U,\C)$.
\end{definition}

It is a fundamental fact that every holomorphic map $f: U\to F$ is smooth and $df: U\to\mathcal B(E,F)$ is holomorphic, see \cite{MR0842435}*{Theorem 13.16 and Example 13.5}.

\smallskip

For our purposes in Section~\ref{sec:error-analysis-bivp}, the most relevant higher order derivative of a smooth map~$f$  is~$d^2f$ in the case when $E$ is complex and $F=\mathbb{C}$.
Note that then the derivative $df$ maps $U\subset E$ to $\mathcal B_\R(E,\C)$. By definition, we can find~$df$~by
    \begin{equation}\label{Equation: It is fun to calculate the derivative}
        \langle df_x|y\rangle  = \lim_{\epsilon \to 0^+}\frac{f(x+\epsilon y)-f(x)}{\epsilon},\quad \text{for }y\in E.
    \end{equation}
From this, the second derivative $d^2f: U\to \mathcal{B}_\R(E, \mathcal B_\R(E,\C))$ can also be calculated: for $y,y'\in E$,
\begin{equation}\label{Equation: It is fun to calculate the second derivative}
\langle d^2 f_x y|y'\rangle = \lim_{\epsilon\to 0^+ } \frac{1}{\epsilon}\langle df_{x+\epsilon y} -df_x |y' \rangle.
\end{equation}
We write $d^2f_x(v,w)$ for the map $d^2 f_x(v): E \to \C$ evaluated at $w \in E$, for all $v \in E$. In other words, we view $d^2f_x$ as a bilinear (over $\R$) map $E\times E\to\C$. More generally, $d^nf_x$ is an $n$-linear (over $\R$) map $E^n\to\C$.

When $d^2f$ is continuous, then it is symmetric, in the sense that for each $x\in U$, we have $d^2f_x(v,w)=d^2f_x(w,v)$ for all $v,w\in E$, see, e.g., \cite{lang_real_1993}*{Chp. XIII, Theorem 5.3}.

If $f\in\mathcal O(U)$, then we can, and will, consider $df$ as a map $U\to E^*\subset \mathcal B_\R(E,\C)$. The higher order derivatives $d^nf_x$ do not change, but now they are $n$-linear (over $\C$) maps $E^n\to\C$. In particular, $d^2f_x$ is a bilinear map $E\times E\to\C$.

\smallskip

It will also be convenient to consider infinite-dimensional real and complex manifolds, which are locally modelled by open subsets of Banach spaces. We refer to \cite{marsden_manifolds_2001} for the relevant definitions.

\begin{proposition}[Bivariational principle] \label{prop:bivp} Let $h$ be a Hermitian elliptic form, let $(\omega_*,\psi_*)\in D(\cE_h)$, and denote $\lambda_* := \mathcal{E}_h(\omega_*,\psi_*)$. Then $\mathcal{E}_h$ is a smooth function on its domain of definition and the following are equivalent:
\begin{enumerate}
\item $d(\mathcal{E}_h)_{(\omega_*,\psi_*)}=0$.
    \item $h(\omega, \psi_*) = \lambda_* \braket{\omega,\psi_*}$ for all $\omega \in \cY$ and $h(\omega_*, \psi) = \lambda_* \braket{\omega_*,\psi}$ for all $\psi \in \cY$.
\item $H\psi_* = \lambda_* \psi_*$ and $H\omega_*= \lambda_* \omega_*.$
\end{enumerate}
\end{proposition}
We call such a pair $(\omega_*,\psi_*)$
an \emph{eigenvector pair} for $h$.
\begin{proof}
The smoothness is clear by definition. Next, we show the equivalence of $(1)$ and $(2)$. Let $(\omega,\psi)\in\cY\times\cY$ and $\varepsilon>0$. It is straightforward to obtain the following by Taylor expansion of the numerator and denominator of $\cE_h$:
\begin{align*}
        & \mathcal E_h(\omega_*+\varepsilon \omega,\psi_*+\varepsilon \psi) - \mathcal E_h(\omega_*,\psi_*) \\
        &= \frac{\varepsilon}{\langle \omega_*,\psi_*\rangle} \left( h(\omega_* , \psi) -\lambda_* \langle \omega_*,\psi\rangle + h( \omega , \psi_*)-\lambda_* \langle \omega,\psi_*\rangle\right) + O(\varepsilon^2).
\end{align*}
We thus identify
\[d(\mathcal E_h)_{(\omega_*,\psi_*)}(\omega,\psi)=\frac{1}{\langle \omega_*,\psi_*\rangle} \left( h(\omega_* , \psi) -\lambda_* \langle \omega_*,\psi\rangle + h( \omega , \psi_*)-\lambda_* \langle \omega,\psi_*\rangle\right).\]
Therefore, $d(\mathcal E_h)_{(\omega_*,\psi_*)}=0$
is equivalent to
\[\forall (\omega,\psi)\in\cY\times\cY :\quad h(\omega_* , \psi) -\lambda_* \langle \omega_*,\psi\rangle + h( \omega , \psi_*)-\lambda_* \langle \omega,\psi_*\rangle = 0 .\]
This is again equivalent to the left and right eigenvalue equations
\[\forall \psi\in\mathcal Y :\quad h(\omega_*,\psi) -\lambda_* \langle \omega_*,\psi\rangle =0 \quad \text{and} \quad\forall \omega\in\cY:\quad  h(\omega , \psi_*) -\lambda_* \langle \omega,\psi_*\rangle=0,\]
i.e., assertion (2). Assertion (3) is equivalent to (2) by Lemma \ref{Lemma: Weak is strong}.
\end{proof}

For our purposes, it will be important to have a variational formulation with locally unique critical points. Clearly, it is no loss to assume that $(\omega,\psi)\in\cY\times\cY$ satisfies $\braket{\omega,\psi} = 1$ in the bivariational principle, fixing one of the two arbitrary degrees of freedom. To fix the second degree of freedom, and anticipating the introduction of the coupled-cluster methods, we introduce \emph{intermediate normalization} on $\psi$, i.e., we choose a fixed $\varphi \in {\cY}$, called a \emph{reference state} such that $\braket{\varphi,\psi}=1$. We note that intermediate normalization implies that we cannot describe (right) eigenvectors $\psi_*$ satisfying $\braket{\varphi, \psi_*}=0$. Thus, $\varphi$ must be somehow tailored to $h$. For example, in the coupled-cluster method, $\varphi$ is assumed to be a good approximation to a fixed eigenvector. We shall henceforth choose our reference state $\varphi$ to be normalized in the $\cX$-norm, i.e., $\|\varphi\|=1$. It is straightforward to change the expressions derived here to account for non-normalized reference states.

\begin{definition}\label{def: S varphi} Given a Gelfand triple $\cY\subset \cX\subset \cY^\times$, where $\cX$ has  inner product $\langle\cdot, \cdot \rangle$ and norm $\Vert\cdot \Vert$, and given $\varphi\in \cY$ with $\Vert \varphi\Vert=1$, the \emph{state space with intermediate normalization at  $\varphi$} is given by
\begin{equation}\label{eq: space of intermediate normalization}
\mathcal{S}_\varphi := \left\{ (\omega,\psi) \in \mathcal Y\times \mathcal Y : \braket{\omega,\psi} = \braket{\varphi,\psi} = 1 \right\}.
\end{equation}
\end{definition}

If $h$ is an elliptic form and $\cE_h$ is its bivariate Rayleigh quotient, then
since $\mathcal E_h(\omega,\psi)= \mathcal E_h(\alpha\omega,\beta\psi)$ for all $\alpha,\beta\in\C^*$, any critical point $(\omega,\psi)$ of $\mathcal E_h$ such that $\langle\varphi,\psi\rangle\neq 0$ can be rescaled to lie in $\mathcal S_\varphi$. We shall refer to the critical points of $\cE_h\restriction\mathcal{S}_\varphi$  as the \emph{intermediately normalizable} points. The next result provides useful properties of $\mathcal{S}_\varphi$.

\begin{lemma}\label{Lemma: State space with intermediate normalization}
Let $\cY,\cX,\varphi$ be as in Definition~\ref{def: S varphi} and let $\cS_\varphi$ be the associated state space with intermediate normalization.
\begin{enumerate}
\item The space $\mathcal{S}_\varphi$
     is a smooth real submanifold of $\mathcal{Y}\times\mathcal{Y}$ of real codimension 4.
\item The tangent space of $\mathcal S_\varphi$ at $(\omega,\psi) \in \mathcal{S}_\varphi$ is given by
    \begin{equation}
        T_{(\omega,\psi)}\mathcal S_\varphi = \left\{(\omega',\psi')\in\mathcal{Y}\times\mathcal{Y} : \langle\omega',\psi\rangle + \langle\omega,\psi'\rangle = \langle\varphi,\psi'\rangle=0\right\}.
        \label{eq:tangent space of S varphi}
        \end{equation}
\item  If, in addition, we have $h, \hat H$ as   in Convention~\ref{convention-A}, then an element $(\omega_*,\psi_*)\in\mathcal S_\varphi$ is a critical point of the bivariate Rayleigh quotient
$\mathcal E_h$ if and only if it is a critical point of the restriction $\mathcal E_h\restriction\mathcal S_\varphi$.
\end{enumerate}
\end{lemma}

\begin{proof} For item (1),
define $f:\mathcal Y\times\mathcal Y \rightarrow \R^4, (\omega,\psi)\mapsto (\Re\langle\omega,\psi\rangle ,\Re\langle\varphi,\psi\rangle,\Im\langle\omega,\psi\rangle ,\Im\langle\varphi,\psi\rangle).$ Then, $\mathcal S_\varphi = f^{-1}(\{(1,1,0,0)\})$. The Submersion Theorem \cite{marsden_manifolds_2001}*{Theorem 3.5.4} then says that $\mathcal S_\varphi$ is a smooth manifold if $f$ is smooth and $(1,1,0,0)\in\R^4$ is a regular value of $f$. The four components of $f$ are clearly smooth (in the sense of real differentiation), hence $f$ is smooth. By definition, $(1,1,0,0)\in \R^4$ is a regular value of $f$ if for all $(\omega,\psi)\in \mathcal S_\varphi$, we have that
\begin{align*}
    d f_{(\omega,\psi)} : \cY\times\cY &\rightarrow \R^4 \\
     (\omega',\psi')&\mapsto (\Re(\langle\omega,\psi'\rangle + \langle\omega',\psi\rangle ),\Re \langle \varphi,\psi'\rangle , \Im(\langle\omega,\psi'\rangle + \langle\omega',\psi\rangle ),\Im \langle \varphi,\psi'\rangle)
\end{align*} is surjective. This is clearly the case, since given any $(\alpha,\beta,\gamma,\delta)\in\R^4$, we can always find $(\omega',\psi')\in \cY\times\cY$ such that $df_{(\omega,\psi)}(\omega',\psi')=(\alpha,\beta,\gamma,\delta)$. For instance, pick $\psi'=(\beta + i\delta) \varphi/\|\varphi\|^2$ and $\omega' = (\alpha - i\gamma -(\beta-i\delta)\braket{\varphi,\omega}/\|\varphi\|^2)\varphi$. We have thus shown that $\mathcal S_\varphi$ is a real-smooth submanifold of real codimension 4.

Proof of (2): Since $\mathcal{S}_\varphi$ is a submanifold defined by smooth constraints, here $f(\omega,\psi)=(1,1,0,0)$, it holds that $T_{(\omega,\psi)}\mathcal S_\varphi = \ker df_{(\omega,\psi)}$ again by the Submersion Theorem~\cite{marsden_manifolds_2001}*{Theorem 3.5.4}. The kernel of $df_{(\omega,\psi)}$ is given precisely by the condition in~\eqref{eq:tangent space of S varphi}.

Proof of (3):  Let $(\omega ,\psi)\in \cY\times\cY$. We claim that there is a decomposition \[(\omega,\psi) = (\omega_1,\psi_1)+(\omega_2,\psi_2),\] with $(\omega_1,\psi_1)\in T_{(\omega_*,\psi_*)}\mathcal{S}_\varphi$, and $(\omega_2,\psi_2)\in\mathbb C\omega_*\times\mathbb C\psi_*$. As a consequence, the mapping $(\omega,\psi) \mapsto (\omega_1,\psi_1)$ defines an (oblique) projection $P_{(\omega_*,\psi_*)} : \cY\times\cY \to T_{(\omega_*,\psi_*)}\mathcal{S}_\varphi$.

Indeed, let
\begin{equation}
\omega_2 := \overline{\langle \omega_*-\varphi,\psi\rangle + \langle \omega,\psi_*\rangle}\,\omega_*,\quad
\text{and} \quad
\psi_2 := \langle\varphi,\psi\rangle \psi_*,
\end{equation}
and define also $\omega_1 := \omega - \omega_2$ and $\psi_1 := \psi - \psi_2$. Then, using $\langle \varphi,\psi_*\rangle = \langle \omega_* , \psi_*\rangle = 1$, one has
\begin{equation*}
\langle \varphi , \psi_1 \rangle = 0
\end{equation*}
and $\langle \omega_*,\psi_1 \rangle  = \langle \omega_*-\varphi,\psi\rangle$.
We also get $\langle \omega_1 , \psi_*\rangle = \langle \omega-\omega_2,\psi_*\rangle =  - \langle \omega_*-\varphi,\psi\rangle$,
hence
\[\langle \omega_*,\psi_1\rangle + \langle \omega_1,\psi_*\rangle = \langle \omega_*-\varphi,\psi\rangle-\langle \omega_*-\varphi,\psi\rangle=0.\]
By part (2), this means that $(\omega_1,\psi_1)\in T_{(\omega_*,\psi_*)}\mathcal{S}_\varphi$. This proves our claim.

Suppose that $(\omega_*,\psi_*)\in \mathcal S_\varphi$ is a critical point of $\mathcal E_h\restriction\mathcal S_\varphi$, i.e. $d(\mathcal E_h\restriction \mathcal S_\varphi)_{(\omega_*,\psi_*)} = 0$. Then, by the chain rule,

\[d(\mathcal E_h\restriction \mathcal S_\varphi)_{(\omega_*,\psi_*)} = d(\mathcal E_h)_{(\omega_*,\psi_*)} \restriction T_{(\omega_*,\psi_*)}\mathcal S_\varphi.\]
Therefore,
\begin{equation}
     \forall (\omega,\psi)\in T_{(\omega_*,\psi_*)}\mathcal S_\varphi:\quad d(\mathcal E_h)_{(\omega_*,\psi_*)}(\omega,\psi)=0.
    \label{Equation: Critical point equivalence}
\end{equation}
Then, by Proposition \ref{prop:bivp},
\begin{equation}
    \forall (\omega,\psi) \in T_{(\omega_*,\psi_*)}\mathcal S_\varphi: \quad   h(\omega_*,\psi)+  h( \omega , \psi_*) -\lambda_* (\langle \omega_*,\psi\rangle + \langle \omega,\psi_*\rangle)=0,
    \label{Equation: Big tangent business}
\end{equation}
where $\lambda_* = h(\omega_*,\psi_*)$. We wish to show that this implies
$ d(\mathcal E_h)_{(\omega_*,\psi_*)}=0$. Let $(\omega,\psi)\in \cY\times\cY$, and let $\omega_1,\omega_2,\psi_1,\psi_2$ be as in the decomposition above. Then,
\[d(\mathcal E_h)_{(\omega_*,\psi_*)}(\omega,\psi) = d(\mathcal E_h)_{(\omega_*,\psi_*)}(\omega_1,\psi_1) + d(\mathcal E_h)_{(\omega_*,\psi_*)}(\omega_2,\psi_2) = d(\mathcal E_h)_{(\omega_*,\psi_*)}(\omega_2,\psi_2). \]
We have, by using the expressions for $\omega_2$ and $\psi_2$,
\begin{equation*}
\begin{split}
d(\mathcal E_h)_{(\omega_*,\psi_*)}(\omega_2,\psi_2) &= h(\omega_*,\psi_2)+  h( \omega_2 , \psi_*) -\lambda_* \left(\langle \omega_*,\psi_2\rangle + \langle \omega_2,\psi_*\rangle\right) \\
&=\langle\varphi,\psi\rangle h(\omega_*,\psi_*)+ \left(\langle \omega_*-\varphi,\psi\rangle + \langle \omega,\psi_*\rangle\right) h(\omega_*, \psi_*) \\
& \quad -\lambda_* \left( \langle\varphi,\psi\rangle +\langle \omega_*-\varphi,\psi\rangle + \langle \omega,\psi_*\rangle\right) \\
&=\left(\langle \omega_*,\psi\rangle + \langle \omega,\psi_*\rangle \right)(h(\omega_*,\psi_*)-\lambda_*) \\ &=\left(\langle \omega_*,\psi\rangle + \langle \omega,\psi_*\rangle \right)(\lambda_*-\lambda_*) =0,
\end{split}
\end{equation*}
which shows that $ d(\mathcal E_h)_{(\omega_*,\psi_*)}(\omega,\psi) =0$,
i.e., that $(\omega_*,\psi_*)$ is a critical point for $\mathcal E_h.$ The reverse implication is immediate, which proves assertion (3).
\end{proof}

It is useful to have a global chart of a manifold, assuming it exists. Moreover, we will use global charts to define bivariational methods for eigenvalue estimation in the next section. The following lemma exhibits one particular global chart on the state space with intermediate normalization, useful in its own right, as it corresponds to the usual Ritz method for eigenvalue estimation of self-adjoint operators.
\begin{lemma}\label{lemma:global-chart} Let $\cY\subset \cX\subset\cY^\times$ be a Gelfand triple and $\mathcal{S}_\varphi$ be the state space with intermediate normalization associated to a fixed element $\varphi\in \cY$.
    Set $\mathcal{T} := \{\varphi\}^\bot \cap \cY$, where $\{\varphi\}^\bot = \{\psi\in\cX\mid \braket{\varphi,\psi}_\cX=0 \}$. Then the map  $\Psi : \cT\times\cT\to \mathcal{S}_\varphi$  defined by
    \begin{equation}\label{eq:def-map-global chart}
        \Psi(\omega,\psi) := \big((1 - \braket{\psi,\omega})\varphi + \omega, \varphi + \psi \big)
    \end{equation}
 for all $\omega,\psi\in \cT$   is a global chart on $\mathcal{S}_\varphi$.
\end{lemma}

\begin{proof}
    A routine verification shows that the map defined by \eqref{eq:def-map-global chart}
   has range inside  $\mathcal{S}_\varphi$ and is smooth. We must check that $\Psi$ has a smooth inverse. The map $\hat \Psi : \mathcal{S}_\varphi \to \cT\times\cT$ given by
    \[\hat \Psi(\omega',\psi')=(\omega' -\langle \varphi,\omega'\rangle\varphi,\psi'-\varphi)\text{ for all }(\omega',\psi')\in \cS_\varphi
    \]
    is smooth. Since $\langle \omega , \varphi\rangle = \langle\varphi,\psi\rangle=0$, $\langle \omega',\psi'\rangle= \langle \varphi,\psi'\rangle=1$, one verifies readily that $\hat \Psi \circ \Psi(\omega,\psi)=(\omega,\psi)$, and $\Psi\circ\hat\Psi(\omega',\psi') = (\omega',\psi')$. Thus $\hat \Psi$ is a smooth inverse of $\Psi$, implying that $\Psi$ is a global chart on $\mathcal S_\varphi.$
\end{proof}

\begin{remark}\label{rem:holomorphic}
It will often be convenient to view $\Psi$ as a map $\Phi\colon\bar\cT\times\cT\to \mathcal{S}_\varphi$, that is, we~let
\begin{equation}\label{eq:def-map-global-hol-chart}
\Phi(\bar\omega,\psi):=\Psi(\omega,\psi)=\big((1 - \braket{\psi,\omega})\varphi + \omega, \varphi + \psi \big).
\end{equation}
Here $\bar\cT$ denotes the complex-conjugate Hilbert space to $\cT$, which is canonically isomorphic to the dual Hilbert space $\cT^*$. Then, given an elliptic form $h$, for  its bivariate Rayleigh quotient $\cE_h$ we have that the composition $\cE_h\circ\Phi$ is holomorphic, since
$$
(\cE_h\circ\Phi)(\bar\omega,\psi)=(1 - \braket{\omega,\psi})h(\varphi, \varphi + \psi)+h(\omega,\varphi + \psi).
$$
One can also say that the global chart $\Phi$ defines the structure of a complex manifold on $\mathcal{S}_\varphi$ and then the function $\cE_h\restriction\mathcal{S}_\varphi$ is holomorphic. Note that the same complex structure is obtained by viewing $\mathcal{S}_\varphi$ as a submanifold of $\bar\cY\times\cY$ via the map $(\omega,\psi)\mapsto(\bar\omega,\psi)$.
\end{remark}

\subsection{General error estimates}

In this section we derive some general error estimates for $\cE_h$ in terms of the distance to an eigenvector pair of $h$. The inequality \eqref{Equaiton: a priori error estimate for observable} may be viewed as an \emph{a priori} estimate, and \eqref{Equtiton: a posteriori error estimate for observable} an \emph{a posteriori} bound.

\begin{lemma}[Error estimates]\label{Lemma: Error estimates for observables}  Let $\cY\subset \cX\subset\cY^\times$ be a Gelfand triple with constant $M$ as in equation~\eqref{eq:continuous-embedding-norm} and $h$ be an $(\cX,\cY)$-elliptic Hermitian form with norm $C_h$, as defined in equation~\eqref{Eq: constant for bounded form}. Let $u_* = (\omega_*,\psi_*)\in \cS_\varphi$ be an eigenvector pair of $h$. Then, for all $u\in \cS_\varphi$, we have
    \begin{equation}
        |\cE_h(u)-\cE_h(u_*)|\leq \frac{1}{2}\left(C_h + \frac{|\cE_h(u_*)|}{M^2}\right)\|u-u_*\|^2, \label{Equaiton: a priori error estimate for observable}
    \end{equation}
    and
    \begin{equation}
        |\cE_h(u)-\cE_h(u_*)|\leq \frac{1}{2}\left(C_h + \frac{|\cE_h(u)|}{M^2}+\frac{C_h}{M^2}\Big(\|u\|\,\|u-u_*\| + \frac{1}{2}\|u-u_*\|^2\Big)\right)\|u-u_*\|^2.\label{Equtiton: a posteriori error estimate for observable}
    \end{equation}
\end{lemma}

Here we use the standard norm on $\cY\times\cY$, so for $u=(\omega,\psi)$ we have $\|u\|^2=\|\omega\|^2_\cY+\|\psi\|^2_\cY$.

\begin{proof}
We start by demonstrating~\eqref{Equaiton: a priori error estimate for observable}. The restriction of $\cE_h$ to $\cS_\varphi$ coincides with the restriction of $h$. Using the characterization of the critical point $u_*$ given in Proposition~\ref{prop:bivp}(2), with $\lambda_*=\cE_h(u_*)$, we get
\begin{align*}
  \cE_h(u)-\cE_h(u_*) & =h(\omega,\psi)-h(\omega_*,\psi_*) \\
  & =h(\omega-\omega_*,\psi-\psi_*)+h(\omega_*,\psi-\psi_*)+h(\omega-\omega_*,\psi_*)\\
  & =h(\omega-\omega_*,\psi-\psi_*)+\cE_h(u_*)\langle\omega_*,\psi-\psi_*\rangle+\cE_h(u_*)\langle\omega-\omega_*,\psi_*\rangle.
\end{align*}
We also have
$$
\langle\omega,\psi\rangle-\langle\omega_*,\psi_*\rangle=\langle\omega-\omega_*,\psi-\psi_*\rangle+\langle\omega_*,\psi-\psi_*\rangle+\langle\omega-\omega_*,\psi_*\rangle.
$$
Since $\langle\omega,\psi\rangle=\langle\omega_*,\psi_*\rangle=1$, it follows that
\begin{equation}\label{eq:observable-difference}
\cE_h(u)-\cE_h(u_*)=h(\omega-\omega_*,\psi-\psi_*)-\cE_h(u_*)\langle\omega-\omega_*,\psi-\psi_*\rangle.
\end{equation}
This implies~\eqref{Equaiton: a priori error estimate for observable}, since
$$
|h(\omega-\omega_*,\psi-\psi_*)|\le C_h\|\omega-\omega_*\|_\cY\|\psi-\psi_*\|_\cY\le\frac{C_h}{2}\left(\|\omega-\omega_*\|_\cY^2+\|\psi-\psi_*\|_\cY^2\right)
$$
and similarly
$$
|\langle\omega-\omega_*,\psi-\psi_*\rangle|\le\frac{1}{2}\left(\|\omega-\omega_*\|_\cX^2+\|\psi-\psi_*\|_\cX^2\right)
\le \frac{1}{2M^2} \left(\|\omega-\omega_*\|_\cY^2+\|\psi-\psi_*\|_\cY^2\right).
$$

In order to prove~\eqref{Equtiton: a posteriori error estimate for observable}, note that for any $u,u'\in S_\varphi$ we have
$$
\cE_h(u)-\cE_h(u')=-h(\omega-\omega',\psi-\psi')+h(\omega,\psi-\psi')+h(\omega-\omega',\psi),
$$
and therefore
\begin{align}
|\cE_h(u)-\cE_h(u')| &\le C_h\left(\|\omega-\omega'\|_\cY\|\psi-\psi'\|_\cY+\|\omega\|_\cY\|\psi-\psi'\|_\cY+\|\omega-\omega'\|_\cY\|\psi\|_\cY\right)\notag\\
&\le C_h\left(\frac{1}{2}\|u-u'\|^2+\|u\|\,\|u-u'\|\right).
\end{align}
In particular, for $u'=u_*$ we get that
$$
|\cE_h(u_*)|\le |\cE_h(u)|+C_h\left(\frac{1}{2}\|u-u_*\|^2+\|u\|\,\|u-u_*\|\right).
$$
Plugging this into~\eqref{Equaiton: a priori error estimate for observable} we obtain~\eqref{Equtiton: a posteriori error estimate for observable}.
\end{proof}

\section{Bivariational methods for eigenvalue estimation}
\label{sec:bivp}
\subsection{The exact and approximate bivariational root equations}
The question arises of how to construct meaningful approximations in the bivariational principle (Prop.~\ref{prop:bivp}), and also obtain \emph{a priori} and \emph{a posteriori} error estimates for these approximations. The goal of this section is to formulate the concept of a \emph{bivariational method for eigenvalue estimation} and its Galerkin discretization. The basic idea is to introduce a global chart of $\cS_\varphi$ (which exists by Lemma~\ref{lemma:global-chart}), and to introduce a Galerkin discretization of the local coordinates. This gives an increasing family of smooth submanifolds of $\cS_\varphi$. By restricting the bivariational critical point equation to the submanifold, we obtain the corresponding Galerkin projected bivariational root equation. We note that bivariational methods for eigenvalue estimation have  a characterizing feature that the left and right eigenvectors $\omega_*$ and $\psi_*$ of an eigenvalue $\lambda$ have \emph{potentially different} approximations, even if $h$ is Hermitian.

Let $\cY\subset\cX\subset \cY^\times $ be a Gelfand triple and let $h : \cY\times\cY\to\C$ be a Hermitian $(\cX,\cY)$-elliptic form. Let $\varphi \in {\cY}$ and consider the associated state space with intermediate normalization $\mathcal{S}_\varphi$ from Lemma~\ref{Lemma: State space with intermediate normalization}. To simplify the notation, let us put
\begin{equation*}\label{Equation: Definition of calE}
    \cE := \cE_h \restriction \mathcal{S}_\varphi.
\end{equation*}
The bivariational method for intermediately normalizable states can be phrased as follows:
\begin{equation}
\text{Find $u_* = (\omega_*,\psi_*) \in \mathcal{S}_\varphi$ such that $d\cE_{u_*} = 0$. } \label{eq:bivariational critical point condition}
\end{equation}
If we are given a submanifold $\cS_\delta \subset \cS_\varphi$, regarded as consisting of  approximations to eigenvector pairs, we may apply the bivariational method to $\cS_\delta$. The $\cS_\delta$-restricted bivariational approximation is now defined as a solution to the following problem:
\begin{equation}
\text{Find $u_\delta = (\omega_\delta,\psi_\delta) \in \mathcal{S}_\delta$ such that $d(\cE\restriction\cS_\delta)_{u_\delta} = 0$. } \label{eq:bivariational critical point condition on submanifold}
\end{equation}

Before commencing on the discussion of approximations, we give a necessary and sufficient condition for $d\cE$ to have  locally unique roots. By locally unique, we mean that there is a neighborhood $U$ of $u$ such that $u' \in U\setminus\{u\}$ implies $d\cE_{u'} \neq 0$. Thus, a root $u\in\mathcal{S}_\varphi$ is not locally unique if and only if $u$ is an accumulation point in the set of roots.

\begin{proposition}[Structure of the set of roots]\label{prop:roots}
    Let $h=\langle\cdot,H\cdot\rangle :\cY\times\cY \to \C$ be an elliptic Hermitian form, and let $\varphi\in\cY$. Let $\mathcal{R} \subset \mathcal{S}_\varphi$ denote the set of roots of $d\cE$ and $\mathcal{R}_\lambda \subset \mathcal{R}$ be the subset of roots satisfying $\cE(u) = \lambda$. Let $\mathcal{U}_\lambda\subset\cY$ be the (linear space of) eigenvectors of $H$ with eigenvalue~$\lambda$. The following statements then hold:
    \begin{enumerate}
        \item $\mathcal{R}_\lambda =  ({\mathcal{U}}_\lambda \times \mathcal{U}_\lambda)\cap \mathcal{S}_\varphi$.
        \item $\mathcal{R}_\lambda \cap \mathcal{R}_{\lambda'} = \emptyset$ whenever $\lambda \neq \lambda'$.
        \item $\mathcal{R}_\lambda$ is closed and smoothly path-connected.
        \item $\mathcal{R} = \bigcup\{ \mathcal{R}_\lambda \mid \lambda \; \text{is an eigenvalue of $H$} \}$.
        \item If $u \in \mathcal{R}_\lambda$, there are no roots nearby belonging to a different eigenvalue. In particular, $u$ is locally unique if and only if $\mathcal{R}_\lambda$ has exactly one element, if and only if the eigenvalue~$\lambda$ has multiplicity one.
    \end{enumerate}
\end{proposition}
\begin{proof}
Statements (1) and (4) follow from Lemma~\ref{Lemma: State space with intermediate normalization}. Statement (2) follows from the fact that eigenvalues of eigenvectors are uniquely determined.

We now prove (3). Assume we are given $u_i=(\omega_i, \psi_i) \in \mathcal{R}_\lambda$ for $i=1,2$. For $t \in \C$, let $\psi(t) := (1-t)\psi_1 + t\psi_2$.  Then $H\psi(t) = \lambda \psi(t)$, and $\braket{\varphi,\psi(t)} = 1$. Let $\hat{\omega}(t) := (1-\bar t)\omega_1 + \bar t\omega_2$,  and finally $\omega(t) := \braket{\psi(t),\hat{\omega}(t)}^{-1}\hat{\omega}(t)$. We have $H \omega(t) = \lambda \omega(t)$, and $\braket{\omega(t),\psi(t)}=1$ except for zeros of the overlap
\[ \braket{\hat{\omega}(t),\psi(t)} = (1-t)^2 + c t (1-t) + t^2, \]
where $c = \braket{\omega_1,\psi_2}+\braket{\omega_2,\psi_1}$. The overlap has at most two roots $t_1,t_2 \in \C\setminus\{0,1\}$. Choose a smooth complex path $t$ connecting $0$ and $1$ that avoids $t_1$ and $t_2$. Since $u(t):=(\omega(t),\psi(t)) \in \mathcal{R}_\lambda$,  we have connected~$u_1$ and~$u_2$ smoothly. To finish the proof of (3), we note that $\mathcal{R}_\lambda = \cE^{-1}(\{\lambda\})\cap d\cE^{-1}(\{0\})$, and $\cE_h$ and $d\cE$ are continuous, so that the inverse images are closed.

Finally, we prove (5). Take $u = (\omega,\psi)\in \mathcal{R}_\lambda$. Writing $u' = (\omega',\psi')$, the function $a(u') := \braket{\omega, \psi'}$ is continuous on $\mathcal{S}_\varphi \subset \cY\times\cY$, and $a(u) = 1$. Thus, if we fix $0<\varepsilon<1$, there is a $\delta>0$ such that for all $v \in \mathcal{S}_\varphi \cap B(u,\delta)$ we have $|a(v) - 1| < \varepsilon$. Recall that eigenvectors belonging to different eigenvalues are orthogonal. Hence, for all $v \in \mathcal{R}_{\lambda'}$
with $\lambda'\ne\lambda$, we have $a(v)=0$. It follows that $\mathcal{R} \cap B(u,\delta) \subset \mathcal{R}_\lambda$.
\end{proof}

The proposition shows that the solution space $\mathcal{R}$ splits into disjoint closed and open components~$\mathcal{R}_\lambda$. There are no opportunities for locally non-unique solutions other than those stemming from degeneracies in the \emph{eigenvalues} (regardless of any continuous parts of the spectrum), and in that case the non-uniqueness results in having  a non-zero-dimensional manifold inside $\mathcal R$.

\subsection{Galerkin approximation and a bivariational method for eigenvalue estimation}
\label{sec:galerkin}
In this subsection, we define Galerkin approximations to the problem~\eqref{eq:bivariational critical point condition}. The main idea is to select a family of increasing complex (recall Remark~\ref{rem:holomorphic}) submanifolds $\mathcal{S}_\delta \subset \mathcal{S}_\varphi$ and restrict the variational problem according to~\eqref{eq:bivariational critical point condition on submanifold}. For sufficiently large $\cS_\delta$, one should get approximations~$u_\delta$ close to the exact solution $u_*$.

We begin by defining a Galerkin family of subspaces, a standard tool in numerical analysis of partial differential equations (see, e.g., \cite{CalozRappaz1997}).

\begin{definition}[Galerkin family of  subspaces]\label{def:galerkin}
Let $\cX$ be a separable Hilbert space. A \emph{Galerkin family of subspaces in }$\cX$ is a family $\{\cX_\delta\}_{\delta>0}$ of closed subspaces of $\cX$ indexed by a parameter $\delta > 0$, such that $\cX_\delta \subset \cX_{\delta'}$ whenever $\delta' < \delta$, and the orthogonal projections $P_\delta:\cX\to\cX_\delta$ converge strongly to $\operatorname{Id}_\cX$ as $\delta\rightarrow 0$.
\end{definition}

\begin{remark}\label{remark: Galerkin net}
    The Galerkin family of subspaces $\{\cX_\delta \}_{\delta > 0}$ can be generalized to a net of subspaces, where the parameter $\delta$ takes on values from a directed set. In this case, we define a \emph{Galerkin family of subspaces in} $\cX$ as a net $\{\cX_\delta\}_{\delta\in \Delta}$ of closed subspaces of $\cX$, such that $\cX_\delta \subset \cX_{\delta'}$ whenever $\delta \leq \delta'$ for all pairs $\delta, \delta' \in \Delta$, where $\Delta$ is some directed set with ordering $\leq$, and such that the orthogonal projectors $P_\delta:\cX\to\cX_\delta$ converge strongly to $\operatorname{Id}_\cX$, i.e.,
\begin{align*}
    \lim_{\delta \in \Delta} P_\delta(\varphi) = \varphi.
\end{align*}
As none of our proofs depend on the choice of a directed set, and as the notation ``$\delta \to 0^+$'' is very common in the literature, we will use this notation regardless of whether we consider a net or a sequence of subspaces.
\end{remark}

We next define the concept of a computational method for estimation of eigenvalues of a Hermitian elliptic form. Recall that for real or complex normed spaces $\cK,\mathcal{L}$ and a map $F:\cK\to \mathcal{L}^*$, we write $\langle Fx|y\rangle :=(Fx)(y)$, where $x\in \cK, y\in \mathcal{L}$.

\begin{definition}[Bivariational method for eigenvalue estimation]\label{def:bivariational method}
Let $\cY\hookrightarrow\cX\hookrightarrow\cY^\times$ be a Gelfand triple, let $\varphi\in\cY$, and let $\mathcal S_\varphi$ be as defined in Lemma \ref{Lemma: State space with intermediate normalization}. Let $\Phi:\cK\to\cS_\varphi$ be a global complex chart, which is known to exist by Lemma~\ref{lemma:global-chart} and Remark~\ref{rem:holomorphic}.

(a) We say that the tuple $M:=(\cX,\cY, \varphi, \Phi)$ is  a \emph{bivariational method for eigenvalue estimation of $(\cX,\cY)$-elliptic forms}.

(b) If $h$ is a $(\cX,\cY)$-elliptic form, then the \emph{local coordinate form relative to $\Phi$} of the set of solutions to \eqref{eq:bivariational critical point condition} is the set
\begin{equation}
M(h):= \left\{ x\in\cK: \langle d(\cE_h\circ\Phi)_x| y\rangle = 0 \text{ for all } y\in\cK\right\},
\label{eq:bivariational root set in local coordinates}
\end{equation}
where $d(\cE_h\circ\Phi):\cK\to \cK^*$.

(c) Given a Galerkin family of subspaces $\{\cK_\delta\}_{\delta>0}$ in $\cK$, the \emph{local coordinate form relative to~$\Phi$} of the set of solutions to \eqref{eq:bivariational critical point condition on submanifold} is given by
\begin{equation}
M_\delta (h):= \left\{ x\in\cK_\delta: \langle d(\cE_h\circ\Phi)_x|y\rangle = 0 \text{ for all } y\in\cK_\delta\right\}.
\label{eq:bivariational root set in local coordinates, Galerkin discretization}
\end{equation}
\end{definition}

In practical computer implementations, quasi-Newton methods are employed to locate elements of $M_\delta(h)$.

In Section~\ref{subsection:inf-sup theorem}  we will give conditions for an element $x$ in $M(h)$ or $M_\delta(h)$ to be locally unique, in the sense that there exists $\varepsilon'>0$ such that $B_{\varepsilon'}(x)\cap M(h)=\{x\}$.  Further,  under additional conditions, there exists $\delta_0$ such that for every $\delta<\delta_0$, we have $B_{\varepsilon'}(x)\cap M_\delta(h) = \{x_\delta\}$ and the approximate solutions $\{x_\delta\}_{\delta<\delta_0}$ converge to $x$.

In the sequel, by \emph{a priori} estimates we mean the error estimates in terms of the exact solution, whereas  \emph{a posteriori} estimates are concrete estimates that are based on computable quantities.
In order to obtain these two kinds of estimates for bivariational methods for eigenvalue calculation and their Galerkin approximations  we will appeal to  classical results by Caloz--Rappaz~\cite{CalozRappaz1997}.

\subsection{A nonlinear error estimation theorem: a priori and a posteriori estimates}\label{subsection:inf-sup theorem}
Following the framework in \cite{CalozRappaz1997}, the key technical ingredient that enables  us  to  describe locally unique solutions is based on the so-called \emph{inf-sup} condition.   We discuss this condition in Appendix \ref{Appendix: Generalized Inf-sup condition} and now turn to the main result.

We need  to introduce some notation. Assume $\cZ$ is a Hilbert space, $U\subset\cZ$ is a subset and we are given a map $G: U\to \cZ^*$.  Whenever we have a closed subspace $\mathcal V\subset \cZ$, we define $G_{\mathcal V} : U\cap \mathcal V \to \mathcal V^*$ by
\begin{equation}\label{Equation: F_delta}
    \langle G_{\mathcal V}(u)|v\rangle = \langle G(u)|v\rangle\quad (v\in\mathcal V).
\end{equation}
Given a bounded linear operator $T:\cZ\to\cZ^*$, set also
\begin{equation}\label{Equation: awesome beta definition}
\beta(T,\mathcal{V}):=\inf_{v\in \mathcal{V}\backslash \{0\}}\sup_{v' \in \mathcal{V}\backslash\{0\}} \frac{|\braket{T v|v'}|}{\|v\|\, \|v'\|}
=\inf_{v\in \mathcal{V}\backslash \{0\}}\frac{\|T_\cV v\|}{\|v\|}.
\end{equation}
Equivalently, $\beta(T,\mathcal{V})=\inf_{\substack{v\in\mathcal V\\\|v\|=1}}\sup_{\substack{v'\in\mathcal V\\\|v'\|=1}}|\braket{T v|v'}|=\inf_{\substack{v\in\mathcal V\\\|v\|=1}}\|T_\cV v\|$. Let us also observe that if $T_\cV:\cV\to\cV^*$ is invertible, then
\begin{equation}\label{eq:beta-vs-inverse}
\beta(T,\mathcal{V})=\inf_{\phi\in \mathcal{V}^*\backslash \{0\}}\frac{\|\phi\|}{\|(T_\cV)^{-1}\phi\|}=\|(T_\cV)^{-1}\|^{-1}.
\end{equation}

In the following theorem, we shall assume that we are given an open ball $B(z_*,\varepsilon_0)\subset\cZ$ and a holomorphic map $F: B(z_*,\varepsilon_0)\rightarrow \cZ^*$ such that $dF: B(z_*,\varepsilon_0)\to\mathcal B(\cZ,\cZ^*)$ is Lipschitz, so that
\begin{equation}\label{eq:L}
\|dF_z-dF_{z'}\|\le L\|z-z'\|
\end{equation}
for some $L\ge0$ and all $z,z'\in B(z_*,\varepsilon_0)$. We then introduce the following quantities:
\begin{equation}\label{Equation: Definition of xi delta}
    \chi(\mathcal V) := \frac{L}{2}\|dF_{z_*}\|\,d(z_*,\mathcal V),
\end{equation}
where $d(z_*,\mathcal V):=\inf_{z\in\mathcal V}\|z_*-z\|$, and
\begin{equation}\label{Equation: Definition of eta delta}\kappa(u) := \frac{L}{2}\|(dF_{u})^{-1}\|^2\|F(u)\|.
\end{equation}
We also introduce the function
\begin{equation}\label{Equation: my litte f function} g(\xi) := \begin{cases} \frac{1}{2\xi}\left(1-\sqrt{1-4\xi}\right), &\text{ if } 0<\xi\leq \frac{1}{4}, \\
1, & \text{ if } \xi = 0.
\end{cases}\end{equation}
Note that $1\leq g(\xi)\leq 2$ for all $0\leq \xi\leq 1/4.$

With this notation in place we can now state the main result of this section.
\begin{theorem}[Nonlinear error estimation theorem]\label{Theorem: Non-linear inf-sup}
Assume $\cZ$ is a Hilbert space, $B(z_*,\varepsilon_0)\subset\cZ$ is an open ball and $F: B(z_*,\varepsilon_0)\rightarrow \cZ^*$ is a holomorphic map with $F(z_*)=0$. Assume also that $\{\cZ_\delta\}_{0<\delta\leq1}$ is a family of closed nonzero subspaces of $\cZ$ and the following conditions are satisfied:
\begin{enumerate}
\item The operator $dF_{z}:\cZ\to\cZ^*$ is invertible for all $z\in B(z_*,\varepsilon_0)$.
\item The map $dF:B(z_*,\varepsilon_0) \to \cB(\cZ,\cZ^*)$ is Lipschitz, with Lipschitz constant $L\ge0$.
\item The operator $(dF_{z_*})_{\cZ_\delta}:\cZ_\delta\to\cZ_\delta^*$ is invertible for all $0<\delta\le1$.
\item We have $\alpha_\delta := \beta(dF_{z_*},\cZ_\delta)\ge\gamma$ for some $\gamma>0$ and all $0<\delta \leq 1$.
\item We have $\displaystyle\lim_{\delta \to 0}{d(z_*,\cZ_\delta)}= 0$.
\end{enumerate}

Then there exists $\varepsilon'>0$ such that for every $0<\varepsilon\le\varepsilon'$ there is $\delta_\varepsilon>0$ with the property that if $0<\delta\leq \delta_\varepsilon$, then the map $F_{\cZ_\delta}$ has a unique zero $z_\delta$ in $\cZ_\delta\cap B(z_*,\varepsilon)$.  Furthermore, we have the \emph{a priori} error estimate
\begin{equation}\|z_*-z_\delta\|\leq g\left(\alpha_\delta^{-2}\chi(\cZ_\delta)\right)\frac{\|dF_{z_*}\|}{\alpha_\delta}d(z_*,\cZ_\delta)
\label{Equation: A priori bound.}\end{equation}
and the \emph{a posteriori} error estimate
\begin{equation}    \label{Equation: A posteriori bound.}\|z_*-z_\delta\|\leq g(\kappa(z_\delta))\|(dF_{z_\delta})^{-1}\|\|F(z_\delta)\|.\end{equation}
\end{theorem}

We give the proof of this theorem in Appendix \ref{Appendix: Proof of non-linear inf-sup}.

\begin{remark}
Theorem \ref{Theorem: Non-linear inf-sup} and its proof remain valid for real Hilbert spaces $\cZ$ and differentiable maps $F: B(z_*,\varepsilon_0)\rightarrow \cZ^*$. It is a refinement and a generalization of Theorem 7.1 in \cite{CalozRappaz1997}. In our version of the result the subspaces $\cZ_\delta$ are not assumed to be finite-dimensional. In addition, we provide more explicit \emph{a priori} and \emph{a posteriori} estimates. 
\end{remark}

\begin{remark} \label{Remark: dF invertible is equivalent to dF loc. Lipschitz.}
The conclusion of the theorem does not change if we replace $B(z_*,\varepsilon_0)$ by a smaller ball. Since the map $z\mapsto dF_z$ is continuous in our holomorphic setting and the set of invertible operators is open, it follows that condition (1) can be replaced by the assumption that $dF_{z_*}$ is invertible.

Similarly, since the map $z\mapsto dF_z$ is continuously differentiable, it is Lipschitz in a sufficiently small neighbourhood of $z_*$, with the Lipschitz constant arbitrarily close to $\|d^2F_{z_*}\|$. It follows that condition (2) can be omitted altogether and then in the \emph{a priori} and \emph{a posteriori} estimates we can take any $L>\|d^2F_{z_*}\|$.
\end{remark}

\begin{remark}\label{rem:fd}
The condition $\alpha_\delta\ge\gamma>0$ implies that the operator $(dF_{z_*})_{\cZ_\delta}$ has zero kernel. Therefore if the spaces $\cZ_\delta$ are finite-dimensional, then this condition already implies that the operators $(dF_{z_*})_{\cZ_\delta}$ are invertible, so (3) follows from (4) in this case.
\end{remark}

\begin{remark}
In the case that $F(z)=Az-D$ for some linear operator $A$ and $D\in\cZ^*$, the Lipschitz constant $L$ equals zero, and so we obtain the linear inf-sup error estimates
\[\|z_*-z_\delta\|\leq \frac{\|A\|}{\alpha_\delta} d(z_*,\cZ_\delta)\]
and
\[\|z_*-z_\delta\|\leq \|A^{-1}\| \|Az_\delta-D\|.\]
The first inequality is sometimes referred to as Céa's Lemma \cite{brennerMathematicalTheoryFinite2008}*{Theorem 2.8.1}.
\end{remark}

\begin{proposition}\label{Proposition: Smooth inf-sup assumptions}
Suppose that the map $F$ from Theorem~\ref{Theorem: Non-linear inf-sup} is of the form $F=d\mathcal E$ for some $\mathcal E\in \mathcal O(B(z_*,\varepsilon_0))$. Then condition (3) there follows from (4), while condition (1) can be replaced by the condition
$$
\alpha:=\beta(dF_{z_*},\cZ)>0.
$$
Furthermore, if $\{\cZ_\delta\}_\delta$ is a Galerkin family in $\cZ$, then the last condition also follows from~(4), while (5) holds automatically.
\end{proposition}

\begin{proof}
If $F = d\mathcal E$, then $dF_{z_*}=d^2 \mathcal E_{z_*}$ and $(dF_{z_*})_{\cZ_\delta}$ are symmetric, and hence the assumptions $\alpha>0$ and $\alpha_\delta>0$ imply that $dF_{z_*}$ and $(dF_{z_*})_{\cZ_\delta}$ are invertible by Corollary~\ref{Corollary: Symmetric inf sup}. Therefore (3) follows from (4), while (1) can be replaced by the assumption $\alpha>0$ by Remark \ref{Remark: dF invertible is equivalent to dF loc. Lipschitz.}.

Finally, assume that $\{\cZ_\delta\}_\delta$ is a Galerkin family. Then (5) holds by definition. Assume (4) is true. This implies that
$$
\|dF_{z_*}(z)\|\ge\gamma\|z\|
$$
for all $z\in\bigcup_\delta\cZ_\delta$, hence for all $z\in\cZ$ by the definition of a Galerkin family. This means exactly that $\beta(dF_{z_*},\cZ)\ge\gamma$.
\end{proof}

We shall apply Theorem \ref{Theorem: Non-linear inf-sup} to the bivariational method for eigenvalue estimation described in Definition \ref{def:bivariational method}. Thus, we set \begin{equation}\label{eq:F_h}
    F_{\Phi,h} := d(\mathcal E_h\circ\Phi),
\end{equation} with $\Phi:\cK\to\cS_\varphi$ being a global chart, as in Definition \ref{def:bivariational method}. If the conditions (1)--(5) of Theorem~\ref{Theorem: Non-linear inf-sup} hold for $F_{\Phi,h}$ and a given Galerkin family of subspaces $\{\cK_\delta\}_\delta$, we obtain error estimates for the bivariational method for eigenvalue estimation. Our goal will thus be to ensure the validity of these conditions. By Proposition~\ref{Proposition: Smooth inf-sup assumptions} and Remark~\ref{Remark: dF invertible is equivalent to dF loc. Lipschitz.}, we need only to check the condition $\alpha_\delta\ge\gamma>0$.

The next proposition and corollary provide conditions for the inequality $\alpha>0$ to be satisfied for the map $F_{\Phi,h}$, independently of a Galerkin approximation and the condition $\alpha_\delta\ge\gamma>0$. Before formulating it, let us extend our definition of $\beta(T,\mathcal V)$ as follows. Given a symmetric $\R$-bilinear form $B:\cZ\times\cZ\to\C$ and a closed real subspace $\mathcal V\subset\cZ$, define
$$
\beta(B,\mathcal{V}):=\inf_{v\in \mathcal{V}\backslash \{0\}}\sup_{v' \in \mathcal{V}\backslash\{0\}} \frac{|B(v,v')|}{\|v\|\, \|v'\|}.
$$
When $\cV$ is a complex subspace and $B$ is $\C$-bilinear, defined by a symmetric operator $T:\cZ\to\cZ^*$, this gives back $\beta(T,\mathcal V)$.

\begin{proposition}
Assume $h : \cY\times\cY \to \C$ is a Hermitian  $(\cX,\cY)$-elliptic form, with constants~$M$, $\lambda_0$ and $c$  as in  \eqref{eq:continuous-embedding-norm} and \eqref{eq:garding}, and let $\hat H$ be the associated self-adjoint operator. Consider the corresponding Rayleigh quotient $\mathcal E_h$ and the manifold $\mathcal{S}_\varphi\subset\cY\times\cY$  of intermediately normalized states from Lemma~\ref{Lemma: State space with intermediate normalization} for some $\varphi \in \cY$. Suppose that $u_* = (\omega_*,\psi_*) \in\mathcal S_\varphi$ is an eigenvector pair with eigenvalue $\lambda_* = \mathcal{E}_h(u_*)$ with multiplicity one and subject to a spectral gap, i.e., with
$$
\gamma_*:=\operatorname{inf}\{|\lambda_*-\lambda'|: \lambda' \in \operatorname{spec}(\hat H)\setminus \{\lambda_*\}\}>0.
$$
Consider the symmetric $\R$-bilinear form $d^2(\cE_h)_{u_*}: (\cY\times\cY)\times(\cY\times\cY)\to\C$ and the real tangent space $\mathcal V := T_{u_*} \mathcal{S}_\varphi\subset\cY\times\cY$. Then
\begin{equation*}
\beta(d^2(\cE_h)_{u_*},\cV)\ge\tilde\alpha := \frac{\gamma_*M^2c^2}{(\gamma_*+\lambda_*+\lambda_0)\left((\lambda_*+\lambda_0)\|\varphi\|^2_\cX\|u_*\|^2_{\cX\times\cX} + M^2c\right)}>0.
\label{Proposition: d^2E satisfies an inf-sup condition}
\end{equation*}
\end{proposition}

The proof is given in Appendix \ref{Proof of inf-sup lemma}.

\begin{corollary} \label{Lemma: inf sup med chart} Assume the hypotheses and notation of Proposition \ref{Proposition: d^2E satisfies an inf-sup condition}, and let $\kappa_*\in \cK$ be such that $\Phi(\kappa_*) = u_*$. Then
\[\beta(d(F_{\Phi,h})_{\kappa_*},\cK)\geq
      \frac{\tilde\alpha}{\|(d\Phi_{\kappa_*})^{-1}\|^2}>0.\]
\end{corollary}
\begin{proof}
Since $F_{\Phi,h} = d(\mathcal E_h\circ\Phi)$ and $d(\mathcal E_h)_{\Phi(\kappa_*)} = 0$, for $\xi,\eta \in \cK$ we get
$$
\langle d(F_{\Phi,h})_{\kappa_*}\xi|\eta\rangle = d^2(\mathcal E_h\circ \Phi)_{\kappa_*}(\xi,\eta) =d^2(\cE_h)_{\Phi(\kappa_*)}(d\Phi_{\kappa_*} (\xi),d\Phi_{\kappa_*} (\eta)).
$$
The result follows by noticing that $\|d\Phi_{\kappa_*}(\xi)\|\ge \|(d\Phi_{\kappa_*})^{-1}\|^{-1}\|\xi\|$ for all $\xi\in\cK$.
\end{proof}

We now turn to the condition $\alpha_\delta\ge\gamma>0$. It can sometimes be verified directly or by using the concept of \emph{coercivity}, which we introduce next. This notion has been studied in connection with, for example, Helmholtz-like problems \cites{bonnet-ben_dhia_time_2010,ciarlet_t-coercivity_2012}.

\begin{definition}[$R$-coercivity]\label{def:coercivity}
Assume $\cZ$ is a Hilbert space and $A\in \cB(\cZ,\cZ^*)$. For an invertible bounded antilinear operator $R:\cZ\to\cZ$, we say that~$A$ is \emph{$R$-coercive} if there exists a constant $\gamma > 0$ such that for all $z\in\cZ$ we have
\begin{equation}\label{Equation: Strong non-degeneracy}
|\braket{ARz| z}| \geq \gamma \|z\|^2.
\end{equation}
We refer to $(R,\gamma)$ as a \emph{coercivity pair} for $A$.
\end{definition}

\begin{lemma}\label{Lemma: Strong nondegeneracy}
Assume $\cZ$ is a Hilbert space, $A\in \cB(\cZ,\cZ^*)$ and $(R,\gamma)$ is a coercivity pair for~$A$. Assume $\cV\subset\cZ$ is a closed nonzero subspace such that $R\cV=\cV$. Then the operator $A_\cV:\cV\to\cV^*$ is invertible and
$$
\|(A_\cV)^{-1}\|^{-1}=\beta(A,\cV)\ge \frac{\gamma}{\|R\|}.
$$
\end{lemma}

\begin{proof}
Since $(R|_\cV,\gamma)$ is a coercivity pair for $A_\cV$ and $\|R|_\cV\|\le\|R\|$, it suffices to prove the lemma for $\cV=\cZ$.
We have
\begin{align*}
\beta(A,\cZ)&=\inf_{z\in \cZ\backslash \{0\}}\sup_{z' \in \cZ\backslash\{0\}} \frac{|\braket{A z|z'}|}{\|z\|\,\|z'\|}
=\inf_{z\in \cZ\backslash \{0\}}\sup_{z' \in \cZ\backslash\{0\}} \frac{|\braket{AR z|z'}|}{\|Rz\|\,\|z'\|}\\
&\ge \inf_{z\in \cZ\backslash \{0\}}\frac{\gamma\|z\|^2}{\|Rz\|\,\|z\|}=\frac{\gamma}{\|R\|}.
\end{align*}
By Theorem~\ref{Theorem: Generalized Inf-sup condition} it follows that $A$ is injective and has closed range. In order to prove that $A$ is surjective, as in the proof of Corollary~\ref{Corollary: Symmetric inf sup}, it suffices to show that if $\langle Az'|z\rangle=0$ for all $z'\in\cZ$, then $z=0$. By taking $z':=Rz$ we see that this is indeed true by the coercivity. Finally, the equality $\|A^{-1}\|^{-1}=\beta(A,\cZ)$ is already established in~\eqref{eq:beta-vs-inverse}.
\end{proof}

Therefore if $d(F_{\Phi,h})_{\kappa_*}$ is $R$-coercive and we are given a Galerkin family $\{\cK_\delta\}_\delta$ such that $R\cK_\delta=\cK_\delta$ for all $\delta$, then by the above lemma we get that $\alpha_\delta:=\beta(d(F_{\Phi,h})_{\kappa_*},\cK_\delta)\ge\gamma/\|R\|$, so condition (4) in Theorem~\ref{Theorem: Non-linear inf-sup} is satisfied. In Section \ref{sec:error-analysis-bivp} we will use this to derive error estimates for coupled-cluster methods. 

\section{The cluster algebra in second quantization}
\label{sec:algebra-cluster-operators}

The aim of this section is to define the algebra of cluster operators, or \emph{cluster algebra}, in the generality of abstract excitation operators associated to an orthogonal decomposition of an arbitrary Hilbert space.  Our construction generalizes the approach by Schneider, see  \cite{Schneider2009}*{Section~4} and Rohwedder~\cite{RohwedderPhD}*{Section~3}.

\subsection{Fermi--Fock space}\label{subsection: Fermi-Fock}

We begin by recalling some standard constructions in second quantization. In so doing, we also fix our notation. The material presented in  subsections \ref{subsection: Fermi-Fock} and \ref{subsection:creation annihilation} can be found in many sources; we follow \cite{BratteliVol2} and \cite{Harpe_CAR}*{Chapter~7}.

Let $\mathcal{H}$ be a Hilbert space with inner product $\braket{\cdot,\cdot}_\cH$. Let $\cH^{\otimes n}$, for $n\geq 1$, be the  $n$-fold Hilbert space tensor product of $\cH$, with inner product \cite{Harpe_CAR}
\begin{align}
    \innerprod{\xi_1 \otimes \cdots \otimes \xi_n}{\eta_1 \otimes \cdots \otimes \eta_n}_{\cH,n} = \prod_{i = 1}^n \innerprod{\xi_i}{\eta_i}_\cH. \label{innerproduct_on_H_tensor_n}
\end{align}
We let $\Vert \cdot \Vert_{\cH, n}$ denote the norm on $\cH^{\otimes n}$. The full Fock space of $\cH$ is given by the Hilbert space direct sum
\begin{align}
   \mathcal{F(\mathcal{H})} := \bigoplus_{n \geq 0} \mathcal{H}^{\otimes n} = \mathbb{C} \oplus \mathcal{H} \oplus (\mathcal{H}\otimes \mathcal{H}) \oplus (\mathcal{H}\otimes \mathcal{H}\otimes \mathcal{H})\oplus\cdots, \label{eq: fock space}
\end{align}
where we used the standard convention $\cH^{\otimes 0}=\mathbb C$.

For each $n\geq 1$, we define a unitary representation $\pi_n$ of the symmetric group $S_n$ on $\cH^{\otimes n}$ by linearly extending its natural action on pure tensor products, given by
\begin{equation} \label{equation: representation of Sn}
    \pi_n(\sigma)(\xi_1 \otimes \cdots \otimes \xi_n) = \xi_{\sigma^{-1}(1)} \otimes \cdots \otimes \xi_{\sigma^{-1}(n)},
\end{equation}
for $\sigma \in S_n$ and $\xi_1,\dots,\xi_n\in \cH.$
Let $P_n^-: \mathcal{H}^{\otimes n} \to \mathcal{H}^{\otimes n}$ be the corresponding projection onto the space of antisymmetric tensors,
\begin{equation}
P_n^-(\xi_1 \otimes \cdots \otimes \xi_n)=\frac{1}{n!}\sum_{\sigma \in S_n} (-1)^{\abs{\sigma}} \pi_n(\sigma)(\xi_1 \otimes \ \cdots \otimes \xi_n), \label{eq: projection P_n^- onto HN}
\end{equation}
where $\xi_1,\dots,\xi_n \in \cH$ and $\abs{\sigma}$ is the parity of the number of transpositions in the permutation~$\sigma$. We identify the \emph{$n$-fold exterior product} $\bigwedge^n \cH$ with the image of $P_n^-$ by putting
\begin{align}
    \xi_1 \wedge \cdots \wedge \xi_n := \sqrt{n!}P_n^-(\xi_1 \otimes \cdots \otimes \xi_n) \in \bigwedge^n\cH\label{def_of_wedge_product_elementary_tensor}
\end{align}
for $\xi_1,\dots,\xi_n\in \cH$. In many-body theory this is known as the \emph{Slater determinant} of $\xi_1,\dots,\xi_n$.

We let $\bigwedge^0\cH:=\cH^{\otimes 0}=\mathbb C$.
We define the \emph{Fermi--Fock space associated with $\cH$}, also known as the antisymmetric Fock space, as the Hilbert space direct sum
\begin{align}
    \mathcal{F}_{-}(\mathcal{H}) := \bigoplus_{n \geq 0} \bigwedge^n \mathcal{H}. \label{fermi_fock_space}
\end{align}

Note that for any $\xi_1,\dots,\xi_n,\eta_1,\dots,\eta_n\in\cH$ we have
\begin{equation}\label{innerproduct wedge space as determinant}
    \innerprod{\xi_1 \wedge \cdots \wedge \xi_n}{\eta_1 \wedge \cdots \wedge \eta_n}_{\cH, n}
=\mathrm{det}\left((\innerprod{\xi_i}{\eta_j}_\cH)_{i,j = 1}^n\right).
\end{equation}
We record a consequence of \eqref{innerproduct wedge space as determinant} which will be used throughout the paper. First, we recall that a  partially ordered set $(\cJ,\leq)$ is totally ordered if for each pair $j_1,j_2\in \cJ$, either $j_1\leq j_2$ or $j_2\leq j_1$.

\begin{lemma}(\cite{Harpe_CAR}*{Remark~7.7(i)})\label{lemma:basis for wedge of n spaces}
If $\cH$ is a Hilbert space with an orthonormal basis $\{\eta_j\}_{j\in \cJ}$, where  $\cJ$ is totally ordered, then the set
\begin{equation*}
\{\eta_{j_1}\wedge \cdots \wedge \eta_{j_n}: j_1,\dots,j_n\in \cJ,j_1<\cdots <j_n\}
\end{equation*} is an orthonormal basis for $\bigwedge^n\cH$ for all $n\geq 1$.
\end{lemma}
The crucial observation here is that the factor $\sqrt{n!}$ in \eqref{def_of_wedge_product_elementary_tensor} ensures that the unit vector $\eta_{j_1}\otimes\cdots \otimes \eta_{j_n}$ in $\cH^{\otimes n}$ is sent by  $\sqrt{n!}P_n^-$ onto the unit vector $\eta_{j_1}\wedge \cdots \wedge \eta_{j_n}$.

In particular, if $\cH$ has finite dimension $M$, then $\bigwedge^n\cH=0$ for $n>M$ and $\mathcal{F}_{-}(\mathcal{H})$ has dimension $2^M$.

\subsection{Creation and annihilation operators}\label{subsection:creation annihilation} We continue to follow \cite{Harpe_CAR}. For each $n\ge1$ and $\xi \in \mathcal H$, we have a linear operator $c_n^\dagger(\xi) \colon\bigwedge^n \mathcal{H} \longrightarrow \bigwedge^{n+1} \mathcal{H}$ such that
\begin{equation}
    c^\dagger_n(\xi)(\eta_1 \wedge \cdots \wedge \eta_n)=\xi \wedge \eta_1 \wedge \cdots \wedge \eta_n \label{creation_n}
\end{equation}
for all $\eta_1,\dots,\eta_n\in\cH$. 
Its adjoint $c_n(\xi) \colon \bigwedge^{n + 1} \mathcal{H} \longrightarrow \bigwedge^{n} \mathcal{H} $ is determined by
\begin{equation}
         c_n(\xi)(\eta_1 \wedge \cdots \wedge \eta_{n + 1})= \sum_{j = 1}^{n + 1} (-1)^{j - 1} \langle \xi,\eta_j\rangle \eta_1 \wedge \cdots \wedge \widehat{\eta_j} \wedge \cdots \wedge \eta_{n + 1} \label{annihilation_n},
\end{equation}
where $\widehat{\eta_j}$ indicates that the $\eta_j$-component has been removed.
For $n = 0$, we define $c_0^\dagger(\xi) \colon \mathbb C\to\cH$ by $c_0^\dagger(\xi)1:=\xi$ and let $c_0(\xi):\cH\to\mathbb C$ be its adjoint, $c_0(\xi)\eta:=\langle\xi,\eta\rangle$.

\smallskip

For each $\xi\in\cH$, the operators $c_n^\dagger (\xi)$ define a \emph{creation operator}  $c^\dagger(\xi) : \mathcal{F}_-(\cH) \to \mathcal{F}_-(\cH)$, which acts as $c_n^\dagger (\xi)$ on $\bigwedge^n\cH$.
Similarly, the \emph{annihilation operator} $c(\xi)  : \mathcal{F}_-(\cH)\to \mathcal{F}_-(\cH)$ acts as zero on the vacuum sector and as $c_n(\xi)$ on $\bigwedge^{n+1}\mathcal H$. The operators $c^\dagger(\xi)$ and $c(\xi)$ are bounded, of norm $\|\xi\|_\cH$, see \cite{Harpe_CAR}*{Section~7B}.

These operators satisfy the \emph{canonical anticommutation relations} (CAR), namely
\begin{equation}
    \acomm{c^\dagger(\xi)}{c^\dagger(\eta)} = \acomm{c(\xi)}{c(\eta)}=0, \label{CAR_relation_1}
\end{equation}
\begin{equation}
   \acomm{c^\dagger(\xi)}{c(\eta)} = \langle \eta,\xi \rangle_\cH I, \label{CAR_relation_2}
\end{equation}
for all $\xi, \eta \in \cH$, where $\{S,T\}$ denotes the anti-commutator of operators $S$ and $T$, $\{S,T\}=ST+TS$.

\subsection{The cluster algebra, a first look}
Before we proceed, a comment is also in place about the construction of the cluster algebra that is standard in quantum chemistry: usually one works with excitation operators obtained from an orthonormal basis inside the Hilbert space $L^2(\R^3\times \Z_2)$ endowed with  the product measure corresponding to the Lebesgue measure on~$\R^3$ and the counting measure in the second component, and identified as $L^2(\R^3)\otimes \C^2$.
A rigorous functional-analytic treatment of the continuous
coupled-cluster formulation is given in~\cites{RohwedderPhD,Rohwedder2013}.
The coupled-cluster method originated in nuclear physics,
in work of Coester \cite{coester_bound_1958},
Coester and K\"ummel \cite{coester_short-range_1960},
and K\"ummel \cite{Kummel1961}, and was subsequently introduced
into quantum chemistry by \v{C}\'{\i}\v{z}ek
\cite{cizek_correlation_1966}.
A related foundational result is Thouless's exponential
parametrization of Slater determinants by single excitations
\cite{Thouless1960}.
In this section we develop a more abstract approach.

\smallskip

In the following, we assume that $\cH$ is a Hilbert space. Fix an orthonormal basis $\mathcal{B} = \{\eta_j\}_{j \in \mathcal{J}}$, with $\mathcal{J}$ totally ordered. We are mostly interested in the case when $\cJ$ is at most countable, and so the reader may keep in mind the situation where $\mathcal{J}=\{1,2,\dots,M\}$, in case $\cH$ is finite-dimensional of dimension $M\geq 1$, or $\mathcal{J}=\N$ if $\cH$ is infinite-dimensional.

Given an integer $1\le N\le|\mathcal J|$, we partition the index set of the basis as  $ \mathcal{J} = \mathcal{O} \sqcup \mathcal{V} $, with $\mathcal O$ consisting of $N$ elements. It is convenient to identify the totally ordered set $\mathcal O$ with $\{1,\dots,N\}$.  Following the standard usage in quantum chemistry, we refer to $\mathcal{O}$ and $\mathcal{V}$ as the  \emph{occupied} and \emph{virtual} indices, respectively. The \emph{occupied}, or \emph{reference}, space is given by
\begin{equation}\label{eq: definition of reference space R}
\mathcal W:=\mathrm{span}\{\eta_{1},\dots,\eta_{N}\}.
\end{equation}
By abuse of notation, we say that $\mathcal{B} = \{\eta_j\}_{j \in \mathcal{J}}$ is \emph{ordered} provided that $\mathcal{J}$ is totally ordered.

\begin{definition} \label{def: single excitation operators}
  Given an ordered basis $\mathcal{B}=\{\eta_j\}_{j \in \mathcal{J}}$, an integer $1\le N\le |\mathcal J|$ and a partition $\mathcal{J} = \mathcal{O} \sqcup \mathcal{V} $, with $|\mathcal O|=N$, we let $X_i^a\colon \HN \to \HN$ for $i\in \cO$ and $a\in \cV$ be the operator
    \begin{align*}
        X_i^a := c^\dagger_{N-1}(\eta_a)c_{N - 1}(\eta_i).
    \end{align*}
\end{definition}
We refer to $X_i^a$ as \emph{the single excitation operator associated to $i$ and $a$} or, in short, a single excitation operator.  To ease the notation, we will from now on suppress the subscript $N - 1$ from the creation and annihilation operators in the definition of a single excitation operator.

In the remainder of this subsection we fix an ordered basis $\mathcal{B}=\{\eta_j\}_{j \in \mathcal{J}}$, an integer $N$ and a partition $\mathcal{J} = \mathcal{O} \sqcup \mathcal{V} $ as in the above definition.

\begin{definition} \label{def:cluster-algebra}
The \emph{cluster algebra} $\mathcal{C}(N, \mathcal{B})$ is the subalgebra of $\mathcal{B}(\HN)$ generated by the family $\{X_i^a : i \in \mathcal{O}, a \in \mathcal{V}\}$. The unitized cluster algebra is defined by
$$
\mathcal{C}_1(N, \mathcal{B}):=\mathcal{C}(N, \mathcal{B})+\mathbb{C}I.
$$
\end{definition}

In order to understand better the structure of $\mathcal{C}(N, \mathcal{B})$, let us establish a few basic properties of single excitation operators.

The following lemma is an immediate consequence of \eqref{annihilation_n} and \eqref{creation_n}.

\begin{lemma}
\label{lem: formula single excitation}
Given a subset $K=\{k_1,k_2\dots,k_N\}$ of $\cJ$, we have that
\begin{equation*}\label{eq:action of single excitation op}
X_i^a(\eta_{k_1}\wedge \cdots \wedge \eta_{k_N})=\begin{cases}(-1)^{j-1}\eta_a\wedge \eta_{k_1}\wedge \cdots \wedge\widehat{\eta_{k_j}}\wedge \cdots \wedge \eta_{k_N},&\text{ if }i=k_j\ \text{for some}\ j,\\
0,&\text{ otherwise}.
\end{cases}
\end{equation*}
\end{lemma}

Equivalently, if $i=k_j$, then $X_i^a(\eta_{k_1}\wedge \cdots \wedge \eta_{k_N})$ is obtained from $\eta_{k_1}\wedge \cdots \wedge \eta_{k_N}$ by replacing $\eta_{k_j}$ by $\eta_a$.

The next result follows from the anticommutation relations \eqref{CAR_relation_1}--\eqref{CAR_relation_2}.

\begin{lemma}\label{lem: new X_i^a^2 = 0}
We have $X_i^aX_j^b=X_j^bX_i^a$. Moreover, $X_i^aX_j^b=0$ if $i=j$ or $a=b$. In particular, $(X_i^a)^2=0$.
\end{lemma}

The following definition is modeled on the concept of excitation operator from, for example, \cite{RohwedderPhD}*{Definition~3.2}.

\begin{definition}
   A \emph{multiple excitation operator}, or simply an excitation operator, is an operator of the form   $X_{i_1}^{a_1} X_{i_2}^{a_2} \cdots X_{i_r}^{a_r}$ for $r\geq 1$, $i_1,\dots,i_r\in \cO$ and $a_1,\dots a_r\in \cV.$
\end{definition}

As a consequence of Lemma \ref{lem: new X_i^a^2 = 0} we obtain the following:
\begin{lemma} \label{lem: excitation operators zero beyond N}
    $X_{i_1}^{a_1} X_{i_2}^{a_2} \cdots X_{i_r}^{a_r} = 0$ if $r > N$. \label{prop: cluster algebra nilpotent}
\end{lemma}
\begin{proof}
    Since $r > N$, the number of single excitation operators in the above expression exceeds the number of occupied indices. This implies that $i_j=i_l$ for some $j\neq l$ and the conclusion follows.
\end{proof}

The last two lemmas imply that the algebra $\cC(N,\cB)$ is commutative and
\[
\mathcal{C}(N, \mathcal{B})=\operatorname{span}\{X_{i_1}^{a_1} X_{i_2}^{a_2} \cdots X_{i_r}^{a_r}\colon i_1,\dots, i_r\in \cO,\ a_1,\dots , a_r\in \cV,\ 1\le r\leq N\}.
\]

It is known that in the finite-dimensional case the cluster algebra depends only on the reference space. In the general case we need to pass to closures to get a similar result.

\begin{proposition}\label{prop:closure-basis-independence}
The operator norm closure of $\cC(N,\cB)$ in  $\cB(\bigwedge^N\cH)$ depends only on the reference space $\mathcal W\subset\cH$ but not on the choice of an orthonormal basis $\cB$.
\end{proposition}

\begin{proof}
In other words, we need to show that given another ordered orthonormal basis $\mathcal{B}'=\{\eta_j'\}_{j \in \mathcal{J}'}$ and a partition $\mathcal{J}' = \mathcal{O}' \sqcup \mathcal{V}' $, with $|\mathcal O'|=N$, such that $\mathcal W=\operatorname{span}\{\eta'_j:j\in\cO'\}$, we have
$$
\overline{\cC(N,\cB')}=\overline{\cC(N,\cB)}
$$
in $\cB(\bigwedge^N\cH)$. By symmetry it suffices to show that $\cC(N,\cB')\subseteq\overline{\cC(N,\cB)}$. For this, in turn, it is enough to prove that for any $\xi\in\mathcal W^\perp$ and $\eta\in\mathcal W$ we have $c^\dagger(\xi)c(\eta)\in\overline{\operatorname{span}\{X^a_i:a\in\cV,\ i\in\cO\}}$. But this follows from the fact that the map
$$
\mathcal W^\perp\times\mathcal W\to\cB(\bigwedge^N\cH),\quad (\xi,\eta)\mapsto c^\dagger(\xi)c(\eta),
$$
is linear in the first variable, antilinear in the second variable, and bounded.
\end{proof}

\subsection{Multi-index notation for excitation operators}\label{subsection: multi-index notation} This subsection is motivated by \cite{RohwedderPhD}, see also \cite{Schneider2009} and \cite{RohwedderSchneider2013ErrorEstimates}. We formulate the constructions in the general framework of an abstract Hilbert space $\cH$.

Given an ordered basis $\mathcal{B}=\{\eta_j\}_{j \in \mathcal{J}}$, an integer $1\le N\le |\mathcal J|$ and a partition $\mathcal{J} = \mathcal{O} \sqcup \mathcal{V} $, with $|\mathcal O|=N$, define
\[\cM:= \{\mu\subseteq \cJ : |\mu\cap\cO|=|\mu\cap\cV| \geq 1\},\]
and $\cM_1 := \cM \cup \{\emptyset\}$. For $\mu \in \cM_1$, we let $r(\mu):=|\mu\cap\cO|$ and refer to it as the \emph{rank} of $\mu$.

It is convenient to think of each $\mu \in \cM$ of rank $r$ as a matrix
\begin{align}\label{eq: def of mu standard form}
\mu=    \begin{pmatrix} a_1 & a_2 & \cdots & a_r \\ i_1 & i_2 & \cdots & i_r \end{pmatrix},
\end{align}
where $a_1<\dots< a_r$ are the elements of $\mu\cap\cV$ and $i_1<\dots< i_r$ are the elements of $\mu\cap\cO$. We define the excitation operator on $\HN$ associated with $\mu$ by
\begin{equation}\label{eq: new form Xmu as product}
X_\mu := X^{a_1}_{i_1} X^{a_2}_{i_2} \cdots X^{a_r}_{i_r}.
\end{equation}
We also set $X_\emptyset := I$, the identity operator in $B(\HN)$. 

We need more notation in order to describe products of excitation operators.
Given $\mu,\nu\in \cM_1$ with $\mu\cap \nu=\emptyset$, we let $\mu\oplus \nu$ be the union $\mu\sqcup \nu$. Note that $r(\mu\oplus \nu)=r(\mu)+r(\nu)$. For $\mu,\nu$ such that $\mu\subseteq \nu$, we let $\nu\ominus \mu$ be the difference $\nu\setminus \mu$. We use the notation $\oplus$ and $\ominus$ in order to stress that these operations are not defined on arbitrary pairs $(\nu,\mu)$.

Since the operators $c^\dagger(\eta_a)$ and $c(\eta_i)$ anticommute for $a\in\cV$ and $i\in\cO$, for any $\mu,\nu\in \cM_1$ with $\mu\cap \nu=\emptyset$ we have
\begin{equation}\label{ new excitation_operator_oplus}
X_\mu X_\nu = \varepsilon(\mu,\nu) X_{\mu\oplus\nu}
\end{equation}
for a uniquely defined $\varepsilon(\mu,\nu)\in\{-1,1\}$. If $\mu\cap\nu\ne\emptyset$, then $X_\mu X_\nu=0$ by Lemma~\ref{lem: new X_i^a^2 = 0}. Hence, if we extend the function $\varepsilon$ to the entire set $\cM_1\times\cM_1$ by letting $\varepsilon(\mu,\nu):=0$ when $\mu\cap\nu\ne\emptyset$, so that $\varepsilon(\mu,\nu) X_{\mu\oplus\nu}$ is interpreted as zero, then \eqref{ new excitation_operator_oplus} will hold for all $\mu,\nu\in\cM_1$.

\smallskip

Our next goal is to show that the excitation operators $X_\mu$ form a basis in $\cC(N,\cB)$.
Recall that we identify $\cO$ with $\{1,\dots,N\}$. Let
$$
\Psi_0:=\eta_1 \wedge \eta_2 \wedge \cdots \wedge \eta_N,
$$
and then let $\Psi_\mu:=X_\mu\Psi_0$ for $\mu\in\cM_1$. Thus, $\Psi_\emptyset=\Psi_0$.

\begin{proposition} \label{prop: new basis in terms of mu}
The set $\{\Psi_\mu: \mu \in \mathcal{M}_1\}$ is an orthonormal basis for $\HN$. Hence the subset $\{\Psi_\mu :\mu \in \mathcal{M}\} $ is an orthonormal basis for the closed subspace $\Psi_0^\perp$ of $\HN$.
\end{proposition}

\begin{proof}
Given a subset $K\subseteq\cJ$ of size $N$, $K=\{k_1<\dots<k_N\}$, put
$$
\eta_K:=\eta_{k_1} \wedge \eta_{k_2} \wedge \cdots \wedge \eta_{k_N}.
$$
By Lemma~\ref{lemma:basis for wedge of n spaces} the vectors $\eta_K$ form an orthonormal basis of $\HN$. We claim that up to signs and a different parametrization this is the basis $\{\Psi_\mu: \mu \in \mathcal{M}_1\}$. Namely, for each $K\subseteq\cJ$, $|K|=N$, let
$$
\mu_K:=(\cV\cap K)\cup(\cO\setminus K).
$$
Then $\mu_K\in\cM_1$ and the map $K\mapsto\mu_K$ is a bijection between the collection of subsets of $\cJ$ of size $N$ and $\cM_1$. By a repeated use of Lemma~\ref{lem: formula single excitation} we have
$$
\Psi_{\mu_K}=X_{\mu_K}\Psi_0=\pm \eta_K.
$$
This proves our claim and finishes the proof of the proposition.
\end{proof}

\begin{corollary}
The set  $\{X_\mu: \mu \in \mathcal{M}_1\}$ is a basis in $\cC_1(N,\cB)$ and hence the set $\{X_\mu :\mu \in \mathcal{M}\} $ is a basis in $\cC(N,\cB)$.
\end{corollary}

\begin{proof}
Identity \eqref{ new excitation_operator_oplus} implies that $\cC_1(N,\cB)$ is spanned by the operators $X_\mu$, $\mu\in\cM_1$. Therefore we only need to show that these operators are linearly independent, but this follows from linear independence of the vectors $\Psi_\mu=X_\mu\Psi_0$.
\end{proof}

\begin{corollary}\label{cor:Theta}
The map $\Theta:\cC_1(N,\cB)\to \HN$, $T\mapsto T\Psi_0$, defines a linear isomorphism of
$\cC_1(N,\cB)$ onto the dense subspace $\operatorname{span}\{\Psi_\mu : \mu \in \mathcal{M}_1\}\subseteq\HN$.
\end{corollary}

\subsection{Norm estimates for cluster operators}

We continue to assume that we are given an ordered orthonormal basis $\mathcal{B}=\{\eta_j\}_{j \in \mathcal{J}}$ for $\cH$, an integer $1\le N\le |\mathcal J|$ and a partition $\mathcal{J} = \mathcal{O} \sqcup \mathcal{V} $ with $|\mathcal O|=N$. Consider the cluster algebra
$$
\mathcal{C} := \mathcal{C}(N, \mathcal{B})=\operatorname{span}\{X_\mu : \mu \in \mathcal{M}\}.
$$
Denote by $\overline{\mathcal{C}}$ its operator norm closure in $\cB(\HN)$. Recall from Proposition~\ref{prop:closure-basis-independence} that~$\overline{\cC}$ depends only on the reference space $\mathcal W=\operatorname{span}\{\eta_i:i\in\cO\}$. We refer to the elements of $\overline{\cC}$ as \emph{cluster operators}. We also consider the closure $\overline{\cC_1}=\overline{\cC}+\mathbb C I$ of $\cC_1:=\cC_1(N,\cB)$.

\smallskip

Following \cite{Schneider2009} and  \cite{RohwedderSchneider2013ErrorEstimates} let us introduce the following notation.
Given $\mu\in \cM_1$, define
\begin{equation}\label{eq:def  M of nu}
\mathcal{M}(\mu):= \{\nu\in \cM_1 \mid \nu \subseteq \mu\}.
\end{equation}
For each $\nu\in\cM(\mu)$ we then have a well-defined element $\mu\ominus \nu$ in $\cM_1$ and  $\mu=\nu \oplus (\mu\ominus \nu)$, see Section~\ref{subsection: multi-index notation}.

\begin{lemma}[{cf.~\cite{Rohwedder2013}*{Lemma~4.4}}]\label{Lemma: C_N}
For every $\mu\in\mathcal{M}_1$ of rank $r=r(\mu)$ we have
$$
|\mathcal{M}(\mu)| =\binom{2r}{r} \le C_N,
$$
where $\displaystyle
C_N:=\binom{2N}{N}\sim\frac{2^{2N}}{\sqrt{\pi N}}.
$
\end{lemma}

\begin{proof}
A set $\nu\in\cM(\mu)$ of rank $l\le r$ is determined by $l$ elements of $\mu\cap\cV$ and $l$ elements of $\mu\cap\cO$. This gives $\binom{r}{l}^2$ possibilities. By summing over all ranks, and using Vandermonde's identity, we get that
$$
|\mathcal{M}(\mu)|=\sum^r_{l=0}\binom{r}{l}^2=\sum^r_{l=0}\binom{r}{l}\binom{r}{r - l}=\binom{2r}{r}.
$$
Since $r\le N$, this gives the result. The asymptotics $C_N\sim\frac{2^{2N}}{\sqrt{\pi N}}$ as $N\to+\infty$ follows from Stirling's formula.
\end{proof}

Assume we are given two operators $T,S\in \mathcal{C}_1$,
\[T = \sum_{\mu\in \cM_1} t_\mu X_\mu\quad \text{and}\quad S=\sum_{\mu\in \cM_1} s_\mu X_\mu, \]
with $(t_\mu)_{\mu\in \cM_1}$ and $(s_\mu)_{\mu \in \cM_1}$ finitely supported. Then by~\eqref{ new excitation_operator_oplus} we have
$$
TS=\sum_{\alpha,\beta\in\cM_1}t_\alpha s_\beta \varepsilon(\alpha,\beta)X_{\alpha\oplus\beta}.
$$
In view of this it is natural to define a \emph{convolution} operation on functions on $\cM_1$ as follows. Given
$\mathbf{t}=(t_\mu)_{\mu\in \cM_1}$ and $\mathbf{s}=(s_\mu)_{\mu \in \cM_1}$, we let
\begin{equation}\label{eq:l2 convolution of sequences}
(\mathbf{t} * \mathbf{s} )_\mu:= \sum_{\alpha,\beta\in\cM_1:\mu=\alpha\oplus\beta} t_\alpha s_\beta\varepsilon(\alpha,\beta) = \sum_{\nu\in \mathcal{M}(\mu)}t_\nu s_{\mu \ominus\nu} \varepsilon(\nu,\mu \ominus\nu)\end{equation}
for $\mu \in \cM_1$. Note that the definition makes sense for arbitrary $\mathbf{t}$ and $\mathbf{s}$, since the sets $\cM(\mu)$ are finite.

\begin{lemma}[{cf.~\cite{Schneider2009}*{Lemma~4.13}}] \label{Lemma: Rohwedders CN esteimates}
If $\mathbf{t},\mathbf{s}\in\ell^2(\cM_1)$, then $\mathbf{t}*\mathbf{s}\in\ell^2(\cM_1)$ and
\begin{equation} \label{equation: first inequality in CN estimate}
\Vert \mathbf{t}*\mathbf{s}\Vert_2 \leq C_N^{1/2}  \Vert\mathbf{t}\Vert_2\,\Vert\mathbf{s}\Vert_2.
\end{equation}
\end{lemma}

\begin{proof}
By Lemma \ref{Lemma: C_N} and the Cauchy--Schwarz inequality, for every $\mu\in\cM_1$ we have
$$
\big| \sum_{\alpha,\beta:\mu=\alpha\oplus\beta} t_\alpha s_\beta\varepsilon(\alpha,\beta)\big|^2\le C_N \sum_{\alpha,\beta:\mu=\alpha\oplus\beta} |t_\alpha|^2 |s_\beta|^2.
$$
Summing up over $\mu\in\cM_1$ we get
\begin{align*}
\Vert \mathbf{t}*\mathbf{s}\Vert_2^2
&\le C_N \sum_{\mu\in\cM_1}\sum_{\alpha,\beta:\mu=\alpha\oplus\beta} |t_\alpha|^2 |s_\beta|^2\\
&\le C_N \sum_{\alpha,\beta\in\cM_1} |t_\alpha|^2 |s_\beta|^2\\
&= C_N  \Vert\mathbf{t}\Vert_2^2\,\Vert\mathbf{s}\Vert_2^2,
\end{align*}
which proves the lemma.
 \end{proof}

This translates into the following estimate for operators in $\cC_1$.

\begin{proposition}\label{prop:cluster-norm}
For every $T=\sum_{\mu\in\cM_1}t_\mu X_\mu\in\cC_1$, we have $\|T\|\le C_N^{1/2}\|\mathbf{t}\|_2$.
\end{proposition}

\begin{proof}
We can identify $\HN$ with $\ell^2(\cM_1)$ via the unitary map $\ell^2(\cM_1)\to\HN$, $\mathbf{s}\mapsto\sum_\mu s_\mu\Psi_\mu=\sum_\mu s_\mu X_\mu\Psi_0$. By the definition of the convolution, the operator $T$ under this identification becomes the operator $\mathbf{s}\mapsto\mathbf{t}*\mathbf{s}$ on $\ell^2(\cM_1)$. By Lemma~\ref{Lemma: Rohwedders CN esteimates} the norm of this operator is not larger than $C_N^{1/2}  \Vert\mathbf{t}\Vert_2$.
\end{proof}

\begin{remark}
The same considerations show that if the support of $\mathbf{t}$ consists of elements $\mu$ of rank at most~$r$, then for $T=\sum_{\mu\in\cM_1}t_\mu X_\mu$ we have
\[
\|T\|\le\Bigg(\sum_{l=0}^r \binom{N}{l}^2\Bigg)^{1/2}\|\mathbf{t}\|_2.
\]

\end{remark}

\subsection{The cluster algebra as a Hilbert space}
We continue to work in the setting of the previous subsection and are now ready to prove the following important strengthening of Corollary~\ref{cor:Theta}.

\begin{theorem} \label{thm:Theta}
The map $\Theta\colon\overline{\cC_1}\to\HN$, $T\mapsto T\Psi_0$, is an isomorphism of Banach spaces and by restriction it gives an isomorphism $\overline{\cC}\cong\Psi_0^\perp$. Moreover, we have
$$
\|\Theta\|=1\quad\text{and}\quad\|\Theta^{-1}\|\le C_N^{1/2}.
$$
\end{theorem}

\begin{proof}
As $\|\Psi_0\|=1$, the map $\Theta$ satisfies $\|\Theta\|\leq 1$. Since $\|X_\mu\Psi_0\|=\|\Psi_\mu\|=1$ for any $\mu\in\cM_1$, we in fact have $\|\Theta\|=1$. Note that the same is true for $\Theta|_{\overline{\cC}}$ unless $\dim \cH=N$, in which case $\cC=0$.

Since the image of $\Theta$ is dense in $\HN$ and the image of $\Theta|_{\overline{\cC}}$ is dense in $\Psi_0^\perp$, in order to finish the proof it remains to show that $\|\Theta(T)\|\ge C_N^{-1/2}\|T\|$ for all $T\in \overline{\cC_1}$, since this implies that $\Theta$ is injective, its image is closed and $\|\Theta^{-1}\|\le C_N^{1/2}$ by the bounded inverse theorem. By Proposition~\ref{prop:cluster-norm} this is true for all $T=\sum_{\mu\in\cM_1}t_\mu X_\mu\in\cC_1$, since for such $T$ we have $\|\Theta(T)\|=\|\sum_\mu t_\mu\Psi_\mu\|=\|\mathbf{t}\|_2$. By density the same is then true for
all $T\in \overline{\cC_1}$.
\end{proof}

Since the isomorphism $\Theta$ maps $\{X_\mu\}_{\mu\in\cM_1}$ onto the orthonormal basis $\{\Psi_\mu\}_{\mu\in\cM_1}$, we conclude that every operator $T\in\overline{\cC_1}$ decomposes in a unique way as a convergent series
$$
T=\sum_{\mu\in\cM_1}t_\mu X_\mu,\quad\text{with}\quad \mathbf{t}=(t_\mu)_{\mu\in\cM_1}\in\ell^2(\cM_1).
$$
The inverse $\Theta^{-1}$ maps $\Phi=\sum_{\mu\in\cM_1}t_\mu \Psi_\mu\in\HN$ into
\begin{equation}\label{eq: S_Psi}
C_\Phi:=\Theta^{-1}(\Phi)=\sum_{\mu\in\cM_1}t_\mu X_\mu\in \overline{\mathcal{C}_1}.
\end{equation}
To put it differently, $C_\Phi$ is the unique operator in $\overline{\cC_1}$ such that $C_\Phi\Psi_0=\Phi$. By the above theorem we have
\begin{equation}\label{eq: upper and lower inequalities for cluster on X}
\|\Phi\|_{\cH, N}\le\|C_\Phi\|\le C_N^{1/2}\|\Phi\|_{\cH,N}.
\end{equation}

\begin{remark}\label{rem:Theta-basis-dependence}
While the algebra $\overline{\cC_1}$ depends only on the reference space $\cW\subseteq\cH$, the isomorphism $\Theta$ and hence the operators $C_\Phi$ do depend on the choice of a basis, but only marginally. Namely, the space $\bigwedge^N\cW$ is one-dimensional, so a different choice of a basis (with the same reference space) changes $\Psi_0$ by a phase factor and then $\Theta$ also gets multiplied by a phase factor.
\end{remark}

For the purpose of carrying out our error estimate analysis, we  write down explicitly a consequence of Theorem~\ref{thm:Theta} that provides a generalization of \cite{Rohwedder2013}*{Theorem 4.1 and the discussion on page 432}.
\begin{corollary} \label{cor: closed cluster algebra isomorphic to Psi perp}
 For every $\Psi \in \HN$ such that $\innerprod{\Psi}{\Psi_0}_{\cH,N} = 1$, there is a unique $C \in \overline{\mathcal{C}}$
 such that
    \begin{align*}
        \Psi = (I + C)\Psi_0.
    \end{align*}
\end{corollary}

\begin{proof}
Since $\HN = \mathbb{C}\Psi_0\oplus\Psi_0^\perp$, we can write any element fulfilling the above normalization property as $\Psi = \Psi_0 + \Psi^*$, with $\Psi^* \in \Psi_0^\perp$. Then $C=C_{\Psi^*}$.
\end{proof}

Although we defined $\overline{\cC_1}$ using the operator norm, in the coupled cluster theory the primary norm on this algebra is considered to be the one coming from the inner product on $\HN$. In other words, we use the isomorphism $\Theta$ to define an inner product on $\overline{\cC_1}$ by
\begin{align}
    \innerprod{T_1}{T_2}_\mathcal{C} := \innerprod{\Theta(T_1)}{\Theta(T_2)}_{\cH,N}=\innerprod{T_1\Psi_0}{T_2\Psi_0}_{\cH,N}. \label{eq: cluster Hilbert space inner product}
\end{align}
Then $\overline{\cC_1}$ becomes a Hilbert space with an orthonormal basis $\{X_\mu\}_{\mu\in\cM_1}$. We denote by $\norm{\cdot}_\mathcal{C}$ the corresponding norm on $\overline{\cC_1}$. It is equivalent to the operator norm: by Theorem~\ref{thm:Theta} we have
$$
\|T\|_{\cC}\le\|T\|\le C_N^{1/2}\|T\|_{\cC}\quad\text{for all}\quad T\in\overline{\cC_1}.
$$

\section{One-body operators and perturbed Hamiltonians} \label{sec: 5}
In later sections, we will study operators acting in $\HN$ based on so-called \emph{single-particle Hamiltonians}, which are operators $\hat H$ acting in $\cH$. Our technique will be to construct bases for $\HN$ by means of a spectral perturbation of $\hat H$.  We will also construct the one-body operator associated to $\hat H$. We stress that the content of this section does not need the input of a reference subspace inside $\cH$. The constructions and results of this section may be of independent interest.

\subsection{One-body operators}\label{subsection:one body operator}
Let $\cH$ be a Hilbert space with inner product $\innerprodH{\cdot}{\cdot}$. Let $\hat{H}: D(\hat{H})\subset \cH \to \cH$ be a lower semibounded self-adjoint operator, the  \emph{single-particle Hamiltonian} in physical applications. By adding a positive scalar operator to $\hat H$ we  may assume without loss of generality that the operator $\hat{H}$ is positive, see Remark \ref{remark:operator-extension} for a discussion around this assumption.

Let us derive the \emph{one-body operator} associated with $\hat H$, a construction which is reminiscent of the second quantization of $\hat H$.
For an integer $N\geq 1$ let $\bigotimes^N_{\mathrm{alg}}D(\hat H)$ denote the algebraic tensor product of $N$ copies of the space $D(\hat H)$.

\begin{lemma}\label{Lemma: domain of dot H_N contains a dense set of analytic vectors}
The operator $\dot H_N: \bigotimes^N_\mathrm{alg}D(\hat H)\rightarrow \cH^{\otimes N}$ given by
\begin{equation} \label{eq: amplification dot H_N}
\dot H_N(\xi_1\otimes\dots\otimes\xi_N)=\sum_{i = 1}^N \xi_1\otimes \cdots \otimes {\hat{H}}\xi_i \otimes \cdots \otimes \xi_N,
\end{equation}
is positive, densely defined, with a dense set of analytic vectors in its domain.
\end{lemma}

\begin{proof}
It is clear that $\dot H_N$ is positive and densely defined, since $\hat H$ is so.

Recall that $\xi$ is an \emph{analytic vector} for $\hat H$ if $\xi\in\bigcap_{n\ge0}D(\hat H^n)$ and the series
    \begin{align}
        \sum_{k = 0}^\infty \frac{\normH{\hat H^k \xi} t^k}{k!} \label{eq: series expansion analytic vectors}
    \end{align}
has a positive radius of convergence. Since $\hat H$ is self-adjoint, it is known that it admits a dense subspace of analytic vectors in its domain. Let us briefly recall a possible argument here.

By the spectral theorem for unbounded self-adjoint operators, there exists a unique projection-valued measure $P(\lambda)$ such that
\begin{align*}
    \hat{H} = \int_0^\infty \lambda\, \mathrm{d}P(\lambda).
\end{align*}
Consider the subspaces $\cH_{[0,k]} := P([0,k])\cH\subseteq\cH$. The operator $\hat H$ is bounded by the constant $k \in \N$ on $\cH_{[0,k]}$, and in particular the series in \eqref{eq: series expansion analytic vectors} converges for any $\xi$ in the dense subspace $\bigcup_{k \in \N} \cH_{[0,k]}\subseteq\cH$ and all $t > 0$. Write $e^{t\hat H}\xi$ for $\sum_{k = 0}^\infty \frac{t^k}{k!}\hat H^k\xi$.

Now, if $\xi_1,\dots,\xi_N$ are analytic vectors for $\hat H$, then $\xi_1\otimes\dots\otimes\xi_N$ is an analytic vector for $\dot H_N$ and
\begin{align*}
        e^{t\dot H_N}(\xi_{1}\otimes \cdots \otimes \xi_{N}) = e^{t\hat H}\xi_{1}\otimes \cdots \otimes e^{t\hat H}\xi_{N}.
\end{align*}
This proves the lemma.
\end{proof}

It follows by Nelson's analytic vector theorem, see, e.g., \cite{Reed-Simon2}*{Theorem X.39},
that $\dot H_N$ is essentially self-adjoint, meaning that it is symmetric and its closure is self-adjoint. 
The closure of $\dot H_N$  commutes with the projection $P_N^-: \cH^{\otimes N} \to \HN$ defined by \eqref{eq: projection P_n^- onto HN}. By restricting the closure of $\dot H_N$ to $\HN$ we get an operator $d\Gamma_N(\hat H)$ which we call the \emph{one-body operator associated with $\hat H$}.
Equivalently, $d\Gamma_N(\hat H)$ is the closure of the operator
\begin{equation}\label{eq: def one body operator}
\bigwedge^N_{\mathrm{alg}}D(\hat H)\to\HN,\quad
\xi_1\wedge\dots\wedge\xi_N\mapsto\sum_{i = 1}^N \xi_1\wedge \cdots \wedge {\hat{H}}\xi_i \wedge\cdots \wedge \xi_N.
\end{equation}
We denote by $\cY$ the form domain ${Q}(d\Gamma_N(\hat H))\subset\HN$ determined by an application of Theorem~\ref{theorem: representation theorem semibouned sesq forms revised} to the lower semibounded, self-adjoint operator $d\Gamma_N(\hat{H})$ acting in $\bigwedge^N\cH$. We record for later use the fact that with $\cX:= \bigwedge^N\cH$ we have obtained a Gelfand triple
\begin{equation}\label{eq:Gelfand triple N space}
\cY\subset\cX\subset \cY^\times.
\end{equation}
We let $M_N$ denote the constant corresponding to the inequality \eqref{eq:continuous-embedding-norm}. Let us also record the following property.

\begin{lemma}\label{lem:second-q-density}
Assume $\cV$ is a dense subspace of the Hilbert space $Q(\hat H)$. Then the space $\bigwedge^N_{\mathrm{alg}}\cV$ is dense in $\cY$.
\end{lemma}

\begin{proof}
Observe that by definition, for all $\xi_1,\dots,\xi_N,\zeta_1,\dots,\zeta_N\in D(\hat H)$, we have
\begin{multline*}
\langle \xi_1\wedge\dots\wedge\xi_N,d\Gamma_N(\hat{H})(\zeta_1\wedge\dots\wedge\zeta_N)\rangle_\cX\\=\sum^N_{i=1}\sum_{\sigma\in S_N}(-1)^{|\sigma|}
\langle \xi_1,\zeta_{\sigma(1)}\rangle_\cH\dots \langle \hat H^{1/2}\xi_i,\hat H^{1/2}\zeta_{\sigma(i)}\rangle_\cH\dots \langle \xi_N,\zeta_{\sigma(N)}\rangle_\cH.
\end{multline*}
Since we may assume that $Q(\hat H)$ is the completion of $D(\hat H)$ with respect to the norm $\|\xi\|_{Q(\hat H)}=\langle\xi,(I+\hat H)\xi\rangle_\cH^{1/2}$ and similarly for $\cY=Q(d\Gamma_N(\hat{H}))$, we see that if we are given Cauchy sequences $(\xi^{(n)}_1)^\infty_{n=1}$, $\dots$,  $(\xi^{(n)}_N)^\infty_{n=1}$ in $D(\hat H)$ with respect to the norm $\|\cdot\|_{Q(\hat H)}$, equivalently, the sequences $(\xi^{(n)}_i)_n$ and $(\hat H^{1/2}\xi^{(n)}_i)_n$ are Cauchy in $\cH$, then $(\xi^{(n)}_1\wedge\dots\wedge\xi^{(n)}_N)^\infty_{n=1}$ is a Cauchy sequence in~$\cY$. It follows that $\bigwedge^N_{\mathrm{alg}}\cV$ is contained in $\cY$ and its closure contains  $\bigwedge^N_{\mathrm{alg}}Q(\hat H)$. Since the space $\bigwedge^N_{\mathrm{alg}}Q(\hat H)$ contains $\bigwedge^N_{\mathrm{alg}}D(\hat H)$, which is an operator core, hence a form core, for $d\Gamma_N(\hat{H})$, it follows then that $\bigwedge^N_{\mathrm{alg}}\cV$ is dense in $\cY$.
\end{proof}

\subsection{Spectral perturbations} \label{subsec: perturbed Hamiltonian}

In this subsection we explain a technique of spectral perturbations of Hamiltonians $\hat H$ that allows us to reduce some proofs to the case of purely point spectrum, that is, when there is an orthonormal basis consisting of eigenvectors of~$\hat H$. This enables us to greatly simplify important results from \cite{Rohwedder2013} in a more abstract and generalized setting, with further applications.

\smallskip

Let us first recall the definition of a direct sum of self-adjoint operators. It can be given for unbounded operators, but we will need it only when each summand is bounded.

Assume we are given Hilbert spaces $\cH_i$ ($i\in\mathcal I$) and bounded self-adjoint operators $A_i\in\cB(\cH_i)$. The direct sum $A=\bigoplus_{i\in\mathcal I}A_i$ is defined as an operator on $\bigoplus_{i\in\mathcal I}\cH_i$ with domain of definition
$$
D(A):=\{\xi=\sum_{i\in\mathcal I}\xi_i\in\bigoplus_i\cH_i: \sum_{i\in\mathcal I}\|A_i\xi_i\|^2<\infty\}.
$$
For $\xi=\sum_{i\in\mathcal I}\xi_i\in D(A)$, we define
$$
A\xi:=\sum_{i\in\mathcal I}A_i\xi_i.
$$
This operator is self-adjoint, see \cite{Reed-Simon4}*{Theorem XIII.85}. It is positive if $A_i\ge0$ for all $i$.

\begin{proposition}\label{prop:perturbation}
Assume $A$ is a positive self-adjoint operator on a Hilbert space $\cH$. Assume we are given $\varepsilon>0$ and an orthogonal decomposition $\cH=\bigoplus_{i\in\mathcal I}\cH_i$ such that for each $i\in\mathcal I$ the space~$\cH_i$ is an $A$-invariant subspace of $D(A)$ and $a_iI\le A|_{\cH_i}\le (a_i+\varepsilon)I$ for some numbers $a_i\ge0$. Consider the operator $A':=\bigoplus_{i\in\mathcal I}a_iI$ on $\bigoplus_{i\in\mathcal I}\cH_i$. Then $D(A')=D(A)$ and $A'\le A\le A'+\varepsilon I$.
\end{proposition}

\begin{proof}
Put $A_i:=A|_{\cH_i}$. Let us observe first of all that $A=\bigoplus_{i\in\mathcal I}A_i$. Indeed, the  operators $A$ and $\bigoplus_{i}A_i$ agree on the algebraic direct sum $\bigoplus_{i}^\mathrm{alg} \cH_i$. This sum is a dense subspace of analytic vectors for both operators and therefore it is their common core, that is, both operators are closures of their restrictions to this subspace. Hence $A=\bigoplus_{i\in\mathcal I}A_i$.

It follows that $D(A)=D(\bigoplus_{i\in\mathcal I}A_i)$ consists of the vectors $\xi=\sum_i\xi_i\in\bigoplus_i\cH_i$ such that $\sum_i\|A_i\xi_i\|^2<\infty$, while $D(A')$ consists of $\xi=\sum_i\xi_i\in\bigoplus_i\cH_i$ such that $\sum_ia_i^2\|\xi_i\|^2<\infty$. These conditions are equivalent, since the assumption $a_iI\le A_i\le(a_i+\varepsilon)I$ implies that
$$
a_i^2\|\zeta\|^2\le\|A_i\zeta\|^2\le(a_i+\varepsilon)^2\|\zeta\|^2\le 2a_i^2\|\zeta\|^2+2\varepsilon^2\|\zeta\|^2
$$
for all $\zeta\in\cH_i$. Thus, $D(A')=D(A)$. The same assumption $a_iI\le A_i\le(a_i+\varepsilon)I$ implies then that $A'\le A\le A'+\varepsilon I$, since if $\xi=\sum_i\xi_i\in\bigoplus\cH_i$ lies in $D(A)$, then $\langle A\xi,\xi\rangle=\sum_i\langle A_i\xi_i,\xi_i\rangle$ and similarly for $A'$.
\end{proof}

\begin{corollary}\label{cor:perturbation}
In the setting of the proposition, let $\cY\subset\cH$ be the form domain of $A$. Then the form domain of $A'$ coincides with $\cY$.
\end{corollary}

\begin{proof}
The form domain $\cY$ of $A$ can be obtained by completing $D(A)$ with respect to the norm
$\|\xi\|_{\cY}:=\langle \xi,(I+A)\xi\rangle^{1/2}$ and in the same way the form domain of $A'$ can be obtained by completing~$D(A')$ with respect to the norm $\|\xi\|'_{\cY}:=\langle \xi,(I+A')\xi\rangle^{1/2}$. Since $D(A)=D(A')$ and
$$
I+A'\le I+A\le I+A'+\varepsilon I\le(1+\varepsilon)(I+A'),
$$
we see that
\begin{equation}\label{eq:perturbed-norm}
\|\xi\|'_\cY\le\|\xi\|_\cY\le(1+\varepsilon)^{1/2}\|\xi\|'_{\cY}
\end{equation}
holds for all $\xi\in D(A)$. It follows that the completions of $D(A)$ with respect to the two norms coincide and \eqref{eq:perturbed-norm} holds for all $\xi\in\cY$.
\end{proof}

Consider now a positive self-adjoint operator $\hat{H}$ in $\cH$ with domain of definition $D(\hat H)$. Let $P$ be the corresponding spectral measure on $[0,+\infty)$, so that we have a decomposition
\begin{equation*}\label{eq: spectral decomp of H}
    \hat{H} = \int_0^\infty \lambda\, \mathrm{d}P(\lambda).
\end{equation*}
Let $\varepsilon > 0$. Divide $[0,+\infty)$ into countably many disjoint intervals $[a_n,b_n)$ ($n\in\mathbb N$) with $b_n-a_n<\varepsilon$. Consider the corresponding spectral projections $P_n = P([a_n,b_n))$ and let $\cH_n:=P_n\cH$. Then the conditions of Proposition~\ref{prop:perturbation} are satisfied for $A=\hat H$. Hence, in particular, the operator
$$
\hat H_\varepsilon:=\bigoplus_{n\ge1} a_nI\quad\text{on}\quad\bigoplus_{n\ge1}\cH_n=\cH
$$
has the same domain of definition as $\hat H$. Note that by construction we have $\ker\hat H\subset\ker\hat H_\varepsilon$, since we must have $a_n=0$ for some $n$ and then $\ker\hat H\subset\cH_n$.

Consider the corresponding operators $d\Gamma_N(\hat H)$ and $d\Gamma_N(\hat H_\varepsilon)$. The operator $d\Gamma_N(\hat H_\varepsilon)$ is obtained from $d\Gamma_N(\hat H)$ by the procedure described in Proposition~\ref{prop:perturbation} for a particular decomposition of $\HN$.  Namely, consider the set $\mathcal I$ of $N$-tuples of natural numbers $\mathbf i=(i_1,\dots,i_N)$ such that $i_1\le\dots\le i_N$. For each $\mathbf i\in\mathcal I$ denote by $\cH_{i_1}\bigwedge\dots\bigwedge\cH_{i_N}\subseteq\HN$ the closure of the linear span of vectors of the form $\xi_1\wedge\dots\wedge\xi_N$ with $\xi_k\in\cH_{i_k}$. Then
\begin{equation}\label{eq:wedge-decomposition}
\HN=\bigoplus_{\mathbf i\in\mathcal I}\cH_{i_1}\bigwedge\dots\bigwedge\cH_{i_N}.
\end{equation}
Each space $\cH_{i_1}\bigwedge\dots\bigwedge\cH_{i_N}$ is invariant under $d\Gamma_N(\hat H)$ and $d\Gamma_N(\hat H_\varepsilon)$. The operator $d\Gamma_N(\hat H_\varepsilon)$ acts on it as multiplication by the scalar
$$
a_{\mathbf i}:=a_{i_1}+\dots+a_{i_N}.
$$
Since $\hat H_\varepsilon\le\hat H\le\hat H_\varepsilon+\varepsilon I$, on every space $\cH_{i_1}\bigwedge\dots\bigwedge\cH_{i_N}$ we have
$$
a_{\mathbf i}I= d\Gamma_N(\hat H_\varepsilon)\le d\Gamma_N(\hat H)\le d\Gamma_N(\hat H_\varepsilon)+d\Gamma_N(\varepsilon I)=(a_{\mathbf i}+N\varepsilon) I.
$$
It follows that $d\Gamma_N(\hat H_\varepsilon)$ is defined by $d\Gamma_N(\hat H)$ using the decomposition~\eqref{eq:wedge-decomposition} and the numbers~$a_{\mathbf i}$, but with $\varepsilon$ replaced by $N\varepsilon$.

Therefore applying Corollary~\ref{cor:perturbation} to $A=d\Gamma_N(\hat H)$ we conclude that the form domain of~$d\Gamma_N(\hat H_\varepsilon)$ coincides with the form domain~$\cY$ of~$d\Gamma_N(\hat H)$ and the corresponding norm $\|\cdot\|_{\cY,\varepsilon}$ on $\cY$, defined as in the proof of that corollary, satisfies
\begin{equation}\label{eq: perturbed norms by epsilon squeeze the Y norm}
\|\Phi\|_{\cY,\varepsilon}\le\|\Phi\|_\cY\le(1+N\varepsilon)^{1/2}\|\Phi\|_{\cY,\varepsilon}.
\end{equation}
In the next section we will employ these inequalities as $\varepsilon \to 0$ to show that, under suitable conditions, the boundedness of cluster operators passes to the form domain of a one-body operator. 

\section{Cluster algebras of continuous subspaces}
\label{sec:clusteralgebra3}
In this section we continue to assume that $\hat{H}: \cH\supset D(\hat{H}) \to \cH$ is a positive  self-adjoint operator, and we apply the findings of previous sections to study cluster algebras associated with the form domain $\cY \subset \HN$ given by the one-body operator $d\Gamma_N(\hat H)$ characterized  by~\eqref{eq: def one body operator}. We assume that the norm on $\cY$ satisfies
$$
\|\xi\|_\cY=\langle\xi,(I+d\Gamma_N(\hat H))\xi\rangle_{\cH,N}^{1/2}
$$
for $\xi\in D(d\Gamma_N(\hat H))$.

Assume that $\cW$ is a reference space inside $\cH$ and fix $\Psi_0=\bigwedge_{i=1}^N \eta_i$ for some choice of an orthonormal (with respect to the inner product on $\cH$) basis $\{\eta_i\}_{1\leq i\leq N}$ of $\mathcal{W}$. We shall assume that $\cW\subset D(\hat{H})$. Then $\Psi_0\in \cY$.

\subsection{Norm estimates for cluster operators acting on \texorpdfstring{$\cY$}{cY}}
Recall the cluster operators~$C_\Psi$ defined by~\eqref{eq: S_Psi}. These are bounded operators on $\HN$. However, since the norm on $\cY$ dominates the norm on $\HN$ according to \eqref{eq:Gelfand triple N space}, we need new estimates in order to understand when these operators are bounded on $\cY$.

\begin{theorem} \label{Theorem: Psi in VN iff S_Psi bounded operator on VN}
For every $\Psi\in\cY$, the space $\cY\subset\HN$ is invariant under $C_\Psi$ and
\begin{equation}\label{eq:continuity-estimate}
\norm{C_\Psi\Phi}_\cY \leq D\norm{\Psi}_\cY\norm{\Phi}_\cY\quad \text{for all}\quad \Phi\in\cY,
\end{equation}
where $D:=(1+2N\|\hat HP\|)^{3/2}C_N^{1/2}$, $P\colon\cH\to\cW$ is the orthogonal projection and $C_N=\binom{2N}{N}$. Therefore
$$
\|\Psi_0\|_\cY^{-1}\Vert \Psi\Vert_\cY\le\|C_\Psi|_\cY\|_\cY\le  D\norm{\Psi}_\cY.
$$
\end{theorem}

\begin{proof}
Let us first prove the theorem under the additional assumptions that $\cW\subseteq\ker\hat H$ and $\hat H$ has purely point spectrum. Since $\overline{\cC_1}$ depends only on the reference space by Proposition~\ref{prop:closure-basis-independence}, without loss of generality we may assume that our fixed basis $\cB$ consists of eigenvectors of $\hat H$, that is, in addition to $\hat H\eta_i=0$ for $i\in\cO$ we have that $\hat H\eta_i=\lambda_i\eta_i$ for $i\in\cV$ and some $\lambda_i\ge0$. Then $\Psi_\mu$ ($\mu\in\cM_1$) are eigenvectors of $I+d\Gamma_N(\hat H)$ with eigenvalues
$$
\Lambda_\mu:=1+\sum_{i\in\mu\cap\cV}\lambda_i.
$$
Note that if $\alpha,\beta\in\cM_1$ satisfy $\alpha\cap\beta=\emptyset$, then
\begin{equation}\label{eq:Lambda-inequalities}
\Lambda_{\alpha\oplus\beta}\le\Lambda_\alpha\Lambda_\beta\quad\text{and}\quad \Lambda_\alpha\le\Lambda_{\alpha\oplus\beta}.
\end{equation}

Write $\Psi=\sum_\mu t_\mu\Psi_\mu$, with $\mathbf{t}=(t_\mu)_\mu\in\ell^2(\cM_1)$. Let $T:=C_\Psi=\sum_\mu t_\mu X_\mu$. As we used in the proof of Proposition~\ref{prop:cluster-norm}, we can identify $\HN$ with $\ell^2(\cM_1)$ and under this identification $T$ becomes the operator of convolution with $\mathbf{t}$. Moreover, then $\cY$ becomes the subspace of vectors $\mathbf s\in\ell^2(\cM_1)$ such that $\|\Lambda^{1/2}\mathbf s\|_2<\infty$, where $\Lambda$ is the (positive) operator of multiplication by $(\Lambda_\mu)_\mu$, $(\Lambda\mathbf s)_\mu:=\Lambda_\mu s_\mu$. For $\mathbf s\in\cY$ we then have $\|\mathbf s\|_{\cY}=\|\Lambda^{1/2}\mathbf s\|_2$.

By the first inequality in~\eqref{eq:Lambda-inequalities}, for any $\mu\in\cM_1$ we have
$$
\big|\Lambda_\mu^{1/2} \sum_{\alpha,\beta:\mu=\alpha\oplus\beta} t_\alpha s_\beta\varepsilon(\alpha,\beta)\big|
\le \sum_{\alpha,\beta:\mu=\alpha\oplus\beta}|\Lambda_\alpha^{1/2} t_\alpha|\,|\Lambda_\beta^{1/2} s_\beta|,
$$
which together with Lemma~\ref{Lemma: C_N} and the Cauchy--Schwarz inequality gives, as in the proof of Lemma~\ref{Lemma: Rohwedders CN esteimates}, that
$$
\big|\Lambda^{1/2}_\mu \sum_{\alpha,\beta:\mu=\alpha\oplus\beta} t_\alpha s_\beta\varepsilon(\alpha,\beta)\big|^2
\le C_N\sum_{\alpha,\beta:\mu=\alpha\oplus\beta}|\Lambda_\alpha^{1/2} t_\alpha|^2\,|\Lambda_\beta^{1/2} s_\beta|^2.
$$
Summing up over all $\mu\in\cM_1$ we get that
\begin{equation}\label{eq:Lambda-convoltuion-estimate}
\|\Lambda^{1/2}(\mathbf t*\mathbf s)\|_2^2\le C_N \|\Lambda^{1/2}\mathbf t\|^2_2\,\|\Lambda^{1/2}\mathbf s\|_2^2.
\end{equation}
This means that $T$ leaves $\cY$ invariant and $\|T\mathbf s\|_\cY\le C_N^{1/2}\|\mathbf t\|_\cY\|\mathbf s\|_\cY$, that is, $\|C_\Psi\Phi\|_\cY\le C_N^{1/2}\|\Psi\|_\cY\|\Phi\|_\cY$.

\smallskip

Let us next not make any assumptions on the spectrum of $\hat H$, but retain the assumption $\cW\subseteq\ker\hat H$. As was shown in Section~\ref{subsec: perturbed Hamiltonian}, we can then consider perturbations $\hat H_\varepsilon\ge0$ of $\hat H$ for $\varepsilon>0$ such that each $\hat H_\varepsilon$ has purely point spectrum, $\cW\subseteq\ker\hat H_\varepsilon$, the form domain of $d\Gamma_N(\hat H_\varepsilon)$ is still the space $\cY$ and the new norm $\|\cdot\|_{\cY,\varepsilon}$ on $\cY$ satisfies $\|\Phi\|_{\cY,\varepsilon}\to\|\Phi\|_{\cY}$ as $\varepsilon\to0$ due to the inequalities in \eqref{eq: perturbed norms by epsilon squeeze the Y norm}. By the first part of the proof we conclude that $\cY$ is invariant under~$C_\Psi$ and $\|C_\Psi\Phi\|_{\cY,\varepsilon}\le C_N^{1/2}\|\Psi\|_{\cY,\varepsilon}\|\Phi\|_{\cY,\varepsilon}$ for all $\Phi\in\cY$ and $\varepsilon>0$. Letting $\varepsilon\to0$ we get that $\|C_\Psi\Phi\|_\cY\le C_N^{1/2}\|\Psi\|_\cY\|\Phi\|_\cY$.

\smallskip

Finally, consider the general case. Define a new operator with kernel containing $\cW$ by
$$
\hat H_0:=(I-P)\hat H(I-P).
$$
It has the same domain of definition as $\hat H$. For $\xi$ in this common domain, we have
$$
|\langle\hat H\xi,\xi\rangle-\langle\hat H_0\xi,\xi\rangle|=|\langle\hat HP\xi,\xi\rangle+\langle P\hat H(I-P)\xi,\xi\rangle|\le2\|\hat HP\|\langle\xi,\xi\rangle.
$$
This implies that
$$
I+d\Gamma_N(\hat H)\le I+d\Gamma_N(\hat H_0)+2N\|\hat HP\|I\le B(I+d\Gamma_N(\hat H_0)),
$$
where $B:=1+2N\|\hat HP\|$, and similarly $I+d\Gamma_N(\hat H_0)\le B(I+d\Gamma_N(\hat H))$. It follows that the form domain for $d\Gamma_N(\hat H_0)$ coincides with $\cY$ and the corresponding norm $\|\cdot\|_{\cY,0}$ satisfies
$$
B^{-1/2}\|\Phi\|_{\cY,0}\le\|\Phi\|_{\cY}\le B^{1/2}\|\Phi\|_{\cY,0}.
$$
Since the theorem is proved for $\hat H_0$, the space $\cY$ is invariant under $C_\Psi$ and $\|C_\Psi\Phi\|_{\cY,0}\le C_N^{1/2}\|\Psi\|_{\cY,0}\|\Phi\|_{\cY,0}$ for all $\Phi\in\cY$. Hence $\|C_\Psi\Phi\|_{\cY}\le B^{3/2}C_N^{1/2}\|\Psi\|_{\cY}\|\Phi\|_{\cY}$.

Finally, the inequality $\|\Psi_0\|_\cY^{-1}\Vert \Psi\Vert_\cY\le\|C_\Psi|_\cY\|_\cY$ follows from $C_\Psi\Psi_0=\Psi$.
\end{proof}

\begin{corollary}\label{corollary:cluster-norm-equivalence}
The space $\cT_1:=\{C_\Psi:\Psi\in\cY\}$ is a dense subalgebra of the cluster algebra $\overline{\cC_1}\subset\cB(\HN)$. Viewed as a subalgebra of $\cB(\cY)$ under the map $T\mapsto T|_\cY$, it is closed in the operator norm on $\cB(\cY)$, and the map $\cT_1\to\cY$, $T\mapsto T\Psi_0$, is an isomorphism of Banach spaces.
\end{corollary}

\begin{proof}
Given $\Psi_1,\Psi_2\in\cY$, by Theorem~\ref{thm:Theta} we have $C_{\Psi_1} C_{\Psi_2}=C_\Psi$ for a uniquely defined $\Psi\in\HN$, namely, $\Psi=C_{\Psi_1} C_{\Psi_2}\Psi_0=C_{\Psi_1}\Psi_2$. Since $\cY$ is invariant under $C_{\Psi_1}$ by Theorem~\ref{Theorem: Psi in VN iff S_Psi bounded operator on VN}, it follows that $\Psi\in\cY$, so $C_{\Psi_1} C_{\Psi_2}\in\cT_1$. Therefore $\cT_1$ is an algebra. This algebra is dense in $\overline{\cC_1}\subset\cB(\HN)$ by Theorem~\ref{thm:Theta} and density of $\cY$ in $\HN$. The same theorem implies that the map $\cT_1\to\cY$, $T\mapsto T\Psi_0$, is a linear isomorphism, with the inverse given by $\Psi\mapsto C_\Psi$. This isomorphism  and its inverse are bounded with respect to the operator norm on $\cB(\cY)$ and the norm $\|\cdot\|_\cY$ on $\cY$ by Theorem~\ref{Theorem: Psi in VN iff S_Psi bounded operator on VN}. Since $\cY$ is complete, it follows that $\cT_1$ is complete as well, hence it is closed in $\cB(\cY)$.
\end{proof}

\begin{definition}\label{def:cluster algebra associated with a form domain}
We call
$$
\cT:=\{C_\Psi:\Psi\in\cY,\ \langle\Psi,\Psi_0\rangle_{\cH,N}=0\}
$$
the \emph{cluster algebra associated with the form domain $\cY$}.
\end{definition}

Notice that we can equivalently write $\cT=\cT_1\cap\overline{\cC}$, which makes it clear that $\cT$ is indeed an algebra.

\begin{remark}
A cluster operator $T \in \cT$ is said to have \emph{rank at most $r$} if it is a sum of excitation operators with rank at most $r$, i.e., with the notation of \eqref{eq: S_Psi}, it is of the form
\begin{equation*}
    T = \sum_{\mu \in \mathcal{M}_1}t_\mu X_\mu, \quad t_\mu = 0 \ \ \text{if}\ \ r(\mu) > r.
\end{equation*}
The span of all operators $T \in \cT$ with rank at most $r$ is a linear subspace $\cT(r) \subset \cT$. Note that $\cT(r)$ is not necessarily a subalgebra. In quantum chemistry and physics, the subspace with $r=1$ is known as the ``singles''-subspace, $r=2$ the ``singles and doubles''-subspace, and so on, abbreviated ``S'', ``SD'', and so on. With the possibility of all ranks being allowed, it is sometimes profitable to set $\cT_{1/r} = \cT(r)$.
\end{remark}

Similarly to our earlier discussion of $\overline{\cC_1}$, instead of the operator norm $\|\cdot\|_\cY$ it will be more convenient to consider the equivalent norm defined by the scalar product on $\cY$. In other words, we are going to view $\cT_1$ and $\cT$ as Hilbert spaces with inner product
\begin{align}
    \innerprod{T_1}{T_2}_\cT := \innerprod{T_1\Psi_0}{T_2\Psi_0}_\cY \label{eq: inner product on C_Y induced by Y}.
\end{align}

\begin{corollary}\label{cor:Gelfand triple cluster algebras} Assume that $\hat{H}: \cH\supset D(\hat{H}) \to \cH$ is a lower semibounded self-adjoint operator and let $d\Gamma_N(\hat{H})$ be the corresponding one-body operator from \eqref{eq: def one body operator} with form domain $\cY$. Let $\overline{\cC}$ be the cluster algebra with elements given by \eqref{eq: S_Psi}, corresponding to an $N$-dimensional reference space $\mathcal{W}\subset D(\hat{H})$. Let    $\Psi_0=\bigwedge_{i=1}^N \eta_i$ for a choice of an orthonormal basis $\{\eta_i\}_{1\leq i\leq N}$ of $\mathcal{W}$, and let $\cT$ be the cluster algebra associated with the form domain $\cY$.
Then $\cT\subset \overline{\cC} \subset \cT^\times$ is a Gelfand triple.
 \end{corollary}

\begin{proof}
In the above considerations we assumed that $\hat H$ is positive, but as we discussed earlier, we can equally well consider lower semibounded operators, since we can add sufficiently large constant operators to them to get positive ones. For positive $\hat H$, the result follows by a combined application of Theorem~\ref{thm:Theta} and Corollary~\ref{corollary:cluster-norm-equivalence}, since $\cY\subset \HN \subset \cY^\times$ is a Gelfand triple.
\end{proof}

Next we analyze the action of the adjoints of $C_\Psi$ in $\cB(\HN)$ on $\cY$, assuming again for convenience that $\hat H$ is positive.

\begin{theorem} \label{Theorem: The adjoint of a cluster operator is Y-bounded}
For every $\Psi\in\HN$, consider the adjoint $C_\Psi^\dagger$ of the cluster operator $C_\Psi$.  Then the space $\cY\subset\HN$ is invariant under $C_\Psi^\dagger$ and
\begin{equation}\label{eq:adjoint-continuity-estimate}
    \norm{C_\Psi^\dagger \Phi}_\cY \leq \tilde D \normHN{\Psi} \norm{\Phi}_\cY   \quad \text{for all}\quad \Phi\in\cY,
\end{equation}
where $\tilde D:=(1+2N\|\hat HP\|)C_N^{1/2}$, $P\colon\cH\to\cW$ is the orthogonal projection and $C_N=\binom{2N}{N}$.
\end{theorem}

\begin{proof}
By the same arguments as in the proof of Theorem~\ref{Theorem: Psi in VN iff S_Psi bounded operator on VN}, it suffices to prove the theorem assuming that $\cW\subseteq\ker\hat H$ and $\hat H$ has purely point spectrum. Using the notation from the proof of Theorem~\ref{Theorem: Psi in VN iff S_Psi bounded operator on VN}, we then have to show that if $T$ is the convolution operator $\mathbf s\mapsto \mathbf t*\mathbf s$ on $\ell^2(\cM_1)$, then
\begin{equation}\label{eq:T-dagger-estimate}
\|\Lambda^{1/2}T^\dagger\mathbf s\|_2\le C_N^{1/2}\|\mathbf t\|_2\|\Lambda^{1/2}\mathbf s\|_2.
\end{equation}
This can be proved analogously to~\eqref{eq:Lambda-convoltuion-estimate}, but this requires a discussion of adjoints of convolution operators. Alternatively, the proof can be reduced to another inequality that is even closer to~\eqref{eq:Lambda-convoltuion-estimate}, as follows.

For every finitely supported $\mathbf r\in\ell^2(\cM_1)$, by the definition of the adjoint and the Cauchy--Schwarz inequality we have
\begin{equation}\label{eq:T-dagger-estimate-inter}
|\langle\mathbf r, \Lambda^{1/2}T^\dagger\mathbf s\rangle|=|\langle T\Lambda^{1/2}\mathbf r, \mathbf s\rangle|=|\langle \Lambda^{-1/2}T\Lambda^{1/2}\mathbf r,\Lambda^{1/2}\mathbf s\rangle|\le\|\Lambda^{-1/2}T\Lambda^{1/2}\mathbf r\|_2\|\Lambda^{1/2}\mathbf s\|_2.
\end{equation}
Taking the supremum over the unit vectors $\mathbf r$, we get $\|\Lambda^{1/2}T^\dagger\mathbf s\|_2$ on the left-hand side of the above inequality. Therefore in order to prove~\eqref{eq:T-dagger-estimate} it suffices to show that for the right-hand side of~\eqref{eq:T-dagger-estimate-inter} we have $\|\Lambda^{-1/2}T\Lambda^{1/2}\mathbf r\|_2\le C_N^{1/2} \|\mathbf t\|_2\|\mathbf r\|_2$, that is,
$$
\|\Lambda^{-1/2}(\mathbf t*(\Lambda^{1/2}\mathbf r))\|_2\le C_N^{1/2} \|\mathbf t\|_2\|\mathbf r\|_2.
$$
This is proved similarly to~\eqref{eq:Lambda-convoltuion-estimate}, but this time instead of the inequality $\Lambda_{\alpha\oplus\beta}\le\Lambda_\alpha\Lambda_\beta$ for $\alpha,\beta\in\cM_1$ satisfying $\alpha\cap\beta=\emptyset$, we use that $\Lambda_{\alpha\oplus\beta}^{-1}\Lambda_\beta\le1$, see~\eqref{eq:Lambda-inequalities}.
\end{proof}

\subsection{A global chart for the state space with intermediate normalization}

Recall that by Lemma~\ref{lem: excitation operators zero beyond N} we have $T^{N+1}=0$ for all $T\in\cC$, hence for all $T\in\overline{\cC}$. As an immediate consequence we get the following result, cf.~\cite{RohwedderPhD}*{Lemma~3.15}.

\begin{lemma}[Exponential and logarithm of cluster operators]\label{lemma:exp-log}
We have polynomial, in particular holomorphic, maps $\exp : \cT \to I+\cT$ and $\log : I+\cT \to \cT$ given by
\begin{align}
    \exp(T) &:= \sum_{n=0}^N \frac{T^n}{n!},\label{eq: def exp}\\
    \log(I + T) &:= \sum_{n=1}^N \frac{(-1)^{n+1}}{n} T^n,\label{eq: def log}
\end{align}
that are inverse to each other.
\end{lemma}

We shall usually write $e^T$ for $\exp(T)$. The following result is of fundamental importance in coupled cluster theory.

\begin{proposition}\label{Proposition: parametrization of S}
In the setting of Corollary~\ref{cor:Gelfand triple cluster algebras}, consider the state space $\mathcal S_{\Psi_0}\subset\cY\times\cY$ with intermediate normalization at $\Psi_0$ from Definition~\ref{def: S varphi}. Then the map
\begin{equation}\label{eq:chart}
\cT\times\cT\to\mathcal S_{\Psi_0},\quad
(\Lambda,T)\mapsto(e^{-T^\dagger}e^\Lambda\Psi_0, e^T\Psi_0)=((e^{-T})^\dagger e^\Lambda\Psi_0, e^T\Psi_0),
\end{equation}
is a diffeomorphism.
\end{proposition}

\begin{proof}
It is immediate from the definition that the map $\cT\times\cT\to\cY\times\cY$ in the formulation is smooth. We need to show that its image is $\mathcal S_{\Psi_0}$ and the inverse map $\mathcal S_{\Psi_0}\to\cT\times\cT$ is smooth.

To simplify the notation, we write $\langle\cdot,\cdot \rangle$ for the inner product $\langle\cdot,\cdot \rangle_{\cH,N}$. Let $(\Omega,\Psi)\in \mathcal S_{\Psi_0}$. Since $\langle \Psi, \Psi_0 \rangle = 1=\braket{\Psi_0,\Psi_0}$, we have $\Psi-\Psi_0\in \Psi_0^\perp\cap \cY$, so that $C_\Psi=C_{\Psi_0}+C_{\Psi-\Psi_0}=I+C_{\Psi-\Psi_0}\in I+\cT$. We then let
\begin{equation}\label{eq:T}
T:=\log C_\Psi\in\cT,
\end{equation}
so that $e^T\Psi_0=C_\Psi\Psi_0=\Psi$. The condition $\braket{\Omega,\Psi}=1$ becomes now $\braket{e^{T^\dagger}\Omega,\Psi_0}=1$. By Theorem~\ref{Theorem: The adjoint of a cluster operator is Y-bounded}, we have $e^{T^\dagger}\Omega \in \cY$. Then by the same argument as for $\Psi$ we can define
\begin{equation}\label{eq:Lambda}
\Lambda:=\log C_{e^{T^\dagger}\Omega}\in\cT.
\end{equation}
We have $e^\Lambda\Psi_0=e^{T^\dagger}\Omega$, that is, $\Omega=e^{-T^\dagger}e^\Lambda\Psi_0$ and therefore $(\Omega,\Psi)$ is the image of $(\Lambda,T)$.

It is easy to see now that formulas \eqref{eq:T} and \eqref{eq:Lambda} define a smooth two-sided inverse to~\eqref{eq:chart}. This proves the result.
\end{proof}

Recall from Remark~\ref{rem:holomorphic} that although $\mathcal S_{\Psi_0}$ is a real submanifold of $\cY\times\cY$, it has a natural structure of a complex manifold. The explicit formulas for the map $\cT\times\cT\to\mathcal S_{\Psi_0}$ and its inverse allow us to conclude the following.

\begin{corollary}\label{cor:parameterization_of_S}
The map $\Phi:\overline{\cT}\times\cT\to \mathcal S_{\Psi_0}$,
\begin{equation}\label{eq:holmorphic_chart}
\Phi(\overline{\Lambda},T):=(e^{-T^\dagger}e^\Lambda\Psi_0, e^T\Psi_0),
\end{equation}
is biholomorphic, that is, the map itself and its inverse are holomorphic.
\end{corollary}

\section{Error analysis of coupled-cluster methods}
\label{sec:error-analysis-bivp}
In this section we apply results of the previous sections to two coupled-cluster methods, the Traditional, or standard, Coupled-Cluster (CC) method, and the Extended CC (ECC) method of Arponen, \cite{ARPONEN1983311}. These are bivariational methods for eigenvalue estimation according to Definition~\ref{def:bivariational method}, and they differ in their construction of the map $\Phi$. In both cases $\Phi$ is defined using the cluster Hilbert space introduced in Section~\ref{sec:clusteralgebra3}.

\smallskip

We assume that we are supplied with the following data describing a physical system of interest:

\begin{enumerate}
\item {\bf{The single-particle Gelfand triple}}: A complex separable Hilbert space \(\cH\) and a positive self-adjoint operator \(\hat{T}:D(\hat{T})\subset \cH\to \cH\) acting in \(\cH\), see our discussion at the beginning of Section~\ref{subsection:one body operator} for why this is a reasonable assumption. By Theorem~\ref{theorem: representation theorem semibouned sesq forms revised}, there exist a {\bf{Gelfand triple}} \(\cK\subset \cH\subset \cK^\times\) and a bounded Hermitian \((\cH,\cK)\)-elliptic form \(t\) such that \(\hat{T}\) is the operator associated with \(t\). We let \(M>0\) denote the embedding constant of the triple, thus \(\Vert \psi\Vert_\cK\geq M\Vert \psi\Vert_\cH\), for all \(\psi \in \cK\), with \(\cK=Q(\hat{T})\) the form domain of \(\hat{T}\). We let \(\lambda_{0,t}\geq 0, c_t>0\) be the ellipticity constants associated with \(t\).
\item {\bf{The number of particles (fermions)}}: An integer \(N\geq 1\).
\item{\bf{The \(N\)-particle Gelfand triple}}: With \(\cX:=\bigwedge^N \cH\), let  \(d\Gamma_N(\hat{T})\)  be the one-body operator associated with \(\hat{T}\) acting in \(\cX\),  see \eqref{eq: def one body operator}. Furthermore, we let \(\cY\) be the form domain of \(d\Gamma_N(\hat{T})\) and note that by \eqref{eq:Gelfand triple N space} we have  a {\bf{Gelfand triple}} \(\cY\subset \cX\subset \cY^\times\) and a Hermitian, \((\cX,\cY)\)- elliptic form \(t^{(N)}\) associated with \(d\Gamma_N(\hat{T})\). We let \(M_N>0\) be the associated embedding constant and \(\lambda_{0,t}^{(N)},c_t^{(N)}\) the associated ellipticity constants.
\item{\bf{The form domain of the Hamiltonian of the system}}: A bounded  Hermitian \((\cX,\cY)\)-elliptic  form \(h\) on \(\cY\times \cY\) that is a perturbation of the form \(t^{(N)}\). Explicitly, we assume that there exists a Hermitian sesquilinear map \(\tilde{v}:\cY\times \cY\to \C\) that is relatively bounded with respect to \(t^{(N)}\), thus for some \(B\geq 0\) and \(b\in (0,1)\) we have
\[
|\tilde{v}(\varphi,\varphi)|\leq bt^{(N)}(\varphi,\varphi)+ B\Vert \varphi\Vert_\cX^2,
\]
for all \(\varphi\in \cY\). By the KLMN theorem, see Theorem~\ref{theorem: KLMN}, the form sum \(h:=t^{(N)}+\tilde{v}\) is Hermitian and \((\cX,\cY)\)-elliptic. Moreover, by the proof of that theorem we have that
\[
\lambda_0:=B+(1-b)\lambda_{0,t}^{(N)}\text{ and }c:=(1-b)c_t^{(N)}
\]
are the ellipticity constants, or G{\aa}rding constants, of \(h.\) The semi-bounded self-adjoint operator \(\hat{H}\) associated with \(h\) via Theorem~\ref{theorem: representation theorem semibouned sesq forms revised} is the system Hamiltonian.
\item{\bf{The reference space of the problem}}: A subspace \(\cW\) of \(\cH\) of dimension \(N\) such that \(\cW\subset D(\hat{T})\). We assume that we are given an orthonormal basis \(\{\eta_i\}_{1\leq i\leq N}\) for \(\cW\) and let \(\Psi_0:=\bigwedge_{i=1}^N \eta_i\in\cY\). With this input, we consider the cluster algebra \(\cT\) associated with the form domain from Definition~\ref{def:cluster algebra associated with a form domain}. Thus, in particular,  \(\cT\cong \Psi_0^\perp\cap \cY\).
\item{\bf{The cluster Gelfand triple of coordinates}}: This is the {\bf{Gelfand triple}}
\[
\cT\subset \overline{\cC}\subset \cT^\times,
\]
where \(\cT\) is endowed with the inner-product from  equation~\eqref{eq: inner product on C_Y induced by Y} and \(\overline{\cC}\) is endowed with the inner-product given by \eqref{eq: cluster Hilbert space inner product}. That this is a  Gelfand triple under our assumptions \((1)-(5)\) follows from  Corollary~\ref{cor:Gelfand triple cluster algebras}.
\end{enumerate}

In fact, the subsequent analysis works, and the results will be stated this way, under the more general assumption that \(h\) is any bounded Hermitian elliptic form on the same \(\mathcal Y\).

\subsection{The ECC and CC methods}
Our goal is to  estimate eigenvalues and eigenvectors of the system Hamiltonian by
applying the error-estimation techniques obtained in previous sections to a map \(
\Phi:\overline{\cT}\times \cT \to \cS_{\Psi_0}
\) given in two different forms corresponding to the (CC) and (ECC) methods.

For both methods, we form  the Hilbert space
    \[
    \mathfrak{T} := \overline{\cT}\oplus\cT
    \]
    with inner product
    \[
    \langle (\overline{\Lambda_1},T_1),(\overline{\Lambda_2},T_2)\rangle_{\mathfrak{T}} := \langle \overline{\Lambda_1},\overline{\Lambda_2}\rangle_{\overline{\cT}} + \langle T_1, T_2\rangle_\cT=\langle \Lambda_2, \Lambda_ 1\rangle_\cT + \langle T_1, T_2\rangle_\cT,\] for $(\overline{\Lambda_1},T_1), (\overline{\Lambda_2}, T_2)\in \mathfrak{T}$.
Let $\|\cdot\|_{\mathfrak{T}}$ denote the corresponding norm,
$$
\Vert (\overline{\Lambda}, T)\Vert^2_{\mathfrak T}=\Vert \Lambda\Vert^2_\cT +\Vert T\Vert^2_\cT.
$$

We next introduce the four-tuple $(\cX,\cY,\Psi_0,\Phi)$ at the center of our error-estimation.

\begin{proposition}\label{Proposition: The Extended Coupled Cluster parametrization is a diffeomorphism} Let \(\cT\subset \overline{\cC}\subset \cT^\times\) be the Gelfand triple from item \((6)\) and \(\Psi_0\in \cY\) the unit vector from item \((5)\). The following hold:

(A):  The map $\Phi_\mathrm{ECC} :\mathfrak{T}\rightarrow \mathcal{S}_{\Psi_0}$ given by
    \begin{equation*}
(\overline{\Lambda},T) \mapsto (e^{-T^\dag}e^{\Lambda}\Psi_0, \; e^T\Psi_0)
    \end{equation*}
    is a holomorphic global chart.  We call it the
\emph{Extended Coupled-Cluster  (ECC) parametrization.}

(B):
 The map $\Phi_\mathrm{CC} : \mathfrak{T} \to \cS_{\Psi_0}$ given by \[
    (\overline{\Lambda},T) \mapsto \big( e^{-T^\dag}(I + \Lambda)\Psi_0, e^T \Psi_0 \big)
\] 
    is a holomorphic global chart. We call it the \emph{standard  Coupled-Cluster (CC) parametrization.}
\end{proposition}

We note that in the usual setup where $\cH=L^2(\R^3\times \Z_2)$, 
the result in (A) is well-known, see, e.g., \cite{KvaalLaestadius2018}*{Lemma~8}, and its proof relies on the approach in \cite{RohwedderSchneider2013ErrorEstimates}.

\begin{proof}[Proof of Proposition~\ref{Proposition: The Extended Coupled Cluster parametrization is a diffeomorphism}] Part (A) is the content of Corollary~\ref{cor:parameterization_of_S}.
Note that $\Phi_\mathrm{CC} = \Phi_\mathrm{ECC} \circ F$ where $F :  \mathfrak{T} \to  \mathfrak{T}$ is given by $F(\overline{\Lambda},T) = (\overline{\log(I +{\Lambda})}, T)$. The inverse of $F$ is $(\overline{\Lambda},T) \mapsto (\overline{e^{\Lambda}-I}, T)$, by Lemma~\ref{lemma:exp-log}. Since both $F$ and $F^{-1}$ are holomorphic, we obtain the claim about \(\Phi_\mathrm{CC}\).
\end{proof}

We can now define our two bivariational methods under our standing assumptions.

\begin{definition}[The ECC method and the CC method - bivariational formulations]\label{def:ecc-method}
The \emph{extended coupled-cluster method (ECC)} is the bivariational method for eigenvalue estimation given by $M_\mathrm{ECC} = (\cX,\cY,\Psi_0,\Phi_\mathrm{ECC})$.

The \emph{traditional coupled-cluster method} is the bivariational method for eigenvalue estimation given by $M_\mathrm{CC} = (\cX,\cY,\Psi_0,\Phi_\mathrm{CC})$.
\end{definition}

With these definitions in place, we follow the strategy laid out in Sections~\ref{sec:galerkin} and~\ref{subsection:inf-sup theorem} for estimating the eigenvalues and eigenvectors of $\hat H$. Specifically, we are going to analyze the \emph{ECC energy function}
$$
E_{\mathrm{ECC}}\colon\mathfrak{T}\to\C, \quad E_{\mathrm{ECC}}:=\cE_h\circ \Phi_{\mathrm{ECC}},
$$
and  the \emph{CC energy function}
$$
E_{\mathrm{CC}}\colon\mathfrak{T}\to\C, \quad E_{\mathrm{CC}}:=\cE_h\circ \Phi_{\mathrm{CC}}.
$$

These energy functions can be written as
\begin{align}
E_\mathrm{ECC}(\overline{\Lambda},T) &= \langle\Psi_0, e^{\Lambda^\dag} e^{-T} H e^T\Psi_0\rangle,\label{eq:ECC energy function}\\
E_\mathrm{CC}(\overline{\Lambda},T) &= \braket{\Psi_0,(I + \Lambda^\dag) e^{-T} H e^T\Psi_0} \label{eq:CC energy function / CC Lagrangian},
\end{align}
where we use our Convention~\ref{convention-A} to write $h(\varphi,\psi)=\langle\varphi,H\psi \rangle$. We still need to explain why these expressions make sense, since from the outset the elements of $\cT$ act on $\cX$, not on $\cY^\times$.

\begin{lemma}
Assume $S\in\cB(\cX)$ is an operator that leaves the space $\cY$ invariant and is bounded on it. Then its adjoint $S^\dagger\in\cB(\cX)$ has a unique extension to a bounded operator on~$\cY^\times$, which we continue to denote by the same symbol $S^\dagger$. Moreover, we have
\begin{equation}\label{eq:anti-dual-extension}
\langle S\varphi,\psi\rangle=\langle \varphi,S^\dagger\psi\rangle
\end{equation}
for all $\varphi\in\cY$ and $\psi\in\cY^\times$.
\end{lemma}

\begin{proof}
The uniqueness is clear by density of $\cX$ in $\cY^\times$. Since $S|_{\cY}$ is bounded, we can define $T\in\cB(\cY^\times)$ by the identity $\langle S\varphi,\psi\rangle=\langle \varphi,T\psi\rangle$ for all $\varphi\in\cY$ and $\psi\in\cY^\times$. Up to complex conjugation this is just the transpose operator to~$S|_{\cY}$. For $\psi\in\cX$ we then have $\langle \varphi,T\psi\rangle=\langle \varphi,S^\dagger\psi\rangle$ for all $\varphi\in\cY$. Hence $T\psi=S^\dagger\psi$, so $T$ is the required extension of $S^\dagger$. Identity~\eqref{eq:anti-dual-extension} is satisfied by construction.
\end{proof}

Applying this lemma to $S=T$ and $S=T^\dagger$ for $T\in\cT$, which we can do by Theorems~\ref{Theorem: Psi in VN iff S_Psi bounded operator on VN} and~\ref{Theorem: The adjoint of a cluster operator is Y-bounded}, we conclude that $T$ and $T^\dagger$ extend to bounded operators on $\cY^\times$. This justifies the expressions~\eqref{eq:ECC energy function} and~\eqref{eq:CC energy function / CC Lagrangian} for the energy functions.

\begin{remark}
Recall that $T^{N+1}=0$ for all $T\in\cT$. It follows that
$$
e^{-T} H e^T=\sum^{2N}_{n=0}\frac{(-1)^n}{n!}[\underbrace{T,\dots[T}_n,H]].
$$
As was observed by Arponen~\cite{ARPONEN1983311}, in many examples of physical importance this sum terminates much earlier  - it suffices to consider four nested commutators.
\end{remark}

\begin{remark}
If $\Lambda\Psi_0=\sum_{\mu \in F}\lambda_\mu \Psi_\mu$ for a finite set $F\subset \cM$ and $\Psi_\mu\in\cY$ for all $\mu\in F$, then
$$
E_\mathrm{CC}(\overline{\Lambda},T)= \braket{\Psi_0, e^{-T} H e^T\Psi_0} + \sum_{\mu \in F}\bar\lambda_\mu \braket{\Psi_\mu,e^{-T}He^T\Psi_0}.
$$
In view of this, the CC energy function is often called \emph{the CC Lagrangian}, since the amplitudes~$\lambda_\mu$ can be interpreted as Lagrange multipliers for the constrained optimization of the quantity $\braket{\Psi_0,e^{-T}H e^T\Psi_0}$.
\end{remark}

In order to apply results of Section~\ref{subsection:inf-sup theorem} we need an appropriate Galerkin family  of subspaces in $\mathfrak{T}$. We discuss this next, before we treat separately the ECC and CC methods.

\subsection{Cluster operators as coordinates: cluster Galerkin families}
\label{section: cc galerkin schemes}
It is common to consider Galerkin families of subspaces $\{\mathfrak{T}_\delta\}_\delta\subset \mathfrak{T}$ which are of product form, i.e., $\mathfrak{T}_\delta = \overline{\cT_\delta}\times\cT_\delta$ for a Galerkin family $\{\cT_\delta\}_\delta \subset \cT$ of cluster operators. This has both practical and historical reasons.  We will sometimes refer to such Galerkin families as \emph{cluster Galerkin families}.

Although the choice of $\{\cT_\delta\}_\delta$ is not going to be important for our analysis, let us explain a construction one often uses in practice. Assume that \(\cB=\{\eta_j\}_{j\in \N}\) is an orthonormal basis for \(\cH\); recall  that by our standing assumptions the reference space $\cW$ is spanned by $\eta_1,\dots,\eta_N$. We assume that the vectors $\eta_j$ lie in $D(\hat T)$. For each $K>N$, we let $\cH_K$ be the space spanned by $\cB_K:=\{\eta_1,\dots,\eta_K\}$. Consider the set $\Delta:=\{1/K: K>N\}$, and for each $\delta=1/K\in\Delta$ define

\begin{equation*}\label{eq:def T delta}
\cT_\delta := \Big\{C_\Psi: \Psi\in \bigwedge^N\cH_K\text{ and }\langle \Psi,\Psi_0\rangle_\cX=0\Big\}.
\end{equation*}

\begin{proposition}\label{prop:Galerkin family of cluster algebras of form domains}
With the above notation, assume $\cB$ spans a dense subspace of $\cK=Q(\hat T)$ with respect to the norm $\|\cdot\|_\cK$.
Then $\{\cT_\delta\}_{\delta\in \Delta}$ is a Galerkin family of subspaces in $\cT$ and hence $\{\overline{\cT_\delta}\times \cT_\delta\}_{\delta\in\Delta}$ is a Galerkin family of subspaces in \(\mathfrak{T}=\overline{\cT}\times\cT\).
\end{proposition}

\begin{proof}
By the density assumption and Lemma~\ref{lem:second-q-density}, the space $\bigcup_{K>N}\bigwedge^N\cH_K$ is dense in $\cY$. Since $\Psi_0\in \bigwedge^N\cH_K$ for all $K> N$, it follows immediately that
$$
\bigcup_{K> N}\{\Psi\in \bigwedge^N\cH_K: \langle\Psi,\Psi_0\rangle_\cX=0\}
$$
is dense in $\{\Psi\in \cY: \langle\Psi,\Psi_0\rangle_\cX=0\}$. This gives the result.
\end{proof}

\begin{remark}
The construction above truncates the single-particle basis while
retaining all excitation ranks. A further approximation, commonly
used in coupled-cluster calculations, is to restrict the cluster
operators to excitation rank at most $r$, where $1\le r\le N$.
Writing
\[
\cT_{r,K}
 := \{T\in\cT_{1/K}:
          T \text{ has excitation rank at most } r\},
\]
we recover the spaces of Proposition~\ref{prop:Galerkin family of cluster algebras of form domains}
when $r=N$.

For a fixed orbital basis $\cB_K$, allowing all excitation ranks
gives the full coupled-cluster parametrization of states with
nonzero overlap with the reference determinant, and hence the
full configuration-interaction (FCI) description in that basis.
Keeping an excitation-rank cutoff~$r$ fixed and letting
$K\to\infty$ instead corresponds to the complete-basis-set limit
of the chosen truncated method.

For $r<N$, the spaces $\cT_{r,K}$ do not have dense union in the
full cluster space $\cT$, provided higher excitation sectors
are nonzero. Thus a fixed excitation-rank cutoff does not give
a Galerkin family in $\cT$ in our sense. Proposition~\ref{prop:Galerkin family of cluster algebras of form domains}
concerns the case in which all excitation ranks are retained.
\end{remark}

\begin{remark}
In practice, the orbital basis $\cB_K$ used to construct $\cT_{1/K}$ stems from an initial Hartree--Fock calculation, which typically produces different basis functions depending on $K$. This implies that the corresponding reference space spanned by the first $N$ elements of such a basis depends on $\delta \in \Delta$. This aspect of the theory is not covered by our current setup and will be discussed in a follow-up article.
\end{remark}

\subsection{Bivariational formalism of the Extended Coupled-Cluster method and error estimates}
In this subsection we describe our bivariational formalism for eigenvalue estimation and the ensuing \emph{a priori} and \emph{a posteriori} error estimates for the ECC method. Our exposition is to a large extent motivated by the work of Laestadius and Kvaal~\cite{KvaalLaestadius2018}, but it should be emphasized that their results are for real Hilbert spaces and cannot formally be applied to our complex case.

\smallskip

Recall that the bivariational ECC method is the tuple $M_\mathrm{ECC} = (\cX,\cY,\Psi_0,\Phi_\mathrm{ECC})$ from Definition~\ref{def:ecc-method}, where  $\Phi_\mathrm{ECC}:\mathfrak{T}\to\cS_{\Psi_0}$ is the global chart introduced in part (A) of Proposition~\ref{Proposition: The Extended Coupled Cluster parametrization is a diffeomorphism}.

According to \eqref{eq:bivariational root set in local coordinates}, the set representing the local coordinate form of the solutions to \eqref{eq:bivariational critical point condition} is the set $M_\mathrm{ECC}(h)$ consisting of $(\overline{\Lambda_*},T_*)\in\mathfrak{T}$ such that
\begin{equation*}
d(E_\mathrm{ECC})_{(\overline{\Lambda_*},T_*)}(\overline{\Lambda'},T')= 0\quad\text{for all}\quad (\overline{\Lambda'},T')\in \mathfrak{T}.
\label{eq:continuous-ecc-method}
\end{equation*}

Suppose we have a Galerkin family of subspaces $\{\cT_\delta\}_\delta \subset \cT$, and set $\mathfrak{T}_\delta := \overline{\cT_\delta}\times\cT_\delta$. For every~$\delta$, we then obtain a set $M_{\mathrm{ECC}, \delta}(h)$ representing the local coordinate form of the solutions inside the Galerkin family, see \eqref{eq:bivariational root set in local coordinates, Galerkin discretization};   this is the set of  $(\overline{\Lambda_\delta}, T_\delta) \in \mathfrak{T}_\delta $ such that
\begin{equation*}
d(E_\mathrm{ECC})_{(\overline{\Lambda_\delta},T_\delta)}(\overline{\Lambda'_\delta},T'_\delta)= 0\quad\text{for all}\quad (\overline{\Lambda'_\delta},T'_\delta)\in \mathfrak{T}_\delta.\label{eq:discrete-ecc-method}
\end{equation*}

In order to apply Theorem~\ref{Theorem: Non-linear inf-sup} we shall establish a version of \cite{KvaalLaestadius2018}*{Theorem~16}, which provides conditions for the coercivity of $d^2(E_\mathrm{ECC})_{(\overline{\Lambda_*}, T_*)}$ for the \emph{ground state} solution $(\overline{\Lambda_*}, T_*) \in \mathfrak{T}$. The coercivity will be with respect to the conjugate-flip map $R:\mathfrak{T}\rightarrow \mathfrak{T}$ given by
\begin{equation}\label{eq:flip}
R(\overline{\Lambda}, T):=(\overline{T},\Lambda)\quad\text{for}\quad (\overline{\Lambda}, T)\in \mathfrak{T}.
\end{equation}
This result rests on the assumptions that the bottom of the spectrum is a simple eigenvalue with a spectral gap and that the reference vector $\Psi_0$ is a sufficiently good approximation to the ground state. The larger the spectral gap, and the better the reference approximation, the larger the inf-sup constant will be, and hence the better the error estimates.

\begin{theorem}\label{thm:new coercivity}
Let $h$ be a Hermitian $(\cX,\cY)$-elliptic form, with $\lambda_0$ and~$c$ satisfying~\eqref{eq:garding}, and $\hat H$ be the corresponding Hamiltonian. Assume that $\lambda_* :=
\inf\operatorname{spec}(\hat H)$ is an eigenvalue of multiplicity $1$ with a spectral gap $\gamma_* := \operatorname{inf}\{|\lambda'-\lambda_*|: \lambda' \in \operatorname{spec}(\hat H)\setminus \{\lambda_*\}\}> 0$. Assume $\tau_* = (\overline{\Lambda_*},T_*) \in M_\mathrm{ECC}(h)$ is such that $E_{\mathrm{ECC}}(\tau_*)=\lambda_*$.
Let $\tilde D$ be the constant from~\eqref{eq:adjoint-continuity-estimate}  and put
\begin{align*}
 b(\tau_*)&:=\|e^{-T_*^\dag}e^{\Lambda_*} - I\|_{\mathcal{B}(\cY)} + \|e^{-T_*^\dag}e^{\Lambda_*}\|_{\cB(\cY)} \|e^{T_*}-I\|_{\cB(\cY)}\\
  &\qquad+ \frac{\tilde D}{M_N}\|\Psi_0\|_{\cY} \|e^{-T_*^\dag}\|_{\cB(\cY)} \|e^{T_*}\|_{\cB(\cY)} \|e^{\Lambda_*} - I\|_{\cB(\cY)}.
\end{align*}
Let us also put $(\Omega_*,\Psi_*):=\Phi_{\mathrm{ECC}}(\tau_*)$ and define the following quantities:
$$
C_*:=\|h-\lambda_*\langle\cdot,\cdot\rangle_\cX\|_\cY,\qquad \rho:=\frac{\gamma_*}{\|\Psi_*\|^2_\cX},\qquad \eta:=\frac{\rho c}{\rho+\lambda_0+\lambda_*}.
$$
Assume $\tau_*$ is so close to zero that $\beta:=\eta-C_*b(\tau_*)>0$. Then $d^2(E_{\mathrm{ECC}})_{\tau_*}$ is $R$-coercive in the sense of Definition~\ref{def:coercivity}, where~$R$ is defined by~\eqref{eq:flip}, namely,
\begin{equation}\label{eq:coercivity for ECC}
|d^2(E_{\mathrm{ECC}})_{\tau_*}(R\xi,\xi)|\ge \Re\Big( d^2(E_{\mathrm{ECC}})_{\tau_*}(R\xi,\xi)\Big)\geq \beta \|\xi\|_\mathfrak{T}^2\quad\text{for all}\quad \xi \in \mathfrak{T}.
\end{equation}
\end{theorem}

Recall that \eqref{eq:adjoint-continuity-estimate} is the inequality $\norm{C_\Psi^\dagger}_{\mathcal{B}(\cY)} \leq \tilde D \|\Psi\|_\cX$. In Theorem~\ref{Theorem: The adjoint of a cluster operator is Y-bounded} we gave an estimate for $\tilde D$, but one should remember that there we used certain normalization assumptions on the
single-particle operator and the form-domain norm, so the constant can be different in our current setup. Note also that we obviously have $C_*\le C+\frac{|\lambda_*|}{M_N^2}$, where $C:=\|h\|_\cY$.

For the proof of the theorem we will need the following elementary lemma.

\begin{lemma}\label{lem:cosine}
Assume $\cX$ is a Hilbert space, $\Psi_0\in\cX$ is a unit vector and $\Psi_*\in\cX$ is a vector satisfying $\langle \Psi_*,\Psi_0\rangle=1$. Let $\Psi\in\cX$ be a vector orthogonal to $\Psi_0$, and write $\Psi=\Psi^\parallel+\Psi^\perp$, with $\Psi^\parallel\in\C\Psi_*$ and $\Psi^\perp\perp\Psi_*$. Then
$$
\|\Psi^\perp\|\ge\frac{\|\Psi\|}{\|\Psi_*\|}.
$$
\end{lemma}

\begin{proof}
We may assume that $\Psi_*$ and $\Psi_0$ are linearly independent, as otherwise $\Psi^\perp=\Psi$, $\|\Psi_*\|=1$ and there is nothing to prove. Assume first that $\Psi$ lies in the plane $\C\Psi_*+\C\Psi_0$. Then, in fact, the equality holds. This can be seen by elementary geometric considerations or algebraically by the following computation.

We may assume that $\|\Psi\|=1$. Then $\langle\Psi,\Phi\rangle\Psi+\langle\Psi_0,\Phi\rangle\Psi_0=\Phi$ for all $\Phi\in \C\Psi+\C\Psi_0$. Hence
\begin{equation}\label{eq:norm-psi-star}
\|\Psi_*\|^2=|\langle\Psi,\Psi_*\rangle|^2+1.
\end{equation}
We also have
$$
\Psi^\perp=\Psi-\frac{\langle\Psi_*,\Psi\rangle}{\|\Psi_*\|^2}\Psi_*
=\Big(1-\frac{|\langle\Psi,\Psi_*\rangle|^2}{\|\Psi_*\|^2}\Big)\Psi-\frac{\langle\Psi_*,\Psi\rangle}{\|\Psi_*\|^2}\Psi_0.
$$
Hence
$$
\|\Psi^\perp\|^2=\Big(1-\frac{|\langle\Psi,\Psi_*\rangle|^2}{\|\Psi_*\|^2}\Big)^2+\frac{|\langle\Psi,\Psi_*\rangle|^2}{\|\Psi_*\|^4}.
$$
Together with~\eqref{eq:norm-psi-star} this gives
$$
\|\Psi^\perp\|^2=\frac{1}{\|\Psi_*\|^4}+\frac{|\langle\Psi,\Psi_*\rangle|^2}{\|\Psi_*\|^4}=\frac{1}{\|\Psi_*\|^2},
$$
which is what we claimed.

For general $\Psi$ orthogonal to $\Psi_0$, write $\Psi=\Psi_1+\Psi_2$, with $\Psi_1\in\C\Psi_*+\C\Psi_0$ and $\Psi_2$ orthogonal to $\Psi_*$ and $\Psi_0$. Then $\Psi^\perp=\Psi_1^\perp+\Psi_2$ and $\Psi_1\perp\Psi_0$. Hence
$$
\|\Psi^\perp\|^2=\|\Psi^\perp_1\|^2+\|\Psi_2\|^2=\frac{1}{\|\Psi_*\|^2}\|\Psi_1\|^2+\|\Psi_2\|^2\ge\frac{1}{\|\Psi_*\|^2}\|\Psi\|^2,
$$
since $\|\Psi_*\|\ge1$.
\end{proof}

\begin{proof}[Proof of Theorem~\ref{thm:new coercivity}]
In order to simplify the notation we denote \( E_\mathrm{ECC}\) by $E$ and $\Phi_{\mathrm{ECC}}$ by~$\Phi$. Let us also write $\cE$ for the bivariate Rayleigh quotient, so that $E=\cE\circ\Phi$.

Replacing $(h,\lambda_0)$ by  $(h-\lambda_*\langle\cdot,\cdot\rangle_\cX,\lambda_0+\lambda_*)$ we may assume that $\lambda_*=0$. Since~$\Phi(\tau_*)$ is a critical point of $\cE$ by assumption, we have
$d^2E_{\tau_*}(\xi,\zeta)=d^2\cE_{\Phi(\tau_*)}(d\Phi_{\tau_*}(\xi),d\Phi_{\tau_*}(\zeta))$. The assumption $\lambda_*=0$ gives also
$$
d^2\cE_{\Phi(\tau_*)}(u,u')=h(\omega,\psi')+h(\omega',\psi)
$$
for all $u=(\omega,\psi)$ and $u'=(\omega',\psi')$ in $T_{\Phi(\tau_*)}\cS_{\Psi_0}\subset\cY\times\cY$, cf.~\eqref{Equation: d^2E_x in terms of h}. Since
$$
d\Phi_{\tau_*}(\overline{\Lambda},T)=(-T^\dagger e^{-T^\dagger_*}e^{\Lambda_*}\Psi_0+ e^{-T^\dagger_*}e^{\Lambda_*}\Lambda\Psi_0,e^{T_*}T\Psi_0),
$$
letting $A:=e^{-T^\dagger_*}e^{\Lambda_*}$ we obtain for $\xi=(\overline{\Lambda},T)$ that
\begin{align*}
d^2E_{\tau_*}(R\xi,\xi)&=h(A\Lambda\Psi_0,e^{T_*}\Lambda\Psi_0)+h(AT\Psi_0,e^{T_*}T\Psi_0)\\
  &\qquad-h(\Lambda^\dagger A\Psi_0, e^{T_*}T\Psi_0)-h(T^\dagger A\Psi_0, e^{T_*}\Lambda\Psi_0).
\end{align*}
We will estimate the first and the third terms in this expression, the remaining two terms are obtained by swapping $\Lambda$ and $T$.

By the spectral gap assumption we have
$$
h(\Psi,\Psi)\ge\gamma_*\|\Psi\|_\cX^2
$$
for all $\Psi\in\cY$ with $\langle \Psi,\Psi_*\rangle_\cX=0$. By Lemma~\ref{lem:cosine} it follows that for all $\Psi\in\cY$ with $\langle \Psi,\Psi_0\rangle_\cX=0$ we have
$$
h(\Psi,\Psi)=h(\Psi^\perp,\Psi^\perp)\ge \gamma_*\|\Psi^\perp\|_\cX^2\ge \frac{\gamma_*}{\|\Psi_*\|_\cX^2}\|\Psi\|_\cX^2=\rho\|\Psi\|_\cX^2.
$$
Combined with the Gårding estimate this gives
$$
h(\Psi,\Psi)\ge\frac{\rho}{\rho+\lambda_0}(h(\Psi,\Psi)+\lambda_0\|\Psi\|^2_\cX)\ge\frac{\rho c}{\rho+\lambda_0}\|\Psi\|_\cY^2=\eta\|\Psi\|^2_\cY.
$$
Equivalently, for all $\Lambda\in\cT$ we have
\begin{equation}\label{eq:hge}
h(\Lambda\Psi_0,\Lambda\Psi_0)\ge \eta\|\Lambda\Psi_0\|^2_\cY=\eta\|\Lambda\|^2_\cT.
\end{equation}
Then
\begin{align}
\Re h(A\Lambda\Psi_0,e^{T_*}\Lambda\Psi_0) &\ge h(\Lambda\Psi_0,\Lambda\Psi_0)-|h((A-I)\Lambda\Psi_0,\Lambda\Psi_0)|-|h(A\Lambda\Psi_0,(e^{T_*}-I)\Lambda\Psi_0)|\notag \\
  &\ge\big(\eta-C_*\|A - I\|_{\mathcal{B}(\cY)}-C_*\|A\|_{\cB(\cY)} \|e^{T_*}-I\|_{\cB(\cY)}\big)\|\Lambda\|^2_\cT.\label{eq:KL1}
\end{align}

Next, observe that $\Lambda^\dagger\Psi_0=0$, hence
$$
\Lambda^\dagger A\Psi_0=e^{-T^\dagger_*}\Lambda^\dagger e^{\Lambda_*}\Psi_0=e^{-T^\dagger_*}\Lambda^\dagger (e^{\Lambda_*}-I)\Psi_0.
$$
Using that
$$
\|\Lambda^\dagger\|_{\mathcal{B}(\cY)}\le\tilde D\|\Lambda\Psi_0\|_\cX\le\frac{\tilde D}{M_N}\|\Lambda\Psi_0\|_\cY=\frac{\tilde D}{M_N}\|\Lambda\|_\cT
$$
and $\|T\Psi_0\|_\cY=\|T\|_\cT$
we then get
\begin{align}
|h(\Lambda^\dagger A\Psi_0, e^{T_*}T\Psi_0)|&\le C_*\|e^{-T^\dagger_*}\Lambda^\dagger (e^{\Lambda_*}-I)\Psi_0\|_\cY\|e^{T_*}T\Psi_0\|_\cY\notag\\
&\le \frac{C_*\tilde D}{M_N}\|e^{-T^\dagger_*}\|_{\cB(\cY)}\|e^{T_*}\|_{\cB(\cY)} \|e^{\Lambda_*}-I\|_{\cB(\cY)} \|\Psi_0\|_\cY \|\Lambda\|_\cT\|T\|_\cT.\label{eq:KL2}
\end{align}

Combining \eqref{eq:KL1} and \eqref{eq:KL2} and using that $2\|\Lambda\|_\cT\|T\|_\cT\le\|\Lambda\|_\cT^2+\|T\|^2_\cT=\|\xi\|^2_{\mathfrak{T}}$, we obtain
$$
\Re\Big( d^2E_{\tau_*}(R\xi,\xi)\Big)\ge(\eta-C_*b(\tau_*))\|\xi\|^2_{\mathfrak{T}},
$$
which completes the proof of the theorem.
\end{proof}

\begin{remark}
In the setting of Theorem~\ref{thm:new coercivity}, the point $\tau_*$ is close to zero in $\mathfrak{T}$ if and only if $\Psi_*$ is close to $\Psi_0$ in $\cY$, cf.~\cite{KvaalLaestadius2018}. Indeed, the ``only if'' direction is obvious, since $(\Omega_*,\Psi_*)=\Phi_{\mathrm{ECC}}(\tau_*)$ and $\Phi_{\mathrm{ECC}}(0)=(\Psi_0,\Psi_0)$. For the opposite direction, note that $\Omega_*=\Psi_*/\|\Psi_*\|_\cX^2$. If $\Psi_*$ is close to~$\Psi_0$ in the $\cY$-norm, then it is also close in the $\cX$-norm, hence $\|\Psi_*\|_\cX^2$ is close to $1$ and $\Omega_*$ is close to $\Psi_0$ in the $\cY$-norm. The claim follows then by recalling from the proof of Proposition~\ref{Proposition: parametrization of S} that $T_*=\log C_{\Psi_*}$ and $\Lambda_*=\log C_{e^{T_*^\dag}\Omega_*}$.
\end{remark}

\begin{remark}
The theorem is \emph{only} proven for the ground state. It seems likely that the theorem can also be extended to other solutions by elaborating on the proof of Proposition~\ref{Proposition: d^2E satisfies an inf-sup condition} and properly modifying the map $R$.
\end{remark}

We now apply Theorem~\ref{Theorem: Non-linear inf-sup} and obtain error estimates that are slightly sharper than those given in \cite{KvaalLaestadius2018}*{Theorem 24}. Recall the relevant notation. Set $F:=dE_{\rm ECC}:\mathfrak T\to\mathfrak T^*$ and
$\alpha_\delta:=\beta(dF_{\tau_*},\mathfrak T_\delta)$, using the notation in \eqref{Equation: awesome beta definition}. Observe that $F_{\mathfrak{T}_\delta}=d(E_{\mathrm{ECC}}|_{\mathfrak{T}_\delta})$, so that the set $M_{\mathrm{ECC}, \delta}(h)$ is exactly the set of zeros of the map $F_{\mathfrak{T}_\delta}$.  The functions $\chi$, $\kappa$ and $g$ are  defined in~\eqref{Equation: Definition of xi delta},  \eqref{Equation: Definition of eta delta} and \eqref{Equation: my litte f function}, respectively.

\begin{corollary}\label{cor:final error estimates for ECC}  Assume the conditions of Theorem~\ref{thm:new coercivity}.   Let $\{\mathfrak{T}_\delta\}_{\delta} = \{\overline{\cT_\delta}\times \cT_\delta\}_\delta \subset \mathfrak{T}$ be a Galerkin family in product form, for example, as in Proposition~\ref{prop:Galerkin family of cluster algebras of form domains}. Then $\alpha_\delta\ge\beta$ for all $\delta$ and there is $\delta_0>0$ such that for every $\delta \leq \delta_0$ there exists a point $\tau_\delta \in M_{\mathrm{ECC},\delta}(h)$  satisfying the \emph{a priori} error estimate
    \begin{equation}\label{eq:concrete a priori under coercivity}
    \|\tau_*-\tau_\delta\|_\mathfrak{T}\leq g(\alpha_\delta^{-2}\chi(\mathfrak{T}_\delta)) \frac{\|dF_{\tau_*}\|_{\cB(\mathfrak{T},\mathfrak{T}^*)}}{\alpha_\delta}d(\tau_*,\mathfrak{T}_\delta)
    \end{equation}
    as well as the \emph{a posteriori} error estimate
    \begin{equation}\label{eq:concrete a posteriori under coercivity}
\|\tau_*-\tau_\delta\|_\mathfrak{T}\leq g(\kappa(\tau_\delta)) \|(dF_{\tau_\delta})^{-1}\|_{\cB(\mathfrak{T}^*, \mathfrak{T})} \|F(\tau_\delta)\|_{\mathfrak{T}^*}.
    \end{equation}
\end{corollary}

\begin{proof}
Since $\|R\|=1$ and  $R(\mathfrak{T}_\delta)=\mathfrak{T}_\delta$ for all $\delta$, by Theorem~\ref{thm:new coercivity} and Lemma~\ref{Lemma: Strong nondegeneracy} we conclude that $\alpha_\delta:=\beta(dF_{\tau_*},\mathfrak{T}_\delta)\geq \eta- C_*b(\tau_*)=\beta>0$ for all~$\delta$. Remark~\ref{Remark: dF invertible is equivalent to dF loc. Lipschitz.} and Proposition~\ref{Proposition: Smooth inf-sup assumptions} imply then that Theorem~\ref{Theorem: Non-linear inf-sup} is applicable. Hence, by that theorem, for any fixed sufficiently small $\varepsilon>0$ and all \(0<\delta\le\delta_\varepsilon\), there is a unique $\tau_\delta\in M_{\mathrm{ECC},\delta}(h)\cap B(\tau_*,\varepsilon)$ and the inequalities \eqref{eq:concrete a priori under coercivity} and \eqref{eq:concrete a posteriori under coercivity} are satisfied.
\end{proof}

By Lemma~\ref{Lemma: Error estimates for observables} we can also obtain error estimates for the ECC energy: Let $u_\delta:=\Phi_{\mathrm{ECC}}(\tau_\delta)$ and
$u_*:=\Phi_{\mathrm{ECC}}(\tau_*)$ be discrete and exact state pairs, respectively, and let $\lambda_\delta:=E_{\mathrm{ECC}}(\tau_\delta)$ be the discrete energy obtained from the Galerkin approximation. If we let $L_\Phi$ be a Lipschitz bound for $\Phi_{\mathrm{ECC}}$ on a
neighborhood containing both $\tau_\delta$ and $\tau_*$, then the first
estimate of Lemma~\ref{Lemma: Error estimates for observables} gives 
\[
  |\lambda_\delta-\lambda_*|
  \le \frac{L_\Phi^2}{2}
      \left(C_h+\frac{|\lambda_*|}{M_N^2}\right)
      \|\tau_\delta-\tau_*\|_{\mathfrak T}^2.
\]
An \emph{a priori} energy bound follows by applying
\eqref{eq:concrete a priori under coercivity} to the amplitude error. To obtain an \emph{a posteriori} energy bound, let $r_\delta$ be the
right-hand side of~\eqref{eq:concrete a posteriori under coercivity}, i.e.,
\[
    r_\delta := g(\kappa(\tau_\delta))
        \|(dF_{\tau_\delta})^{-1}\|_{\cB(\mathfrak{T}^*,\mathfrak{T})}
        \|F(\tau_\delta)\|_{\mathfrak{T}^*}
    \ge \|\tau_\delta-\tau_*\|_{\mathfrak T}.
\]
If we let $L_\Phi$ be the Lipschitz estimate of $\Phi_\text{ECC}$ over the closed ball of radius $r_\delta$ about $\tau_\delta$ we obtain $\|u_\delta-u_*\|_{\cY\times\cY}\le D_\delta:=L_\Phi r_\delta$.
The right-hand side of~\eqref{Equtiton: a posteriori error estimate for observable}
is nondecreasing in the state-pair error $\|u-u_*\|$. Applying this estimate with
$u=u_\delta$ and bounding the state-pair error by $D_\delta$ gives
\[
  |\lambda_\delta-\lambda_*|
  \le \frac{D_\delta^2}{2}\left[
      C_h+\frac{|\lambda_\delta|}{M_N^2}
      + \frac{C_h}{M_N^2}\left(
          \|u_\delta\|_{\cY\times\cY}D_\delta
          + \frac{D_\delta^2}{2}
      \right)
  \right].
\]

\subsection{Bivariational formalism of the Traditional Coupled-Cluster method and error estimates}
We now turn to the traditional CC method, or just the \emph{CC method}. Recall that it is defined by $\Phi_\mathrm{CC} : \mathfrak{T} \to \cS_{\Psi_0}$ given in part (B) of Proposition~\ref{Proposition: The Extended Coupled Cluster parametrization is a diffeomorphism}. In order to simplify the notation, in this subsection we write $E$ for $E_{\mathrm{CC}}=\cE_h\circ\Phi_{\mathrm{CC}}$.

\smallskip

From the expression~\eqref{eq:CC energy function / CC Lagrangian} for $E$ we get
\begin{equation*}
dE_{(\overline{\Lambda},T)}(\overline{\Lambda_1},T_1)=\braket{\Lambda_1 \Psi_0,e^{-T}He^T\Psi_0}+\braket{\Psi_0,(I + \Lambda^\dag) [e^{-T}He^T,
  T_1]\Psi_0}.
\end{equation*}
Therefore, if we define maps \(f:\mathcal T\to(\overline{\mathcal T})^*\) and \(\widetilde f:\mathfrak T\to\mathcal T^*\) by
$$
\langle f(T)|\overline{\Lambda_1}\rangle: = \braket{\Lambda_1 \Psi_0,e^{-T}He^T\Psi_0},\qquad
\langle\tilde{f}(\overline{\Lambda},T)|T_1\rangle: = \braket{\Psi_0,(I + \Lambda^\dag) [e^{-T}He^T,  T_1]\Psi_0},
$$
then
\begin{equation}\label{eq: gradient E_cc}
dE_\tau(\overline{\Lambda_1},T_1)=\langle f(T)|\overline{\Lambda_1}\rangle+\langle\widetilde f(\tau)|T_1\rangle.
\end{equation}
Thus, the set $M_\mathrm{CC}(h)$ (see~Definition~\ref{def:bivariational method}) becomes the set of points $(\overline{\Lambda_*},T_*)\in\mathfrak{T}$ such that
\begin{equation}\label{eq:continuous-cc-method}
    f(T_*) = 0 \quad \text{and} \quad \tilde{f}(\overline{\Lambda_*},T_*) = 0.
\end{equation}

\begin{remark}
The separation of variables in \eqref{eq: gradient E_cc} implies that solutions of $f(T_*)=0$ are sufficient to compute the energy at critical points, since we then have $E(\overline{\Lambda},T_*) = \langle \Psi_0, e^{-T_*}He^{T_*}\Psi_0 \rangle$ for any $\Lambda$, in particular, for $\Lambda=\Lambda_*$. Historically, the energy has been the prime quantity of interest. However, it is important to obtain error estimates also for $\Lambda_*$, since analysis of other quantities than the energy requires knowledge of $\Lambda_*$.
\end{remark}

In  order  to apply Theorem~\ref{Theorem: Non-linear inf-sup} we need to obtain an inf-sup condition for $d^2E_{(\overline{\Lambda_*},T_*)}$. With $\tau=(\overline{\Lambda},T)\in \mathfrak{T}$,  by differentiating \eqref{eq: gradient E_cc} we get
\begin{align*}
(d^2E_\tau)((\overline{\Lambda_2},T_2),(\overline{\Lambda_1},T_1))
&=\langle \Lambda_1 \Psi_0, e^{-T}[H,T_2]e^T\Psi_0\rangle+ \langle \Lambda_2 \Psi_0, e^{-T}[H,T_1]e^T\Psi_0\rangle\\
&\qquad + \langle  \Psi_0,(1+\Lambda^\dag)
[[e^{-T}He^T,T_2],T_1]\Psi_0\rangle.
\end{align*}
Let us introduce notation for the terms in this sum. For $\tau=(\overline{\Lambda},T)$, put
\begin{align}
& A_T:=df_T:\cT\to (\overline{\cT})^*,&&
 \langle A_T T_2|\overline{\Lambda_1}\rangle=\langle \Lambda_1\Psi_0,e^{-T}[H,T_2]e^T\Psi_0\rangle,\label{eq:a-t-delta}\\
& B_\tau:=\frac{\partial\tilde f}{\partial T}(\tau):\cT\to \cT^*,&& \langle B_\tau T_2|T_1\rangle=\langle  \Psi_0,(1+\Lambda^\dag)
[[e^{-T}He^T,T_2],T_1]\Psi_0\rangle.\label{eq:b-tau-delta}
\end{align}
Consider also the transpose $A_T^{\mathrm t}:\overline{\cT}\to \cT^*$ to $A_T$, so
\begin{equation*}\label{eq:formula for bilinear transpose}
\langle A_T^{\mathrm t}{\overline{\Lambda_2}}|T_1\rangle=\langle A_T T_1|\overline{\Lambda_2}\rangle=\langle \Lambda_2\Psi_0,e^{-T}[H,T_1]e^T\Psi_0\rangle.
\end{equation*}
We can then describe the Hessian $d^2E_\tau$ as follows.

\begin{lemma}\label{Lemma: Matrix of second derivative of F}
For every $\tau=(\overline{\Lambda},T)\in \mathfrak{T}$, we have
\[
d^2E_\tau=\begin{pmatrix}0&A_T\\A_T^{\mathrm t}&B_\tau\end{pmatrix}
 :\overline{\cT}\oplus\cT\to (\overline{\cT})^*\oplus \cT^*.
\]
\end{lemma}

Invertibility of $d^2E_\tau\colon\overline{\cT}\oplus\cT\to(\overline{\cT})^*\oplus \cT^*$ is controlled by $A_T$. In order to obtain a quantitative result, let us define
a function $q$ on $\R_{\ge0}\times \R_{>0}$ by
\begin{equation}\label{Equation: q(x,y)}
    q(x,y) :=  \sqrt{y^2+ \left(\frac{x}{2}\right)^2} - \frac{x}{2}.
\end{equation}
Note for later use  that \(q\) is positive and strictly decreasing in the first argument.

\begin{lemma}\label{Lemma: Awesome matrix lemma}
Let $\cK,\cL$ be Hilbert spaces, $B:\cK\to \cK^*$ be linear and bounded and \(A:\cK \to \cL^*\) be linear, bounded and invertible. Consider the operator
\[M:=\begin{pmatrix} 0 & A \\ A^{\mathrm{t}} & B \end{pmatrix}: \cL\oplus \cK\to \cL^*\oplus \cK^*.\]
Then $M$ is invertible and, writing \(\xi,\eta\) for vectors in \(\cL\oplus \cK\), we have
\[
\|M^{-1}\|^{-1}=\inf_{\Vert \xi \Vert=1} \sup_{\Vert \eta\Vert=1} |\langle M\xi|\eta\rangle| \geq q(\|B\|,\|A^{-1}\|^{-1}).
\]
We also have $\|M\|\leq \|A\| + \|B\|$.
\end{lemma}

\begin{proof}
It is immediate that $M$ is invertible, with inverse
$$
M^{-1}=\begin{pmatrix} - (A^{\mathrm{t}})^{-1}BA^{-1} & (A^{\mathrm{t}})^{-1}\\ A^{-1} & 0 \end{pmatrix}.
$$
We then get the first equality in the statement of the lemma, see~\eqref{eq:beta-vs-inverse}. In order to estimate the norm of $M^{-1}$, let \(a:=\Vert A^{-1}\Vert^{-1}>0\) and
\(b:=\Vert B\Vert\geq 0\). We claim that
\begin{align}\label{eq:norm of matrix M inverse}
\Vert M^{-1}
\Vert \leq \left\|\begin{pmatrix}b/a^2&1/a\\1/a&0\end{pmatrix}\right\|
 =\frac{\sqrt{b^2+4a^2}+b}{2a^2}=\frac1{q(b,a)}.
\end{align}

Indeed, since $\Vert (A^{\mathrm{t}})^{-1}BA^{-1}\Vert\le b/a^2$, for any $\xi=(\xi_1,\xi_2)\in\cL^*\oplus\cK^*$, we have
$$
\|M^{-1}\xi\|\le\left\|\begin{pmatrix}b/a^2&1/a\\1/a&0\end{pmatrix}\begin{pmatrix}\|\xi_1\|\\ \|\xi_2\|\end{pmatrix}\right\|,
$$
where the outer norm on the right hand side is the usual Euclidean norm on $\R^2$. This proves the inequality in~\eqref{eq:norm of matrix M inverse}. The matrix in \eqref{eq:norm of matrix M inverse} is real, symmetric, with eigenvalues $\frac{b\pm\sqrt{b^2+4a^2}}{2a^2}$, which gives the claimed formula for its norm.

The last claim of the lemma follows from $\big\|\begin{pmatrix} 0 & A \\ A^{\mathrm{t}} & 0 \end{pmatrix}\big\|=\|A\|$.
\end{proof}

Assume now that we are given a Galerkin family $\{\mathcal T_\delta\}_\delta $ in $\mathcal T$, so that the spaces $\mathfrak{T}_\delta := \overline{\mathcal T_\delta} \times \mathcal T_\delta$ form a Galerkin family in $\mathfrak{T}$. Similarly to~\eqref{Equation: F_delta}, for $\tau=(\overline{\Lambda},T)\in\mathfrak{T}$, define
$$
A_{T,\delta}\colon\cT_\delta\to(\overline{\cT_\delta})^*\qquad\text{and}\qquad B_{\tau,\delta}\colon\cT_\delta\to\cT_\delta^*
$$
by formulas~\eqref{eq:a-t-delta} and~\eqref{eq:b-tau-delta}, but with $T_1,T_2,\Lambda_1\in\cT_\delta$. Similarly to~\eqref{Equation: awesome beta definition}, let us also define
\[
 \beta(A_{T}, \cT_\delta):=\inf_{T_1\in\cT_\delta\setminus\{0\}}\sup_{\Lambda_1\in\cT_\delta\setminus\{0\}}
 \frac{|\langle A_T T_1|\overline{\Lambda_1}\rangle|}{\|T_1\|_{\mathcal T}\|\Lambda_1\|_{\mathcal T}}.
\]
If $A_{T,\delta}$ is invertible, then $\beta(A_{T}, \cT_\delta)=\|A_{T,\delta}^{-1}\|^{-1}>0$, similarly to \eqref{eq:beta-vs-inverse}. Conversely, if $\beta(A_{T}, \cT_\delta)>0$ and $\cT_\delta$ is finite-dimensional, then  $A_{T,\delta}$ is invertible, cf.~Remark~\ref{rem:fd}. With this notation and remarks, we get the following application of Theorem~\ref{Theorem: Non-linear inf-sup}.

\begin{theorem}\label{Theorem: the inf sup convergence result for big boys}
Let $h$ be a Hermitian $(\cX,\cY)$-elliptic form and $\{\mathfrak{T}_\delta\}_{\delta} = \{\overline{\cT_\delta}\times \cT_\delta\}_\delta \subset \mathfrak{T}$ be a Galerkin family in product form. Consider the CC energy function $E:=\cE_h\circ\Phi_{\mathrm{CC}}$ and define $F:=dE$. Assume $\tau_* = (\overline{\Lambda_*},T_*) \in M_\mathrm{CC}(h)$ is such that the operators $A_{T_*,\delta}$ are invertible and there is $\gamma_0>0$ such that
$$
\beta(A_{T_*}, \cT_\delta)\ge\gamma_0\quad\text{for all}\quad \delta.
$$
Then there is $\delta_0>0$ such that for every $\delta \leq \delta_0$ there exists a point $\tau_\delta \in M_{\mathrm{CC},\delta}(h)$  satisfying
 the \emph{a priori} error estimate
\begin{equation}\label{Equation: Error estimate for traditional CC}
    \|\tau_*-\tau_\delta\|_\mathfrak{T}\leq g\left(\frac{\chi(\mathfrak{T}_\delta)}{ q(\|B_{\tau_*}\|,\gamma_0)^2}\right) \frac{\|A_{T_*}\|+\|B_{\tau_*}\|}{ q(\|B_{\tau_*}\|,\gamma_0)}d(\tau_*, \mathfrak{T}_\delta)
\end{equation}
and the \emph{a posteriori} error estimate
\begin{equation}\label{Equation: a posteriori error estimate for traditional CC}
\|\tau_*-\tau_\delta\|_\mathfrak{T}\leq g\left(\kappa(\tau_\delta)\right)\|(dF_{\tau_\delta})^{-1}\|_{\cB(\mathfrak{T}^*,\mathfrak{T})}\|F(\tau_\delta)\|_{\mathfrak{T}^*}.
\end{equation}
\end{theorem}

\begin{proof}
We want to apply Theorem~\ref{Theorem: Non-linear inf-sup}, and by Remark~\ref{Remark: dF invertible is equivalent to dF loc. Lipschitz.}
and Proposition~\ref{Proposition: Smooth inf-sup assumptions} for this we need only to check condition (4) in that theorem. From Lemma~\ref{Lemma: Matrix of second derivative of F} we see that
$$
(dF_{\tau_*})_{\mathfrak{T}_\delta}=\begin{pmatrix}0&A_{T_*,\delta}\\A_{T_*,\delta}^{\mathrm t}&B_{\tau_*,\delta}\end{pmatrix}:\overline{\cT_\delta}\oplus\cT_\delta\to (\overline{\cT_\delta})^*\oplus \cT_\delta^*.
$$
By Lemma~\ref{Lemma: Awesome matrix lemma} we then get that
$$
\beta(dF_{\tau_*},\mathfrak{T}_\delta)\ge q(\|B_{\tau_*,\delta}\|,\beta(A_{T_*}, \cT_\delta))\ge q(\|B_{\tau_*}\|,\gamma_0),
$$
where we used that $q$ is decreasing in the first variable and increasing in the second. Therefore condition (4) in Theorem~\ref{Theorem: Non-linear inf-sup} is satisfied with $\gamma:=q(\|B_{\tau_*}\|,\gamma_0)$. By that theorem, taking also into account that $\|dF_{\tau_*}\|\le \|A_{T_*}\|+\|B_{\tau_*}\|$ by Lemma~\ref{Lemma: Awesome matrix lemma} and that the function $g$ defined by~\eqref{Equation: my litte f function} is increasing, we conclude that for any fixed sufficiently small $\varepsilon>0$ and all \(0<\delta\le\delta_\varepsilon\), there is a unique $\tau_\delta\in M_{\mathrm{CC},\delta}(h)\cap B(\tau_*,\varepsilon)$ and the inequalities \eqref{Equation: Error estimate for traditional CC} and \eqref{Equation: a posteriori error estimate for traditional CC} are satisfied.
\end{proof}

Let us show next that, similarly to Theorem~\ref{thm:new coercivity}, the assumptions of Theorem~\ref{Theorem: the inf sup convergence result for big boys} are satisfied if we deal with a simple isolated eigenvalue at the bottom of the spectrum and if the reference vector $\Psi_0$ is a sufficiently good approximation to the ground state. For this we adapt a result due to Rohwedder and Schneider \cite{RohwedderSchneider2013ErrorEstimates}*{Theorem 3.4}. Since this result is again for real Hilbert spaces and thus cannot formally be applied to our complex case, we include a complete proof.

\begin{theorem}\label{Theorem: Rohwedder and Schneider}
Let $h$ be a Hermitian $(\cX,\cY)$-elliptic form, with constants $\lambda_0$ and~$c$ satisfying~\eqref{eq:garding}, and $\hat H$ be the corresponding Hamiltonian. Assume that $\lambda_*:=\inf\operatorname{spec}(\hat H)$ is an eigenvalue of multiplicity $1$ with a spectral gap $\gamma_* := \operatorname{inf}\{|\lambda'-\lambda_*|: \lambda' \in \operatorname{spec}(\hat H)\setminus \{\lambda_*\}\}> 0$. Assume $\tau_* = (\overline{\Lambda_*},T_*) \in M_\mathrm{CC}(h)$ is such that $E_{\mathrm{CC}}(\tau_*)=\lambda_*$.
We put $(\Omega_*,\Psi_*):=\Phi_{\mathrm{CC}}(\tau_*)$ and define the following quantities:
$$
 a(\tau_*):=\|e^{-T_*^\dagger} - I\|_{\mathcal{B}(\cY)} + \|e^{-T_*^\dagger}\|_{\cB(\cY)} \|e^{T_*}-I\|_{\cB(\cY)},
$$
$$
C_*:=\|h-\lambda_*\langle\cdot,\cdot\rangle_\cX\|_\cY,\qquad \rho:=\frac{\gamma_*}{\|\Psi_*\|^2_\cX},\qquad \eta:=\frac{\rho c}{\rho+\lambda_0+\lambda_*}.
$$
Assume $\tau_*$ is so close to zero that $\beta:=\eta-C_*a(\tau_*)>0$. Then, for any Galerkin family $\{\cT_\delta\}_\delta \subset \cT$, the operators $A_{T_*,\delta}$ are invertible~and
$\beta(A_{T_*}, \cT_\delta)\ge\beta$ for all~$\delta$.
\end{theorem}

\begin{proof}
As in the proof of Theorem~\ref{thm:new coercivity}, we may assume that $\lambda_*=0$. Then by~\eqref{eq:hge} we have
\begin{equation}\label{eq:hge2}
h(\Lambda\Psi_0,\Lambda\Psi_0)\ge\eta\|\Lambda\|^2_\cT\quad\text{for all}\quad\Lambda\in\cT.
\end{equation}
On the other hand, since $e^{T_*}\Psi_0=\Psi_*$ and $\lambda_*=0$, we have $He^{T_*}\Psi_0=0$, hence
$$
\langle A_{T_*}\Lambda|\overline{\Lambda}\rangle=\langle \Lambda\Psi_0,e^{-T_*}H\Lambda e^{T_*}\Psi_0\rangle=h(e^{-T_*^\dagger}\Lambda\Psi_0, e^{T_*}\Lambda\Psi_0).
$$
This implies that
$$
\Re \langle A_{T_*}\Lambda|\overline{\Lambda}\rangle\ge h(\Lambda\Psi_0,\Lambda\Psi_0)-C_*\big(\|e^{-T_*^\dagger} - I\|_{\mathcal{B}(\cY)} + \|e^{-T_*^\dagger}\|_{\cB(\cY)} \|e^{T_*}-I\|_{\cB(\cY)}\big)\|\Lambda\|^2_\cT,
$$
which together with~\eqref{eq:hge2} gives
$$
\Re \langle A_{T_*}\Lambda|\overline{\Lambda}\rangle\ge(\eta-C_*a(\tau_*))\|\Lambda\|^2_\cT=\beta\|\Lambda\|^2_\cT \quad\text{for all}\quad\Lambda\in\cT.
$$
This is a version of a coercivity condition. A simple argument along the lines of the proof of Lemma~\ref{Lemma: Strong nondegeneracy} shows that the operators $A_{T_*,\delta}$ are invertible and $\beta(A_{T_*},\cT_\delta)=\|A_{T_*,\delta}^{-1}\|^{-1}\ge\beta$.
\end{proof}

\appendix
\section{Error estimates based on an inf-sup condition}
\subsection{Proof of Theorem \ref{Theorem: Non-linear inf-sup}.}
\label{Appendix: Proof of non-linear inf-sup}

We will assume in the proof that the Lipschitz constant satisfies  $L>0$. The case $L=0$ is significantly easier and can formally be deduced from the case $L>0$ by letting $L\to0^+$.

We begin the proof by defining $\varepsilon'$. Let $\varepsilon_0$ be as in the statement of the theorem, and define
\begin{equation}\label{Equation: Nonlinear inf-sup 5}\varepsilon_1 := \sup\left\{r\in(0,\varepsilon_0) : L\|(dF_z)^{-1}\|^2 \|F(z)\| \leq \frac{1}{2} \text{ for all }z\in B(z_*,r) \right\},\end{equation}
\begin{equation}\label{Equation: Nonlinear inf-sup 6}\varepsilon_2 := \sup\left\{r\in(0,\varepsilon_0) :   \|z-z_*\| \leq \frac{1}{2L \|(dF_z)^{-1}\|} \text{ for all }z\in B(z_*,r)\right\}.\end{equation}
Since the maps $z\mapsto(dF_z)^{-1}$ and $F$ are continuous, it is clear that $\varepsilon_1>0$ and $\varepsilon_2>0$. Let \[\varepsilon' := \min\left(\varepsilon_1,\varepsilon_2,\frac{2\gamma}{3L},\frac{2\|(dF_{z_*})^{-1}\|^{-1}}{3L}\right).\]

We claim that this $\varepsilon'$ satisfies the assertions of the theorem. For $\varepsilon\in (0,\varepsilon']$, we define $\delta_\varepsilon$ by the condition that for all $\delta \leq \delta_\varepsilon$ we have
\begin{equation}\label{Equation: Non-linear inf-sup warmup 4}\frac{d(z_*,\cZ_\delta)}{\alpha_\delta^2 } < \min\left(\frac{2}{9 L \|dF_{z_*}\|},\frac{\varepsilon}{3\|dF_{z_*}\|^2}\right).\end{equation}
Such a $\delta_\varepsilon$ exists by assumptions (4) and (5) of the theorem.

We split the proof in three lemmas. We start by demonstrating the first property of $\delta_\varepsilon$.

\begin{lemma} \label{Lemma: Non-linear inf-sup warmup}
Let $\varepsilon\in(0,\varepsilon']$. Then, for every $\delta \leq \delta_\varepsilon$, there exists a unique $z_\delta \in B\left(z_*,\varepsilon\right)\cap\cZ_\delta   $ such that $F_{\cZ_\delta} (z_\delta)=0$, where $F_{\cZ_\delta}$ is defined in equation~\eqref{Equation: F_delta}.
\end{lemma}

\begin{proof}
Fix $0<\delta \leq \delta_\varepsilon$.
For ease of notation, define $dF_{\delta,z} := (dF_z)_{\cZ_\delta}$. We claim that $B\left(z_*,\varepsilon\right)\cap\cZ_\delta$ is nonempty, that is,
\begin{equation}\label{Equation: Nonlinear inf-sup 3}
    d(z_*,\cZ_\delta)<\varepsilon.
\end{equation}
By~\eqref{eq:beta-vs-inverse}, we have $\alpha_\delta = \|(dF_{\delta,z_*})^{-1}\|^{-1}\leq \|dF_{\delta,z_*}\|\leq\|dF_{z_*}\|$. Inserting this into \eqref{Equation: Non-linear inf-sup warmup 4} we obtain
\begin{align*}
d(z_*,\cZ_\delta) & < \min\left(\frac{2\alpha_\delta^2}{9 L \|dF_{z_*}\|},\frac{\alpha_\delta^2\varepsilon}{3\|dF_{z_*}\|^2}\right) \\
 & \leq \frac{1}{3}\min\left(\frac{2\alpha_\delta}{3 L },\varepsilon\right) = \frac{1}{3}\varepsilon,
\end{align*}
proving \eqref{Equation: Nonlinear inf-sup 3}. Note that here we used the assumption that $2\alpha_\delta/3L\ge 2\gamma/3L\ge\varepsilon$ to get the last equality.

We prove next existence and uniqueness of $z_\delta$. Define $R : B(z_*,\varepsilon_0)\to\cZ^*$ by
\[R(z):= F(z)-dF_{z_*}(z-z_*).\]
Let $I_\delta :\cZ^*\to\cZ_\delta^*$ be given by $I_\delta(\omega)=\omega\circ i_\delta$, where $i_\delta: \cZ_\delta\hookrightarrow \cZ$ is the inclusion, and define $H_\delta : B(z_*,\varepsilon_0)\cap\cZ_\delta \to \cZ_\delta$ by
\[H_\delta(z) := (dF_{\delta,z_*})^{-1}I_\delta (dF_{z*} (z_*) - R(z)).\]
It follows readily that $z\in B(z_*,\varepsilon_0)\cap\cZ_\delta$ solves $F_{\cZ_\delta}(z)=0$ iff $z$ is a fixed point of $H_\delta$. We will prove that~$H_\delta$ is a contraction on $B(z_*,\varepsilon)\cap \cZ_\delta$ mapping $B(z_*,\varepsilon)\cap \cZ_\delta$ into $B(z_*,2\varepsilon/3)\cap \cZ_\delta$. Then the lemma will follow by the Banach fixed point theorem applied to $H_\delta$ acting on the closed ball $\overline{B(z_*,2\varepsilon/3)}\cap \cZ_\delta$ in~$\cZ_\delta$.

We first show that $H_\delta$ maps $B(z_*,\varepsilon)\cap \cZ_\delta$ into $B(z_*,2\varepsilon/3)\cap \cZ_\delta$. Let $z\in B(z_*,\varepsilon)\cap \cZ_\delta$. We need to show that \begin{equation}\label{Equation: H maps ball to itself.}
    \|H_\delta(z)-z_*\| < \frac{2}{3}\varepsilon.
\end{equation}

Notice that by the fundamental theorem of calculus and the assumption $F(z_*)=0$, we have \begin{align} \label{Equation: Expression for R(z)}
    R(z) &= F(z)-dF_{z_*}(z-z_*) = F(z)- F(z_*) -dF_{z_*}(z-z_*) \notag \\
&=\int_0^1 \left( \frac{d}{dt} F(tz + (1-t)z_*) - dF_{z_*}(z-z_*)\right)dt \notag \\ &=\int_0^1 (dF_{tz + (1-t)z_*} - dF_{z_*})(z-z_*)dt,
\end{align}
where the last equality follows from the chain rule. Using this and the fact that $dF$ is Lipschitz with constant $L$ in $B(z_*,\varepsilon)$, we get that
\begin{equation}\label{eq:R}
\|R(z)\|\leq \frac{L}{2}\|z-z_*\|^2.
\end{equation}

Next, define $W_\delta(z) := (dF_{\delta,z_*})^{-1}I_\delta R(z)$, and notice that
    \[\|W_\delta(z)\|  \leq \|(dF_{\delta,z_*})^{-1}\|  \|R(z)\| \leq \frac{L}{2\alpha_\delta}\|z-z_*\|^2.\]
Let
\[\Pi_\delta := (dF_{\delta,z_*})^{-1} I_\delta dF_{z_*},\]
and notice first that it satisfies
    \[\|\Pi_\delta \|   \leq \|dF_{\delta,z_*}^{-1}\|  \|dF_{z_*}\| = \frac{\|dF_{z_*}\|}{\alpha_\delta}.\]
Furthermore, we have $\Pi_\delta^2 = \Pi_\delta$, and $\Pi_\delta \restriction \cZ_\delta = \Id_{\cZ_\delta}$. Therefore $\Pi_\delta$ is a nonzero idempotent operator acting on a Hilbert space, hence, by Lemma 5 of \cite{XuZikatanov2003}, we can conclude that if $\Pi_\delta\ne1$, then $\|\Pi_\delta-1\| = \|\Pi_\delta\|$. Even if $\Pi_\delta=1$, we still have the inequality
    \[\|\Pi_\delta-1\| \le \|\Pi_\delta\|.\]
For any $w_\delta\in \cZ_\delta$, we have $\Pi_\delta w_\delta = w_\delta$, hence
\begin{align*}
\|H_\delta(z) -z_*\|  & = \|(\Pi_\delta - 1)z_* - W_\delta(z) \|  =\|(\Pi_\delta - 1)(z_*-w_\delta) - W_\delta(z) \| \\
   & \leq \|\Pi_\delta - 1\|  \|z_*-w_\delta\|  + \|W_\delta(z)\|  \le \|\Pi_\delta\|  \|z_*-w_\delta\|  + \|W_\delta (z)\| .
\end{align*}
Combining this with the norm estimates for $W_\delta(z)$ and $\Pi_\delta$, we get
    \[\|H_\delta(z) - z_*\|  \leq \frac{\|dF_{z_*}\|  }{\alpha_\delta} \|z_* - w_\delta\|  + \frac{L}{2\alpha_\delta}\|z-z_*\|^2.\]
    Taking the infimum over $w_\delta\in\cZ_\delta$, we obtain
\begin{equation}\label{Equation: The cool inequality which gives the best result.}
    \|H_\delta(z)-z_*\|  \leq \frac{\|dF_{z_*}\|  }{\alpha_\delta} d(z_* ,\cZ_\delta) + \frac{L}{2\alpha_\delta}\|z-z_*\|^2.
\end{equation}

Since $\|z-z_*\|<\varepsilon$ and $\varepsilon \leq 2\alpha_\delta/3L$, we have
\begin{equation}\label{Equation: Nonlinear inf-sup 1}  \frac{L}{2\alpha_\delta}\|z-z_*\|^2<\frac{L}{2\alpha_\delta} \varepsilon^2 \le \frac{1}{3}\varepsilon.
\end{equation}
On the other hand, by equation \eqref{Equation: Non-linear inf-sup warmup 4}, we have
\[\frac{\|dF_{z_*}\|}{\alpha_\delta}d(z_*,\cZ_\delta)= \alpha_\delta \|dF_{z_*}\|\frac{d(z_*,\cZ_\delta)}{\alpha_\delta^2}\leq \frac{1}{3}\min\left(\frac{2\alpha_\delta}{3L},\frac{\alpha_\delta \varepsilon}{\|dF_{z_*}\|}\right),\]
and using the estimate $\alpha_\delta \leq \|dF_{z_*}\|,$ we get
\begin{equation}\label{Equation: Nonlinear inf-sup 2}
    \frac{\|dF_{z_*}\|}{\alpha_\delta}d(z_*,\cZ_\delta)\le\frac{1}{3}\varepsilon.
\end{equation}
Thus, using inequalities \eqref{Equation: Nonlinear inf-sup 1} and \eqref{Equation: Nonlinear inf-sup 2}, we obtain
\[\|H_\delta(z)-z_*\|< \frac{1}{3}\varepsilon + \frac{1}{3}\varepsilon,\]
which shows the desired inequality \eqref{Equation: H maps ball to itself.}.

Next we show that $H_\delta$ is a contraction on $B(z_*,\varepsilon)\cap \cZ_\delta$. Let $z,z'\in B(z_*,\varepsilon)\cap \cZ_\delta$. We have
\[\|H_\delta(z)-H_\delta(z')\| \leq \frac{1}{\alpha_\delta} \|R(z)-R(z')\|.\]
Using the integral expression for $R(z)$ in \eqref{Equation: Expression for R(z)}, we get
\begin{align}
\|R(z)-R(z')\| & =\big\|\int_0^1 dt (dF_{tz + (1-t)z'} - dF_{z_*})(z-z')\big\| \notag\\
   & \leq \int_0^1 dt\, L \|tz + (1-t)z' - z_*\| \|z-z'\| \notag\\
   & \leq L\varepsilon\|z-z'\|\int_0^1 dt = L\varepsilon \|z-z'\|.\label{eq:R-estimate}
\end{align}
Since $\varepsilon \le 2\alpha_\delta/3L$, it now follows that
\[\|H_\delta(z)-H_\delta(z')\|\leq \frac{2}{3}\|z-z'\|,\]
showing that $H_\delta$ is a strict contraction on $B(z_*,\varepsilon)\cap \cZ_\delta$. Now, the Banach fixed point theorem provides the unique $z_\delta $, as claimed in the lemma.
\end{proof}

From the proof we also get the following result.

\begin{corollary}\label{cor:unique-root}
The point $z_*$ is the only root of $F$ in $B(z_*,\varepsilon')$.
\end{corollary}

\begin{proof}
We may add the space $\cZ$ to the collection $\{\cZ_\delta\}_\delta$ and observe that if $\cZ_\delta=\cZ$ for some~$\delta$, then $\alpha_\delta=\|(dF_{z_*})^{-1}\|^{-1}$ and~\eqref{Equation: Non-linear inf-sup warmup 4} is trivially satisfied, which implies that the lemma is applicable to this $\delta$. More explicitly, all we need to show to prove the corollary is that the map $H: B(z_*,\varepsilon')\to\cZ$ defined by $H(z):=z-(dF_{z_*})^{-1}F(z)$ is a strict contraction. Using that
\[\|H(z)-H(z')\| =\|(dF_{z_*})^{-1}(R(z)-R(z'))\|\]
and $\|R(z)-R(z')\|\le L\varepsilon'\|z-z'\|$ by~\eqref{eq:R-estimate} for $\varepsilon=\varepsilon'$, we get
$$
\|H(z)-H(z')\|\le \|(dF_{z_*})^{-1}\|L\varepsilon'\|z-z'\|\le\frac{2}{3}\|z-z'\|,
$$
as needed, so that $z_*$ is the only fixed point of $H$.
\end{proof}

\begin{lemma}\label{Lemma: A priori error bound}
Let $\varepsilon\in(0,\varepsilon']$. Then, for every $\delta\leq \delta_\varepsilon$, the \emph{a priori} error bound \eqref{Equation: A priori bound.} holds.
\end{lemma}
\begin{proof}
Let $z_\delta \in B(z_*,\varepsilon)$ be given as in Lemma \ref{Lemma: Non-linear inf-sup warmup}. We may assume that $z_*\notin \cZ_\delta$, as otherwise $F_{\cZ_\delta}(z_*)=0$, hence $z_\delta=z_*$ and there is nothing to prove. Denote $\Delta z_\delta := z_\delta - z_*$. By the proof of Lemma \ref{Lemma: Non-linear inf-sup warmup}, $H_\delta(z_\delta)=z_\delta$, and hence the inequality \eqref{Equation: The cool inequality which gives the best result.} becomes
\[\|\Delta z_\delta\|\leq \frac{\|dF_{z_*}\|  }{\alpha_\delta} d(z_* ,\cZ_\delta) + \frac{L}{2\alpha_\delta}\|\Delta z_\delta\|^2.\]
Denote for ease of notation \[x := \|\Delta z_\delta\|  ,\quad b := \frac{\|dF_{z_*}\|  }{\alpha_\delta} d(z_* ,\cZ_\delta),\quad c :=  \frac{L}{2\alpha_\delta}.\]
The inequality above then reads
\[x \leq b+cx^2.\]
Notice that $0<bc\leq 1/4$ holds by \eqref{Equation: Non-linear inf-sup warmup 4} and our assumption that  $z_*\notin \cZ_\delta$. Recall the map $g$ introduced in \eqref{Equation: my litte f function}, and introduce also the function \begin{equation} \tilde g(\xi):= \frac{1}{2\xi}\left(1 +\sqrt{1-4\xi}\right)
\end{equation} for $0< \xi\leq 1/4$.
It follows that $x$ solves the inequality $x\leq b+cx^2$ if and only if either
\begin{equation}\label{Equation: Inf-sup inequality 1}
    x \leq \frac{1}{2c} \left(1-\sqrt{1-4bc}\right) = g(bc) b
\end{equation}
or
\begin{equation}\label{Equation: Inf-sup inequality 2}
    x \geq \frac{1}{2c} \left(1+\sqrt{1-4bc}\right) = \tilde g(bc)b
\end{equation} holds.

We wish to eliminate the possibility of inequality \eqref{Equation: Inf-sup inequality 2} being true. Assume that \eqref{Equation: Inf-sup inequality 2} holds. Then, using $\tilde g(bc)\geq  1/(2bc)$, we get
\[x \geq \frac{1}{2c} = \frac{\alpha_\delta}{L}.\]
By assumption, $x\leq \varepsilon$, and so we have \[\frac{\alpha_\delta}{L}\leq x\leq \varepsilon\leq\frac{2\alpha_\delta}{3L},\] a contradiction, and hence we can disregard the inequality \eqref{Equation: Inf-sup inequality 2}. We see that $\alpha_\delta^{-2}\chi(\cZ_\delta) =bc$, as defined in equation \eqref{Equation: Definition of xi delta}, and so, from \eqref{Equation: Inf-sup inequality 1}, we have
\[x\leq g(bc)b,\]
which when written out reads
\[\|\Delta z_\delta \|  \leq g(\alpha_\delta^{-2}\chi(\cZ_\delta)) \frac{\|dF_{z_*}\|  }{\alpha_\delta} d(z_* ,\cZ_\delta),\]
i.e., the \emph{a priori} error bound \eqref{Equation: A priori bound.} holds.
\end{proof}
\begin{lemma}
Let $\varepsilon\in (0,\varepsilon']$. Then, for every $\delta\leq \delta_\varepsilon$, the \emph{a posteriori} error bound \eqref{Equation: A posteriori bound.} holds.
\end{lemma}
\begin{proof}
Let $z_\delta \in B(z_*,\varepsilon)\cap \cZ_\delta$ be given as in Lemma \ref{Lemma: Non-linear inf-sup warmup}. We may assume that $z_\delta\ne z_*$, as otherwise there is nothing to prove. Denote $\Delta z_\delta := z_\delta - z_*$. We have
\[0=F(z_*) = F(z_\delta) + dF_{z_\delta}(z_*-z_\delta) + Q_\delta,\]
where
\[Q_\delta = - F(z_\delta) -dF_{z_\delta}(z_*-z_\delta).\]
By assumption, $dF_{z_\delta} $ is invertible, and so we have
\[\Delta z_\delta = (dF_{z_\delta})^{-1} F(z_\delta)+(dF_{z_\delta})^{-1}Q_\delta.\]
Similarly to~\eqref{eq:R}, we have
\[\|Q_\delta\|_{\cZ^*}\leq \frac{L}{2}\|\Delta z_\delta\| ^2.\]
Hence,
\[\|\Delta z_\delta\|  \leq \|(dF_{z_\delta})^{-1} \|(\|F(z_\delta)\|+ \frac{L}{2}\|\Delta z_\delta\| ^2).\]

For ease of notation, we denote
\[x := \|\Delta z_\delta\| ,\quad r := \|(dF_{z_\delta})^{-1} \|\|F(z_\delta)\|,  \quad s :=\frac{L\|(dF_{z_\delta})^{-1} \|}{2} .\]
The above inequality then reads
\[x\leq r+sx^2.\]
Notice that $0<rs\leq 1/4$ holds by \eqref{Equation: Nonlinear inf-sup 5} and the assumption $z_\delta\ne z_*$, which by Corollary~\ref{cor:unique-root} implies that $F(z_\delta)\ne0$. As in the proof of Lemma \ref{Lemma: A priori error bound}, we then have either
\begin{equation}\label{Equation: Inf-sup inequality 3}
    x\leq \frac{1}{2rs}\left(1-\sqrt{1-4rs}\right)r =g(rs)r
\end{equation}
or
\begin{equation}\label{Equation: Inf-sup inequality 4}
   x \geq \frac{1}{2rs} \left(1+\sqrt{1-4rs}\right)r = \tilde g(rs)r.
\end{equation}

We wish to eliminate the possibility of inequality \eqref{Equation: Inf-sup inequality 4} being true. Assume that \eqref{Equation: Inf-sup inequality 4} holds. Then, using $\tilde g(rs)\geq  1/(2rs)$, we get
\[x \geq \frac{1}{2s} = \frac{1}{L\|(dF_{z_\delta})^{-1}\|}.\]
By \eqref{Equation: Nonlinear inf-sup 6}, we have \[\frac{1}{L\|(dF_{z_\delta})^{-1}\|}\leq x\leq \frac{1}{2L\|(dF_{z_\delta})^{-1}\|},\] a contradiction, and hence we can disregard the inequality \eqref{Equation: Inf-sup inequality 4}.

Recalling that $r = \|(dF_{z_\delta})^{-1} \|\|F(z_\delta)\|$ and using that $\kappa(z_\delta) = rs$, we then get
\[\|\Delta z_\delta\| \leq g(\kappa(z_\delta))\|(dF_{z_\delta})^{-1}\|\,\|F(z_\delta)\|,\]
i.e., the \emph{a posteriori} error bound \eqref{Equation: A posteriori bound.}.   \end{proof}

\subsection{Proof of Proposition \ref{Proposition: d^2E satisfies an inf-sup condition}}
\label{Proof of inf-sup lemma}
For the purpose of this proof, we denote $\mathcal E:= \mathcal E_h$. Let~$M$, $c$ and $\lambda_0$ be as defined in \eqref{eq:continuous-embedding-norm} and \eqref{eq:garding}. By our assumptions, $u_*=(\omega_*,\psi_*)\in \mathcal S_\varphi$ is an eigenvector pair corresponding to the eigenvalue $\lambda_*$. By replacing $h$ by $h-\lambda_*\langle\cdot,\cdot\rangle_\cX$ and $\lambda_0$ by $\lambda_0+\lambda_*$, we may assume that $\lambda_*=0$. Note that then by~\eqref{eq:garding} we must have $\lambda_0>0$.

The formula $\langle \phi,\psi\rangle_h := h(\phi,\psi) + \lambda_0\langle \phi,\psi\rangle_\cX$ defines a new  inner product  on $\cY$ and, moreover, $\|\cdot\|_\mathcal{Y}$ and $\|\cdot\|_h$ are equivalent norms, with
\begin{equation}c\|\psi\|^2_\mathcal{Y} \leq \|\psi\|^2_h \leq \left(C+\frac{\lambda_0}{M^2}\right)\|\psi\|^2_\mathcal{Y},\label{Equation: Equivalence of h and Y-norms}\end{equation}
where $C$ is given by~\eqref{eq:garding0.5}. Coupled with \eqref{eq:continuous-embedding-norm}, we have that for all $\psi\in \cY$,
\begin{equation}
    \|\psi\|_\mathcal{X} \leq \frac{1}{M\sqrt{c}}\|\psi\|_h.
    \label{Equation: X-h norm inequality}
\end{equation}

We shall employ the notation $u=(\omega,\psi),  u'=(\omega',\psi')$  for elements of $\cY\times\cY$. Differentiating the bivariate Rayleigh quotient at the eigenvector pair and remembering that $\cE(u_*)=\lambda_*=0$ and $d\cE_{u_*}=0$, we obtain
\begin{equation}
d^2\cE_{u_*}(u,u')=h(\omega,\psi')+h(\omega',\psi).
    \label{Equation: d^2E_x in terms of h}
\end{equation}
Recall that $\cV\subset\cY\times\cY$ denotes the tangent space $T_{u_*}\cS_\varphi$,
$$
\cV = \left\{(\omega,\psi) : \langle\omega_*,\psi\rangle_\cX+\langle\omega,\psi_*\rangle_\cX = \langle\varphi,\psi\rangle_\cX=0\right\}.
$$
We claim that
   \begin{equation}
       \inf_{u\in \cV\setminus\{0\}}\sup_{u'\in \cV\setminus\{0\}}\frac{|d^2\cE_{u_*}(u,u')| }{\|u\|_h\|u'\|_h}\geq \beta,
       \label{Equation: d^2 E satisfies inf-sup in h-norm}
   \end{equation}
   where $\|u\|^2_h:=\|\omega\|^2_h+\|\psi\|^2_h$ and
   \[\beta:=\frac{\gamma_*M^2c}{(\gamma_* +\lambda_0)\left(\lambda_0\|\varphi\|^2_\cX\|u_*\|^2_{\cX\times\cX} + M^2c\right)}.\]
Assuming the claim, it follows from the leftmost inequality in \eqref{Equation: Equivalence of h and Y-norms} that
 equation \eqref{Equation: d^2 E satisfies inf-sup in h-norm} implies
\[\inf_{u\in \cV\setminus\{0\}}\sup_{u'\in \cV\setminus\{0\}}\frac{|d^2\cE_{u_*}(u,u')| }{\|u\|_{\cY\times\cY}\|u'\|_{\cY\times\cY}}\geq c\beta,\]
and this proves the proposition with $\tilde{\alpha}:=c\beta$.

We now turn to the proof of
\eqref{Equation: d^2 E satisfies inf-sup in h-norm}.  Since $\lambda_*=0$ is a simple eigenvalue, it follows from  $\langle \omega_*,\psi_*\rangle_\cX = 1 $ that $\omega_* = \psi_*/\|\psi_*\|^2_\mathcal{X}$. For $\phi\in\cY$, define
$$
\phi^\parallel:=\langle \psi_*,\phi\rangle_\cX\,\omega_*=\langle \omega_*,\phi\rangle_\cX\,\psi_*.
$$
In other words, the map $\phi\mapsto\phi^\parallel$ is the orthogonal projection $\cY\to\C\omega_*=\C\psi_*$ with respect to the inner product $\langle\cdot,\cdot\rangle_\cX$. Since $\omega_*$ is an eigenvector for the operator defined by $h$, this map is also the orthogonal projection with respect to the inner product $\langle\cdot,\cdot\rangle_h$. In particular, letting $\phi^\perp:=\phi-\phi^\parallel$, we have
\begin{equation}\label{Equation: The h norm splits!}
    \|\phi\|^2_h = \|\phi^\parallel\|^2_h +\|\phi^\perp\|^2_h.
\end{equation}

Denoting
\[\cW := \left\{(\omega,\psi)\in\cY\times\cY : \langle \omega_*,\psi\rangle_\cX=\langle \omega,\psi_*\rangle_\cX=0\right\},\]
we obtain a bounded $\R$-linear operator $Q : \cV\to\cW$ determined by
\[Q(\omega,\psi):=(\omega^\perp,\psi^\perp). \]
Since $\C\omega_*\times\C\psi_*$, viewed as a real space, is a complementary subspace to $\cV$ and $\cW_\R$ in $\cY_\R\times\cY_\R$, it is clear that $Q$ is an isomorphism. We want to obtain an estimate on the norm of $Q^{-1}$.

It is easy to check that $Q^{-1}:\cW\to\cV$ is explicitly given by
\[Q^{-1} u= (\omega+\langle \psi,\varphi\rangle_\cX\,\omega_*, \psi-\langle \varphi,\psi\rangle_\cX\,\psi_*)
\quad\text{for}\quad u=(\omega,\psi)\in\cW.\]
Since $|\langle \psi,\varphi\rangle_\cX|\le\|\psi\|_\cX\|\varphi\|_\cX$, $\|\omega_*\|_h^2=\lambda_0\|\omega_*\|_\cX^2$ and $\|\psi_*\|_h^2=\lambda_0\|\psi_*\|_\cX^2$, using \eqref{Equation: The h norm splits!} and \eqref{Equation: X-h norm inequality} we then~get
\begin{align}
\|Q^{-1}u\|_h^2
&= \|\omega\|^2_h +|\langle\psi,\varphi\rangle_\cX |^2\|\omega_*\|^2_h + \|\psi\|^2_h +  |\langle\varphi,\psi\rangle_\cX|^2 \|\psi_*\|^2_h  \notag\\
&\leq \|\omega\|^2_h+\left(\frac{\lambda_0}{M^2 c}\|\varphi\|^2_\cX\|u_*\|^2_{\cX\times\cX} + 1\right) \|\psi\|^2_h
\notag \\
&\leq \left(\frac{\lambda_0}{M^2 c}\|\varphi\|^2_\cX\|u_*\|^2_{\cX\times\cX} + 1\right)\|u\|_h^2.
\end{align}
Thus, $\|Q^{-1}\|_h \leq K^{1/2}$, with
\[K:=\frac{\lambda_0}{M^2 c}\|\varphi\|^2_\cX\|u_*\|^2_{\cX\times\cX} + 1.\]

Returning to \eqref{Equation: d^2E_x in terms of h}, since $h(\omega_*,\cdot)=h(\cdot,\psi_*)=0$ by the assumption $\lambda_*=0$,  we have
\begin{equation*}
d^2\cE_{u_*}(u,u')=d^2\cE_{u_*}(Qu,Qu') \label{Equation: <dF u | u >}
\end{equation*}
for all $u,u'\in\cV$. Combining this with the fact that $Q$ is an isomorphism, we get
\begin{align}\inf_{u\in\cV\setminus\{0\}}\sup_{u'\in \cV\setminus\{0\}} \frac{|d^2\cE_{u_*}(u,u')| }{\|u\|_h\|u'\|_h} &= \inf_{u\in\cW\setminus\{0\}}\sup_{u'\in \cW\setminus\{0\}} \frac{|d^2\cE_{u_*}(u,u')|}{\|Q^{-1}u\|_h\|Q^{-1}u'\|_h}\notag\\
&\geq \inf_{u\in\cW\setminus\{0\}}\sup_{u'\in \cW\setminus\{0\}} \frac{1}{K} \frac{|d^2\cE_{u_*}(u,u')| }{\|u\|_h\|u'\|_h}.\label{Equation: inf sup <dF z|z> >= inf sup <dF w|w>/K}
\end{align}

Let $\mathrm{d}P_h$ denote the spectral measure of the lower semibounded self-adjoint operator $\hat H$ on $\cX$ determined by $h$, and define
$$
U:=\int_{\lambda>0}\mathrm{d} P_h(\lambda)-\int_{\lambda<0}\mathrm{d} P_h(\lambda)=\int_{\lambda\ge\gamma_*}\mathrm{d} P_h(\lambda)-\int_{\lambda\le-\gamma_*}\mathrm{d} P_h(\lambda).
$$
Then $U$ is a partial isometry with initial and final space $\{\phi\in\cX:\langle\omega_*,\phi\rangle_\cX=0\}$. On the intersection of this space with $\cY$, it is also isometric with respect to the norm $\|\cdot\|_h$. For $|\lambda|\ge\gamma_*$, we have
$$
|\lambda|\ge\frac{\gamma_*}{\gamma_*+\lambda_0}(|\lambda|+\lambda_0)\ge\frac{\gamma_*}{\gamma_*+\lambda_0}(\lambda+\lambda_0).
$$
It follows that for all $\phi=\phi^\perp\in\cY$ we have
\begin{align}
h(\phi,U\phi)&=\int_{|\lambda|\ge\gamma_*}|\lambda|\langle\phi,\mathrm{d}P_h(\lambda)\phi\rangle_\cX\notag\\
&\ge\frac{\gamma_*}{\gamma_*+\lambda_0}\int_{|\lambda|\ge\gamma_*}(\lambda+\lambda_0)\langle\phi,\mathrm{d}P_h(\lambda)\phi\rangle_\cX\notag\\
& =\frac{\gamma_*}{\gamma_*+\lambda_0}\|\phi\|_h^2.\label{eq:omon-ra}
\end{align}

Now, define $R:\cW \to \cW$ by $R u := (U \psi,U\omega)$ for $u=(\omega,\psi)$. This map is again isometric with respect to $\|\cdot\|_h$, and by~\eqref{eq:omon-ra} we get
\begin{equation*}\label{Equation: rarararara}
d^2\cE_{u_*}(u,Ru)=h(\omega,U\omega)+h(\psi,U\psi)\ge  \frac{\gamma_*}{\gamma_*+\lambda_0}\|u\|_h^2.
\end{equation*}
It follows that
\begin{equation*}\label{Equation: the coolest inf sup equation on this side of town}
 \inf_{u\in\cW\setminus\{0\}}\sup_{u'\in \cW\setminus\{0\}}\frac{|d^2\cE_{u_*}(u,u')| }{\|u\|_h\|u'\|_h}\ge
 \inf_{u\in\cW\setminus\{0\}}\frac{|d^2\cE_{u_*}(u,Ru)| }{\|u\|_h^2}\ge\frac{\gamma_*}{\gamma_*+\lambda_0}.
\end{equation*}
Combined with \eqref{Equation: inf sup <dF z|z> >= inf sup <dF w|w>/K} this gives~\eqref{Equation: d^2 E satisfies inf-sup in h-norm}, which finishes the proof. 

\section{Abstract inf-sup conditions}
\label{Appendix: Generalized Inf-sup condition}
We present a formulation of the well-known Inf-Sup Condition. Common references are, for example, \cite{BoffiBrezziFortin2013} and \cite{Gatica2014}.
We thank Snorre Christiansen, our colleague at UiO, for a discussion on this topic.

\smallskip

Let us fix our notation. Given a Banach space $E$  over $\mathbb{K}$ (equal to $\R$ or $\C$), we denote by $E^*$ its dual, namely, the Banach space of bounded linear functionals from~$E$ to~$\mathbb{K}$. We write $\langle\cdot|\cdot\rangle$ for the pairing between $E^*$ and $E$.

Given Banach spaces $E$ and $F$, the identity $t(x,y)=\langle Tx|y\rangle$ defines a one-to-one correspondence between bounded linear operators $T:E\to F^*$ and bounded bilinear forms $t: E\times F\to\mathbb K$.

\begin{theorem}[Generalized Inf-Sup Condition]\label{Theorem: Generalized Inf-sup condition}
Let $E$ and $F$ be Banach spaces over $\mathbb{K}$, $t: E\times F\to\mathbb{K}$ be a bounded bilinear form and $T\in \mathcal{B}(E,F^*)$ be the associated linear operator. Then~$T$ is injective and its range $T(E)$ is closed in $F^*$ if and only if
\begin{equation}\label{Equation: Banach Inf-Sup!}
         \beta  := \inf_{x\in E\setminus\{0\}} \sup_{y \in F\setminus\{0\}} \frac{|t(x,y)|}{\|x\|\, \|y\|} > 0.
\end{equation}
\end{theorem}

\begin{proof}
For completeness, we give a proof. First of all, let us observe that by the definition of $T$ and of the norm on $F^*$ we have
\begin{equation*}\label{eq:beta-norm}
\beta=\inf_{x\in E\setminus\{0\}}\frac{\|Tx\|}{\|x\|}.
\end{equation*}

From this we see that if $\beta>0$, then $T$ is injective. Since $\|x\|\le\beta^{-1}\|Tx\|$ for all $x$, we see also that if $(Tx_n)_n$ is a Cauchy sequence in $F^*$, then $(x_n)_n$ is a Cauchy sequence in $E$, so $x_n\to x$ for some $x\in E$, and then $Tx_n\to Tx$. Thus, $T(E)$ is closed in $F^*$.

Conversely, if $T$ is injective and has closed range, then by the Banach--Schauder Open Mapping Theorem, if we view $T$ as a map $E\to T(E)$, then its inverse $S:T(E)\to E$ is bounded. Then
$$
\beta=\inf_{x\in E\setminus\{0\}}\frac{\|Tx\|}{\|x\|}=\inf_{y^*\in T(E)\setminus\{0\}}\frac{\|y^*\|}{\|Sy^*\|}=\|S\|^{-1}>0,
$$
and the proof is complete.
\end{proof}

Notice that the second part of the proof shows that  if $E$ and $F$ are Banach spaces and a bounded linear operator $T: E\to F^*$ is invertible, then for
\begin{equation}\label{Equation: awesome beta definition2}
\beta(T,E):=\inf_{x\in E\setminus\{0\}}\sup_{y \in F\setminus\{0\}}\frac{|\langle Tx|y\rangle|}{\|x\|\,\|y\|}
\end{equation}
we have
\begin{equation}\label{eq:beta-vs-inverse2}
\beta(T,E)=\|T^{-1}\|^{-1}.
\end{equation}

Let us now consider the case where $E=F$. We say that an operator $T: E\to E^*$ is \emph{symmetric}~if
$$
\langle Tx|y\rangle=\langle Ty|x\rangle\quad\text{for all}\quad x,y\in E,
$$
that is, if the corresponding bilinear form $t: E\times E\to\mathbb K$ is symmetric.

Recall that a Banach space $E$ is called \emph{reflexive} if $E^{**}=E$, or more pedantically, if the canonical isometric embedding $E\hookrightarrow E^{**}$ is surjective. By Riesz's theorem, any real or complex Hilbert space is reflexive.

\begin{corollary}\label{Corollary: Symmetric inf sup}
Assume $E$ is a reflexive Banach space over $\mathbb K$ and $T\in\cB(E,E^*)$ is a symmetric operator. Then~$T$ is invertible if and only if $\beta(T,E)>0$.
\end{corollary}

\begin{proof}
If $T$ is invertible, then it is in particular injective and has closed range, so $\beta(T,E)>0$ by the theorem.

Conversely, assume $\beta(T,E)>0$. Then $T$ is injective and we need to show that it is also surjective. Since $T$ has closed range, the equality $T(E)=E^*$ is equivalent to triviality of the annihilator of $T(E)$ in $E^{**}$, that is, we need to show that the space
$$
T(E)^\perp:=\{x\in E^{**}=E: \langle Ty|x\rangle=0\ \text{for all}\ y\in E\}
$$
is zero. Since $\langle Ty|x\rangle=\langle Tx|y\rangle$ by assumption, the space $T(E)^\perp$ coincides with $\ker T$, which we already know to be zero. Thus, $T(E)=E^*$, as needed.
\end{proof}

\bibliography{refs.bib}

\end{document}